\documentclass[journal]{IEEEtran}
\usepackage[T1]{fontenc}
\usepackage{cite}
\usepackage{amsmath,amssymb,amsfonts}
\usepackage{graphicx}
\graphicspath{{./}{./figures/}}
\usepackage{hyperref}
\hypersetup{hidelinks,hypertexnames=false}
\usepackage{booktabs}
\usepackage{tikz}
\usetikzlibrary{positioning,calc,arrows.meta,fit,shapes.geometric}
\usepackage{subcaption}
\usepackage{mathrsfs}

\usepackage{amsthm}

\theoremstyle{plain}
\newtheorem{theorem}{Theorem}
\newtheorem{lemma}{Lemma}
\newtheorem{proposition}{Proposition}
\newtheorem{corollary}{Corollary}

\theoremstyle{definition}
\newtheorem{definition}{Definition}
\newtheorem{assumption}{Assumption}
\newenvironment{romanlist}{\begin{enumerate}}{\end{enumerate}}

\theoremstyle{remark}
\newtheorem{remark}{Remark}

\newcommand{\norm}[1]{\left\lVert#1\right\rVert}

\begin{document}
\title{Physics-Informed Neural Operators as Surrogates for Optimal Control: Residual-Based Error Bounds and Adjoint-Corrected Gradients}
\author{Oliver Lundqvist, Nuutti Hyvönen and Fabricio Oliveira
\thanks{Oliver Lundqvist and Nuutti Hyvönen are with the Department of Mathematics and Systems Analysis, Aalto University, 02150 Espoo, Finland.}%
\thanks{Fabricio Oliveira is with the Department of Technology, Management and Economics, Technical University of Denmark, 2800 Kgs.\ Lyngby, Denmark.}}

\maketitle

\begin{abstract}
Optimal control problems are expensive because every optimization step requires a forward and an adjoint solve. A neural operator, trained once and then frozen, can replace the differential equation, with gradients obtained by backpropagation through it. Since the operator is approximate, the resulting control need not be optimal for the true problem, and the surrogate cost does not reveal this. Existing error bounds use the operator's state and derivative errors, which require the true solution operator and cannot be evaluated during optimization. We show that for physics-informed neural operators, the physics residual, computable at any control, bounds the state and cost error, and the gradient error up to one sensitivity term that physics-informed training does not directly penalize. We therefore propose an adjoint-corrected gradient, in which one linear adjoint solve at the predicted state replaces backpropagation and no nonlinear forward solve is needed. It applies after training to any operator, without retraining or derivative data, and leaves a gradient error bounded by the residual alone. This yields residual-based bounds on the stationarity defect and conditions under which limits of surrogate iterates are stationary points of the true problem. We illustrate the bounds for Deep Operator Networks and Fourier Neural Operators on eight control problems constrained by the Duffing oscillator, the Allen--Cahn equation, a 2-D semilinear elliptic equation and the 2-D stationary Navier--Stokes equations. At the best residual penalty of each method, the adjoint-corrected gradient reduces the control error by a factor of 4.6 to 35 relative to backpropagation in the five problems where the adjoint does not vanish. Against a classical adjoint method with the same optimizer, it reaches the same accuracy up to 2.5 times faster on the two 2-D problems, but not in every setting.
\end{abstract}


\section{Introduction}\label{sec:introduction}

\IEEEPARstart{O}{ptimal} control problems are optimization problems where typically the underlying constraint is a differential equation (DE). The DE can be either a partial differential equation (PDE) or an ordinary differential equation (ODE). Problems of optimal control arise in the control of flow~\cite{ManservisiMenghini2016_CAMWA,CasasKunisch2019_SIAMJCO}, heat~\cite{ReinMohringDammKlar2020_DHN,KrugMehrmannSchmidt2020_DHN}, chemical reactions~\cite{SeymenYucelKarasozen2014_DCR,CasasRyllTroeltzsch2018_RD}, and biological systems~\cite{BongartiParkinsonWang2025_SIRRD,Yin2023optimal}.

Solving DEs in itself, in particular PDEs, can be cumbersome, and thus including one in an optimization problem yields additional difficulties. Two common principal approaches exist for solving optimal control problems, namely the discretize-then-optimize method, where one discretizes the problem and treats it as a nonlinear program (NLP)~\cite{Hinze2009OptimizationPDEConstraints}, and the optimize-then-discretize method, where one utilizes the adjoint equations and formulates a differential equation system that must be solved~\cite{troltzsch2010optimal}. Both approaches suffer from the same problem of rapidly increasing problem size with dimensions or discretization, thus requiring expensive and time-consuming computations.

One way to counter the expensive computations is to use surrogate models that can be used efficiently to replace the original system with a fast and inexpensive model. In recent years, the use of neural networks as surrogate models for control problems has gained attention~\cite{Molawi2023,verma2024neural, Alla2024, Tomasetto2024, Song2023admm}. As neural networks are inexpensive to evaluate and differentiable by design, they are an attractive choice as fast differentiable DE surrogates. One common and simple way to use neural networks in optimal control is to include the cost function in the training process together with the differential equation residuals~\cite{Lu2021, Molawi2023, Song2023admm, Demo2023, Alla2024, Tomasetto2024,barrystraume2025physics}. However, if the cost function changes, the neural network needs to be retrained. Neural operators avoid this by learning maps from (control) functions to state variables, instead of a single (control) function. Neural operators learn the solution operator and can therefore be trained once in advance and then used as a frozen surrogate for any cost function.

Neural operators have been effectively used as surrogate models for optimal control problems. For example, Wang et~al.~\cite{wang2021fast} used a Deep Operator Network (DeepONet) as a direct surrogate for the PDE and automatic differentiation to directly calculate the gradients of the cost, which they applied in a gradient descent optimization process. Margenberg et~al.~\cite{margenberg2024optimal} optimize a Dirichlet boundary control by gradient descent through a Fourier Neural Operator (FNO) in nonlinear optics. However, as noted in~\cite{luo2025efficient,yao2025difno}, inaccurate surrogate gradients create spurious minimizers of the surrogate problem. Prediction errors alone can also mislead the optimizer, with reported errors of the minimizer up to $80\,\%$ in neural-operator-driven topology optimization~\cite{jha2023corrector}. In our earlier work~\cite{lundqvist2025}, we stabilized the optimization process by adding the differential equation residual as a penalty to the cost and showed empirically that the penalty blocks exploitation of surrogate errors and stabilizes against spurious oscillations. Also, similar to~\cite{wang2021fast}, Hwang et~al.~\cite{Hwang2022} optimized the control by gradient descent through a frozen surrogate. Their surrogate is an autoencoder with one encoder for the control and two decoders, one for the state and one that reconstructs the control. They added the reconstruction error to the cost as a regularizer, which keeps the control in the region where the surrogate was trained, and they bounded the error of the optimal control by the operator error of the surrogate for a linear Poisson problem. In contrast, Yin et~al.~\cite{yin2024aonn} used neural operators to learn the forward and adjoint equations and used the two neural operators to solve the control problems together with a direct adjoint looping method. Cheng et~al.~\cite{cheng2025accelerating} improved the reliability of neural-operator gradients in PDE-constrained optimization through optimization-oriented training, a modified FNO, and periodic recalibration of the predicted state against a numerical solver. To our knowledge, none of these works~\cite{wang2021fast,Hwang2022,yin2024aonn,cheng2025accelerating,margenberg2024optimal,lundqvist2025} bounds the error of the resulting gradient or gives conditions under which an optimum of the surrogate problem is a stationary point of the true problem.

A frozen surrogate, like a neural operator, is only an approximation, and once trained it does not correct itself. The optimizer has no way of knowing this and treats the surrogate as the truth and minimizes the cost accordingly. The situation resembles an adversarial attack on a neural network (see, e.g.,~\cite{goodfellow2015adversarial}), with the optimizer in the role of the adversary. As we showed in our earlier work~\cite{lundqvist2025}, the cost can be lowered by moving to controls where the surrogate is inaccurate rather than where the true cost is low.  The control the optimizer returns can thereby be optimal for the surrogate but not for the original problem. Whether a frozen surrogate can be trusted for control thus comes down to two questions. First, does an optimum of the surrogate problem correspond to an optimum of the original one, and second, what determines how far apart the two can be?

The questions raised above are, however, older than neural operators. For classical reduced-order models, they have been studied thoroughly. For example, Alexandrov et~al.~\cite{alexandrov1998trust} established that optimizing over a sequence of approximate models converges to a stationary point of the true problem, through trust-region model management. Further, Tr\"oltzsch and Volkwein~\cite{troltzsch2009pod} and Kammann et~al.~\cite{kammann2013posteriori} give a posteriori error estimates for proper orthogonal decomposition that bound how far a reduced-order optimal control can lie from the true one. Qian et~al.~\cite{qian2017certified} showed that certified reduced-basis methods also carry such bounds on the cost and its gradient into a globally convergent optimization scheme. Klein and Ohlberger~\cite{klein2025multifidelity} obtained residual-based bounds for linear coercive parabolic problems on the objective and gradient, when the reduced model is replaced by a machine-learning model. These results rest on the fact that a reduced-order model inherits its structure from the equations it approximates. A projection-based model, for example, satisfies the projected equations exactly, retains their stability, and has a residual that bounds its error through a stability constant. A neural operator inherits no such structure. 

More recently, for neural-operator surrogates, Luo et~al.~\cite{luo2025efficient} bound the error of the backpropagated gradient by the operator's state error and control-Jacobian error, weighted by the cost's state sensitivity. Yao et~al.~\cite{yao2025difno} and Gong et~al.~\cite{gong2026shape} extend the analysis to stationary points under strong convexity. These works reduce the Jacobian error by training on derivative samples of the true operator, which they approximate with a high-fidelity model. These bounds use no structure of the equations, and their error quantities are measured against the true solution operator and cannot be evaluated during optimization. What is therefore missing is an analysis of physics-informed neural operators in terms of the residual, the quantity through which their training reintroduces the equations, giving a computable error measure that identifies exactly the part of the gradient error caused by the network's Jacobian and removes it without retraining.

In this paper, we give such an analysis for physics-informed neural operators, i.e., operators trained by minimizing the residual of the differential equation, when they are used as frozen surrogates in gradient-based optimal control. For such operators, the residual is the natural error measure as training drives it toward zero, and, unlike the state and derivative errors in~\cite{luo2025efficient,yao2025difno}, it can be evaluated at any control during optimization without the true solution operator. Residual-based a posteriori estimates are classical in numerical analysis and have recently been used to assess and correct the state predictions of neural operators~\cite{cao2023residual,qiu2025variationally,jha2023corrector}. 

Our analysis is carried out in function spaces, under the assumption that the differential equations are stable near the exact state, in the sense that the state error is bounded by a constant times the residual, and that the linearized equations and their adjoints are well posed. We give conditions under which accumulation points of surrogate iterates, or stationary points of the penalized surrogate problem with vanishing residual and stationarity defects, are stationary for the true problem. The bound on the gradient error contains one sensitivity term, which neither the residual penalty nor physics-informed training directly penalizes. We remove this sensitivity term by solving one additional linear adjoint equation at the surrogate state at each iteration. The correction requires no retraining and no derivative data. It applies to any trained operator whose prediction is regular enough for the equations and their linearization to be evaluated, and for which the linear adjoint equation at the prediction is well posed. For a physics-informed operator, the remaining error is then bounded by exactly the quantity its training minimizes, i.e., the physics residual. 

Specifically, we list our contributions as
\begin{itemize}
    \item We bound the state and cost error of a physics-informed neural operator by its physics residual (Lemma~\ref{lemma:residual} and Corollary~\ref{corollary:1}), and the error of the backpropagated gradient by the residual plus a sensitivity term that physics-informed training does not directly penalize (Lemmas~\ref{lemma:identity}--\ref{lemma:gradient_error} and Corollary~\ref{cor:adjoint_split}). Unlike the bounds of~\cite{luo2025efficient,yao2025difno}, every term is defined without the true solution operator and can be evaluated at any control, up to constants and at the cost of one linear adjoint solve.
    \item We give conditions under which an accumulation point of the surrogate iterates is a stationary point of the true problem (Theorem~\ref{thm:stationary_consistency}), quantify the sub-optimality at a stationary point of the penalized problem (Corollaries~\ref{cor:pmu_thm1} and~\ref{cor:pmu_sharp}), and bound the adjoint, and thereby the sensitivity term, by the residual and the state derivative of the cost (Corollary~\ref{cor:vanishing_adjoint}). Further, we show how Sobolev and Tikhonov regularization bounds the remaining error in the corresponding seminorm with a prefactor $C_P/\lambda$ (Proposition~\ref{prop:regularization_effect}).
    \item We propose the adjoint-corrected gradient method, which replaces backpropagation through the operator by a linear adjoint solve at the surrogate state, eliminating the sensitivity term and leaving a gradient error bounded by the residual alone (Corollary~\ref{cor:ac-grad}, Theorem~\ref{thm:ac} and Corollary~\ref{cor:ac-stat}). The method requires neither retraining nor derivative data and works with a conventionally trained physics-informed neural operator. Where residual-based corrections of neural operators~\cite{cao2023residual,jha2023corrector} improve the predicted state, ours targets the gradient that drives the optimizer.
    \item We state the discrete counterparts of all bounds under the corresponding discrete assumptions (Proposition~\ref{prop:finite_dim}) and illustrate them numerically for DeepONet and FNO surrogates on the Duffing oscillator, the Allen--Cahn equation, the 2-D semilinear elliptic equation and the 2-D stationary Navier--Stokes equations, where the adjoint-corrected gradient, at the best penalty of each method, reduces the control error by a factor of $4.6$ to $35$ in the five problems where the adjoint does not vanish.
    \item On the two 2-D PDE problems, we compare the adjoint-corrected gradient and backpropagation methods against a classical adjoint method, on the same hardware, with the same optimizer and to the same target accuracy. For a fair comparison we strengthen the classical adjoint method with inexact Newton steps and reuse of the Newton factorization, to improve the computational speed and efficiency. With a DeepONet, the adjoint-corrected gradient reaches a $2\,\%$ control error $1.1$ to $2.2$ times faster than the classical adjoint method for Navier--Stokes on the CPU. For the elliptic problem on the GPU, it is $1.8$ to $2.5$ times faster on the two coarser grids and not faster on the finest grid. Backpropagation has cheaper iterations, but it does not reach this accuracy. For Navier--Stokes, one backpropagation iteration on the GPU is $60$ to $488$ times cheaper than one classical iteration on the CPU. For the elliptic problem on the GPU, the factor is at most about two.
\end{itemize}

The remainder of the paper is organized as follows. Section~\ref{sec:background} states the optimal control problem and its Lagrangian and adjoint formulation, and introduces neural operators together with the two architectures used throughout, DeepONet and FNO. Section~\ref{sec:NO_for_OPC} formulates the surrogate problem with the residual penalty, describes the optimization loop that differentiates through the operator, i.e., the direct backpropagation method, and recalls the surrogate error that the penalty suppresses. Section~\ref{sec:theoretical_analysis} contains the analysis, including error bounds for the state, the cost, and the gradient, the effect of regularization, stationarity and convergence, the adjoint-corrected gradient method, and the transfer to finite-dimensional spaces. Section~\ref{sec:experiments} illustrates the state and gradient bounds empirically and evaluates finite-dimensional counterparts of the stationarity results on the Duffing oscillator, the Allen--Cahn equation, the 2-D semilinear elliptic PDE and the 2-D stationary Navier--Stokes equations. Further, for the 2-D PDE problems, the computational cost against a classical adjoint method is presented. Section~\ref{sec:conclusion} concludes the paper. The recovered controls and states for all experiments are collected in Appendix~\ref{app:solutions}, and Appendix~\ref{app:solvers} describes the reference solvers.

\section{Background}\label{sec:background}

In this section, we formulate the optimal control problem and describe the concept of a neural operator, after which we briefly present two common architectures, the DeepONet and FNO, which we use later in our experiments in Section~\ref{sec:experiments}.

\subsection{Mathematical Formulation}
Let $\Omega \subset \mathbb{R}^d$ be a bounded domain with spatial coordinates $x \in \Omega$, and let $\mathcal{T} = [0, T]$ be the time interval with $t \in \mathcal{T}$. We define the states $y\in\mathcal{Y}$, which are functions $y=y(x,t)$ of space and time, as solutions to the differential equations (PDE or ODE)
\begin{align} N(y) &= f(y, u, x, t) \quad \text{in } \Omega \times \mathcal{T}, \label{eq:dynamics} \\
B(y) &= g(x, t) \quad \text{on } \partial\Omega \times \mathcal{T}, \label{eq:boundary} \\ y(x, 0) &= h(x) \quad \text{in } \Omega, \label{eq:initial}
\end{align}
for a given control $u\in\mathcal{U}$, with $u=u(x,t)$. The state space $\mathcal{Y}$ is a Banach space and the control space $\mathcal{U}$ is a Hilbert space. The differential operator $N$ is a mapping $N: \mathcal{Y} \to \mathcal{Z}_\Omega$, where $\mathcal{Z}_\Omega$ is the target  Hilbert space. The term $f$ captures system nonlinearities as well as control coupling and may depend explicitly on $(x,t)$. Equations~\eqref{eq:dynamics}--\eqref{eq:initial} state the system pointwise. As a map between the function spaces, we write $f(y,u):=f(y,u,\cdot,\cdot)$, so that $f:\mathcal{Y}\times\mathcal{U}\to\mathcal{Z}_\Omega$. Similarly, $B: \mathcal{Y} \to \mathcal{Z}_{\partial\Omega}$ is the boundary condition operator with boundary data $g\in\mathcal{Z}_{\partial\Omega}$, and the initial trace $y(\cdot,0)$ is prescribed by the initial condition $h\in\mathcal{Z}_0$. The spaces $\mathcal{Z}_\Omega$, $\mathcal{Z}_{\partial\Omega}$ and $\mathcal{Z}_0$ are Hilbert spaces. For a given control $u\in\mathcal{U}$, the state $y\in\mathcal Y$ is determined implicitly through~\eqref{eq:dynamics}--\eqref{eq:initial}, and therefore depends on $u$. To simplify notation, we write $y$ instead of $y(u)$ whenever this dependence is clear from the context, and use the explicit notation $y(u)$ only when needed for emphasis. 

The optimal control problem, denoted as $\mathcal{P}$, is defined as:
\begin{align}\label{eq:OCP}
    (\mathcal{P}) \quad \min_{y \in \mathcal{Y}, u \in \mathcal{U}} \quad J(y, u) &:= \int_{0}^{T}\int_{\Omega} L(y, u, x, t) \, dxdt\\ &+ \int_{\Omega} E(y(x,T), x) \, dx \notag \\
    \text{subject to} \quad & \text{\eqref{eq:dynamics}--\eqref{eq:initial}}, \notag
\end{align}
where the mapping $L:\mathbb{R}^n\times\mathbb{R}^m\times\Omega\times\mathcal{T}\to\mathbb{R}$ is the running cost, evaluated in~\eqref{eq:OCP} at the values $y(x,t)$ and $u(x,t)$, and $E:\mathbb{R}^n\times\Omega\to\mathbb{R}$ is the terminal cost, with $n$ and $m$ the dimensions of the state and control values. We seek a pair $(y, u) \in \mathcal{Y} \times \mathcal{U}$ that minimizes $J:\mathcal{Y}\times\mathcal{U}\to\mathbb{R}$. 

\subsection{Lagrangian and Adjoint Formulation}
To characterize first-order optimality conditions, we write~\eqref{eq:dynamics}--\eqref{eq:initial} as one equation. The boundary and initial conditions are not imposed on the state space $\mathcal{Y}$ but are part of the constraint operator $F:\mathcal{Y}\times\mathcal{U}\to\mathcal{Z}:=\mathcal{Z}_\Omega\times\mathcal{Z}_{\partial\Omega}\times\mathcal{Z}_0$,
\begin{equation}\label{eq:F_components}
F(y,u):=\begin{pmatrix} N(y)-f(y,u)\\ B(y)-g\\ y(\cdot,0)-h\end{pmatrix}.
\end{equation}
For an ODE, the boundary component is absent. For a given control $u\in\mathcal{U}$, the corresponding state $y\in\mathcal{Y}$ satisfies
\begin{equation}\label{eq:implicit}
F(y,u)=0.
\end{equation}

We define the Lagrangian functional by
\begin{equation}\label{eq:lagrangian}
\mathscr{L}(y,u,p)
:=
J(y,u)
+
\langle p, F(y,u)\rangle_{\mathcal{Z}^*,\mathcal{Z}},
\end{equation}
where $p\in\mathcal{Z}^*$ is the adjoint variable and $\langle \cdot,\cdot\rangle_{\mathcal{Z}^*,\mathcal{Z}}$ denotes the duality pairing between $\mathcal{Z}^*$ and $\mathcal{Z}$.

Assuming that $F$ and $J$ are Fr\'echet differentiable, the stationarity condition of the Lagrangian with respect to the state variable $y$ yields the abstract adjoint equation
\begin{equation}\label{eq:adjoint_abstract}
D_yF(y,u)^*p + D_yJ(y,u) = 0
\qquad \text{in } \mathcal{Y}^*,
\end{equation}
where $D_yF(y,u)^*:\mathcal{Z}^*\to\mathcal{Y}^*$ denotes the adjoint of the partial Fr\'echet derivative of $F$ with respect to $y$, and $D_yJ(y,u)\in\mathcal{Y}^*$ denotes the partial Fr\'echet derivative of $J$ with respect to $y$.

Similarly, the derivative of the Lagrangian with respect to the control variable $u$ is given by
\begin{equation}\label{eq:lagrangian_u_derivative}
D_u\mathscr{L}(y,u,p)
=
D_uJ(y,u) + D_uF(y,u)^*p
\qquad \text{in } \mathcal{U}^*,
\end{equation}
where $D_uF(y,u)^*:\mathcal{Z}^*\to\mathcal{U}^*$ denotes the adjoint of the partial Fr\'echet derivative of $F$ with respect to $u$. Hence, once the state equation and the adjoint equation are solved, the derivative of the reduced objective with respect to the control can be expressed in terms of $y$ and $p$ through~\eqref{eq:lagrangian_u_derivative}.

\subsection{Neural and Solution Operators}
We assume that the system~\eqref{eq:dynamics}--\eqref{eq:initial} has a unique solution $y\in\mathcal{Y}$ for every control $u$ in an open subset of $\mathcal{U}$ that contains the controls of interest. We define the exact solution operator $G$ on this open subset, and write $G: \mathcal{U} \to \mathcal{Y}$ for simplicity, as
\begin{equation}\label{eq:solution_operator}
G(u)(x,t) = y(x,t).
\end{equation}
We approximate $G$ using a neural operator, denoted as $G_\theta: \mathcal{U} \to \mathcal{Y}$, parameterized by a vector of weights $\theta \in  \mathbb{R}^{n_\theta}$. Formally, for a given control $u$, the neural operator predicts an approximate state $y_\theta \approx y$, evaluated at space-time coordinates $(x,t)$ as:
\begin{equation}\label{eq:NO_solution_operator}
G_\theta(u)(x,t) = y_\theta(x,t).
\end{equation}
In what follows, $G_\theta(u)\in\mathcal{Y}$ denotes the predicted state as a function, and $G_\theta(u)(x,t)$ its value at $(x,t)$. Fitting the parameters of the neural operator, i.e., training the neural operator, is performed by minimizing a loss function composed of a data-driven loss term $\norm{y-y_\theta}^2$ or differential equation residual terms, also known as the physics loss or residual loss. Both a data-driven loss and a physics loss can be used simultaneously in training. 

We define the dynamics residual $\mathcal{R}_{\theta,\mathrm{dyn}}$, the boundary residual $\mathcal{R}_{\theta,\mathrm{bc}}$ and the initial condition residual $\mathcal{R}_{\theta,\mathrm{ic}}$ as follows
\begin{align} 
\mathcal{R}_{\theta,\mathrm{dyn}} &:= N(y_\theta) - f(y_\theta, u), \label{eq:res_dyn} \\
\mathcal{R}_{\theta,\mathrm{bc}} &:= B(y_\theta) - g, \label{eq:res_bnd} \\
\mathcal{R}_{\theta,\mathrm{ic}} &:= y_\theta(\cdot, 0) - h, \label{eq:res_init} 
\end{align}
where the subscript $\theta$ indicates that the residuals are evaluated at the predicted state $y_\theta=G_\theta(u)$. Together, they form the residual of the full system~\eqref{eq:dynamics}--\eqref{eq:initial}, i.e., the three components of~\eqref{eq:F_components} evaluated at $y_\theta$,
\begin{equation}\label{eq:res_full}
\mathcal{R}_\theta := F(y_\theta,u) = \bigl(\mathcal{R}_{\theta,\mathrm{dyn}},\,\mathcal{R}_{\theta,\mathrm{bc}},\,\mathcal{R}_{\theta,\mathrm{ic}}\bigr),
\end{equation}
which is the residual used throughout Section~\ref{sec:theoretical_analysis}.

To train the parameters $\theta$, we minimize a total loss function $\mathcal{L}(\theta)$ over a dataset of $N$ input controls $\{u^{(i)}\}_{i=1}^N$. The loss combines the error from available data with the physical consistency enforced by the residuals. The optimization problem is given by:
\begin{equation}\label{eq:total_loss}\min_{\theta} \quad \mathcal{L}(\theta) := \frac{1}{N} \sum_{i=1}^{N} \left( \mathcal{L}_{\mathrm{data}}^{(i)} + \beta\mathcal{L}_{\mathrm{physics}}^{(i)} \right),\end{equation}
where $\beta\geq0$ and the individual loss components for the $i$-th sample are
\begin{align}
 \mathcal{L}_{\mathrm{data}}^{(i)} ={}& \bigl\| y_{\theta}(u^{(i)}) - y_{\mathrm{ref}}(u^{(i)}) \bigr\|^2,\label{eq:loss_data} \ \\
\mathcal{L}_{\mathrm{physics}}^{(i)} ={}& \bigl\| \mathcal{R}_{\theta,\mathrm{dyn}}(u^{(i)}) \bigr\|^2 + \alpha_{\mathrm{bc}} \bigl\| \mathcal{R}_{\theta,\mathrm{bc}}(u^{(i)}) \bigr\|^2\label{eq:loss_phys}\\ 
&+ \alpha_{\mathrm{ic}} \bigl\| \mathcal{R}_{\theta,\mathrm{ic}}(u^{(i)}) \bigr\|^2 .\notag
\end{align}
Here, $y_{\mathrm{ref}}(u^{(i)})$ is the ground truth state (if available), and $\alpha_{\mathrm{bc}}, \alpha_{\mathrm{ic}} > 0$ are weighting parameters that balance the boundary and initial condition constraints relative to the PDE residual $\mathcal{R}_{\theta,\mathrm{dyn}}$. In practice, the neural operator parameters $\theta$ can be fitted by considering only the physics loss as in physics-informed DeepONets~\cite{wang2021learning} and physics-informed neural operators~\cite{li2024physics}. Further, the residual can be evaluated for any trained operator, whether trained on data, on the residual, or both, making it a natural error measure and stabilizer in Section~\ref{sec:theoretical_analysis}. 

\subsection{Architectures: DeepONet and FNO}\label{sec:architectures}

The DeepONet of Lu et~al.~\cite{lu2021learning}, based on the universal approximation theorem for nonlinear operators~\cite{chen1995universal}, parameterizes the solution operator $G_\theta:\mathcal{U}\to \mathcal{Y}$ by two parallel sub-networks (Figure~\ref{fig:arch_don}). The branch, $b:\mathbb{R}^m\to\mathbb{R}^K$, receives as input a discrete representation of the input function obtained by evaluating $u$ at $m$ fixed sensor points $\{(x_j,t_j)\}_{j=1}^m$. However, in the function-space analysis of Section~\ref{sec:theoretical_analysis}, the sensor values are replaced by bounded linear observations of $u$ (Remark~\ref{rem:observations}). The trunk, $\tau:\Omega\times\mathcal{T}\to\mathbb{R}^K$, takes as input the continuous space-time coordinate $(x,t)$. The output is the inner product of the two latent vectors:
\begin{equation}\label{eq:deeponet_approx}
  G_\theta(u)(x,t) = \sum_{k=1}^{K} b_k(u)\,\tau_k(x,t),
\end{equation}
where $K$ is the shared embedding dimension and $b_k(u)$ denotes the $k$th branch output for the sensor values of $u$. Both networks, $b$ and $\tau$, are flexible in their own neural network architecture. The most common and simplest architecture is the $L_b$ layered feedforward network with hidden layers
\begin{align}\label{eq:fully_connected_nn}
z_{l} = W_{l} h_{l-1} + b_{l},
\end{align}
and activations
\begin{equation}\label{eq:fully_connected_nn_activation}
h_{l} = \sigma(z_{l}),
\end{equation}
where $\sigma$ is an activation function. The initial input is the vector of sensor values $h_0 = (u(x_j,t_j))_{j=1}^m$ for the branch and $h_0 = (x,t)$ for the trunk. The final output of the last layer $z_{L_b}$ is an $\mathbb{R}^K$ vector. The output of the last layer is not passed through an activation function. Further, the network architectures of the branch and trunk can be chosen accordingly, e.g., as a fully connected neural network or a convolutional neural network (see, for example,~\cite{he2023novel,lu2022comprehensive,mei2024fully,wu2024capturing}). 

Because the trunk takes $(x,t)$ as a continuous input, spatial and temporal derivatives $\partial_t G_\theta(u)$ and $\partial_x G_\theta(u)$ are obtained analytically by differentiating $\tau$ via automatic differentiation. This is essential for evaluating the physics residual $\mathcal{R}_\theta$ used both in the training loss~\eqref{eq:loss_phys} and in the penalized cost $J_\mu$ of $\mathcal{P}_\mu$ introduced in the upcoming Section~\ref{sec:NO_for_OPC}. For more background on DeepONets, extensions, applications, and convergence analysis, we refer to~\cite{lu2022comprehensive,goswami2022physics}.

Another neural operator, the FNO, by Li et~al.~\cite{li2021fourier} parameterizes the solution operator directly in the spectral domain and admits universal approximation guarantees~\cite{kovachki2021universal} including simultaneous approximation of the operator and its Fréchet derivative~\cite{yao2025difno}. The architecture of the FNO consists of a lifting layer, $V$, that embeds the input function into a higher-dimensional latent space, followed
by $L$ Fourier layers and a projection layer, $Q$, that returns to the
output space (Figure~\ref{fig:arch_fno}). The lifting layer and projection layers are typically chosen as feedforward networks as described in~\eqref{eq:fully_connected_nn} and~\eqref{eq:fully_connected_nn_activation}. Each Fourier layer combines a pointwise linear transform with a
global spectral convolution truncated to the $k_{\max}$ lowest
modes, compactly written as
\begin{equation}\label{eq:fno_approx}
    v_{l+1} = \sigma\bigl(W_l\, v_l +
    \mathcal{F}^{-1}(R_l \cdot \mathcal{F}(v_l))\bigr),
\end{equation}
where $\mathcal{F}$ is the Fourier transform, $R_l$ are the
learnable spectral weights at layer $l$, $W_l$ is a pointwise
linear map, and $\sigma$ is the activation. The lifting and
projection maps, the number of Fourier layers $L$, and the
truncation $k_{\max}$ are flexible architectural choices, and
typically the architecture is chosen according to the problem.

In contrast to the DeepONet, the FNO takes no continuous coordinate $(x,t)$ as input. Instead, the FNO acts on discrete field representations, so the spatial and temporal derivatives $\partial_t G_\theta(u)$ and $\partial_x G_\theta(u)$ needed for the physics residual~\eqref{eq:res_dyn} are obtained from the grid representation by spectral differentiation or finite differences rather than by automatic differentiation. Derivatives with respect to the control $u$ are, however, obtained by automatic differentiation for both architectures. For more information about FNOs we refer to~\cite{li2021fourier,kovachki2021universal}.

\begin{figure}[t]
  \centering
  \begin{subfigure}[t]{0.99\columnwidth}
    \centering
    \resizebox{0.99\columnwidth}{!}{\definecolor{aorange}{HTML}{FD4F00}
\definecolor{aamber}{HTML}{F5B041}
\definecolor{abrown}{HTML}{8C3A00}
\definecolor{ablue}{HTML}{2E5C8A}
\colorlet{netfill}{aorange!13}\colorlet{netdraw}{aorange}
\colorlet{opfill}{white}\colorlet{opdraw}{aorange}\colorlet{arrcol}{black!80}
\begin{tikzpicture}[
    >={Latex[length=1.6mm,width=1.4mm]},
    every node/.style = {font=\footnotesize},
    netbox/.style = {
        draw=netdraw, rounded corners=2pt, thick,
        minimum width=15mm, minimum height=8.5mm,
        align=center, fill=netfill,
    },
    op/.style = {
        circle, draw=opdraw, thick, inner sep=0pt, minimum size=5mm, fill=opfill,
    },
    arr/.style = {-Latex, thick, color=arrcol},
    sensor/.style = {
        circle, fill=black, inner sep=0pt, minimum size=1.4mm,
    },
]

\node              (u_in)  at (1.0,  1.0) {$u$};
\node              (xt_in) at (1.0, -1.0) {$(x,t)$};

\node[netbox] (branch) at (3.7,  1.0) {Branch $b$};
\node[netbox] (trunk)  at (3.7, -1.0) {Trunk $\tau$};

\node (b_out) at (5.9,  1.0) {$b(u)\!\in\!\mathbb{R}^K$};
\node (t_out) at (5.9, -1.0) {$\tau(x,t)\!\in\!\mathbb{R}^K$};

\node[op] (ip)  at (7.5,  0.0) {$\Sigma$};
\node     (out) at (9.5, 0.0) {$y_\theta(x,t)$};

\draw[arr] (u_in)  -- (branch.west);
\draw[arr] (xt_in) -- (trunk.west);
\draw[arr] (branch) -- (b_out);
\draw[arr] (trunk)  -- (t_out);
\draw[arr] (b_out.east) -| (ip.north);
\draw[arr] (t_out.east) -| (ip.south);
\draw[arr] (ip) -- (out);

\end{tikzpicture}}
    \caption{DeepONet --- the input function $u$ is sampled at $m$
      sensor points and fed to the branch $b$, while the trunk
      $\tau$ takes the continuous query coordinate $(x,t)$. The
      output is the inner product of the two latent vectors.}
    \label{fig:arch_don}
  \end{subfigure}
  \\[10pt]
  \begin{subfigure}[t]{0.99\columnwidth}
    \centering
    \resizebox{0.99\columnwidth}{!}{\definecolor{aorange}{HTML}{FD4F00}
\definecolor{aamber}{HTML}{F5B041}
\definecolor{abrown}{HTML}{8C3A00}
\definecolor{ablue}{HTML}{2E5C8A}
\colorlet{netfill}{ablue!12}\colorlet{netdraw}{ablue}\colorlet{liftfill}{ablue!5}
\colorlet{subfill}{white}\colorlet{subdraw}{ablue}\colorlet{opfill}{white}\colorlet{opdraw}{ablue}
\colorlet{arrcol}{black!80}\colorlet{detaildraw}{ablue!60}
\begin{tikzpicture}[
    >={Latex[length=1.6mm,width=1.4mm]},
    every node/.style = {font=\footnotesize},
    netbox/.style = {
        draw=netdraw, rounded corners=2pt, thick,
        minimum width=12mm, minimum height=8.5mm,
        align=center, fill=liftfill,
    },
    flayer/.style = {
        draw=netdraw, rounded corners=2pt, thick,
        minimum width=10mm, minimum height=8.5mm,
        align=center, fill=netfill,
    },
    subbox/.style = {
        draw=subdraw, rounded corners=2pt, thick,
        minimum width=9mm, minimum height=5.5mm,
        align=center, fill=subfill,
    },
    op/.style = {
        circle, draw=opdraw, thick, inner sep=0pt, minimum size=5mm, fill=opfill,
    },
    arr/.style = {-Latex, thick, color=arrcol},
]

\node               (u_in)  at (0.0, 0)    {$u(x,t)$};
\node[netbox]       (lift)  at (1.7, 0)    {$V$};
\node[flayer]       (f1)    at (3.5, 0)    {Fourier\\layer 1};
\node               (dots)  at (5.2, 0)    {$\cdots$};
\node[flayer]       (fL)    at (6.7, 0)    {Fourier\\layer $L$};
\node[netbox]       (proj)  at (8.2, 0)   {$Q$};
\node               (y_out) at (10.0, 0)   {$y_\theta(x,t)$};

\draw[arr] (u_in) -- (lift);
\draw[arr] (lift) -- (f1);
\draw[arr] (f1)   -- (dots);
\draw[arr] (dots) -- (fL);
\draw[arr] (fL)   -- (proj);
\draw[arr] (proj) -- (y_out);

\begin{scope}[font=\scriptsize]
\node (vl)   at (0.6, -1.9) {$v_\ell$};
\coordinate (split) at (1.1, -1.9);

\node[subbox] (Ff) at (2.3, -1.45) {$\mathcal{F}$};
\node[subbox] (Rl) at (3.7, -1.45) {$R_\ell\,\cdot$};
\node[subbox] (Fi) at (5.1, -1.45) {$\mathcal{F}^{-1}$};

\node[subbox] (Wl) at (3.7, -2.35) {$W_\ell\,\cdot$};

\node[op]     (sum)  at (6.3, -1.9) {$+$};
\node[subbox] (sig)  at (7.4, -1.9) {$\sigma$};
\node         (vlp1) at (8.5, -1.9) {$v_{\ell+1}$};

\draw[arr] (vl) -- (split);
\draw[arr] (split) |- (Ff);
\draw[arr] (split) |- (Wl);
\draw[arr] (Ff) -- (Rl);
\draw[arr] (Rl) -- (Fi);
\draw[arr] (Fi) -| (sum);
\draw[arr] (Wl) -| (sum);
\draw[arr] (sum) -- (sig);
\draw[arr] (sig) -- (vlp1);

\node[draw=detaildraw, dashed, rounded corners=2pt, inner sep=3mm,
      fit=(vl) (Ff) (Rl) (Fi) (Wl) (sum) (sig) (vlp1),
      ]
      (detail) {};
\end{scope}

\draw[dashed, detaildraw] (fL.south west) -- (detail.north west);
\draw[dashed, detaildraw] (fL.south east) -- (detail.north east);

\end{tikzpicture}}
    \caption{FNO --- a lifting layer maps the input field into a
      higher-dimensional latent space, $L$ Fourier layers apply the
      spectral update of~\eqref{eq:fno_approx}, and a projection
      layer returns to the output space; the dashed box shows the
      detail of one Fourier layer.}
    \label{fig:arch_fno}
  \end{subfigure}
  \caption{Schematic of the two neural-operator architectures used in this paper.}
  \label{fig:no_archs}
\end{figure}

\section{Neural Operators for Optimal Control}\label{sec:NO_for_OPC}
Gradient-based optimization through a frozen neural operator is the approach common to the works discussed in Section~\ref{sec:introduction}, where the neural operator replaces the differential equation, and the gradient of the cost with respect to the control is obtained by automatic differentiation through it~\cite{wang2021fast, Hwang2022,cheng2025accelerating,margenberg2024optimal}. These works keep the loop stable by different means. The control is parameterized by a control network in~\cite{wang2021fast} and by a few physical pulse parameters in~\cite{margenberg2024optimal}. A reconstruction regularizer is used in~\cite{Hwang2022}, and a solver recalibration in~\cite{cheng2025accelerating}. In contrast, we stabilized this loop in~\cite{lundqvist2025} with a penalty on the residual of the differential equation, and showed that without the penalty the optimizer exploits surrogate errors.

Following that work, we define the approximate unconstrained optimization problem, denoted as $\mathcal{P}_\mu$, where we replace the exact solution operator with the neural operator $G_\theta$. The objective is to minimize the cost functional augmented by the physics residuals:
\begin{equation}\label{eq:penalized_problem}
(\mathcal{P}_\mu) \quad \min_{u \in \mathcal{U}} J_\mu(u) := J(G_\theta(u),u) + \mu \norm{\mathcal{R}_\theta}^2_\mathcal{Z},
\end{equation}
where $\mu \ge 0$ is the penalty parameter enforcing physical consistency, and the residuals $\mathcal{R}_\theta$ depend on $G_\theta(u)$ as defined in~\eqref{eq:res_full}. Since the neural operator $G_\theta$ is a composition of differentiable operations (e.g., linear layers and smooth activation functions), the penalized objective functional $J_\mu(u)$ is differentiable with respect to the control input $u$ in a discrete setting. In the infinite-dimensional function-space setting of Section~\ref{sec:theoretical_analysis}, differentiability of $G_\theta$ on $\mathcal{U}$ is an assumption that we state there. 

\begin{figure}[t]
  \centering
  \resizebox{0.99\columnwidth}{!}{\definecolor{aorange}{HTML}{FD4F00}
\definecolor{aamber}{HTML}{F5B041}
\definecolor{abrown}{HTML}{8C3A00}
\definecolor{ablue}{HTML}{2E5C8A}
\colorlet{netfill}{aorange!13}\colorlet{netdraw}{aorange}
\colorlet{varfill}{white}\colorlet{vardraw}{black!80}\colorlet{eqfill}{white}\colorlet{eqdraw}{black!45}
\colorlet{labcol}{black!75}\colorlet{arrcol}{black!80}\colorlet{keycol}{aorange}\colorlet{keytext}{aorange!80!black}
\begin{tikzpicture}[
    >={Latex[length=1.6mm,width=1.4mm]},
    every node/.style = {font=\footnotesize},
    var/.style = {
        circle, draw=vardraw, thick, inner sep=1pt, minimum size=7mm, fill=varfill,
    },
    netbox/.style = {
        draw=netdraw, rounded corners=2pt, thick,
        minimum width=15mm, minimum height=8.5mm,
        align=center, fill=netfill,
    },
    eqbox/.style = {
        draw=eqdraw, dashed, rounded corners=2pt, thick,
        inner sep=4pt, align=center, fill=eqfill,
    },
    lab/.style = {font=\scriptsize, text=labcol},
    arr/.style = {-Latex, thick, color=arrcol},
    keyarr/.style = {-Latex, thick, color=keycol},
]

\node[var]    (u)  at (0.7, 3.5) {$u$};
\node[lab, above=2pt of u] {control};
\node[netbox] (no) at (2.5, 3.5) {$G_\theta$};
\node[lab, above=2pt of no] {neural operator};
\node[var]    (y)  at (4.3, 3.5) {$y_\theta$};
\node[lab, above=2pt of y] {state};
\node[eqbox, anchor=east] (cost) at (9.55, 3.5) {
    $J_\mu(u) = J(y_\theta,u) + \mu\|\mathcal{R}_\theta\|_{\mathcal{Z}}^{2}$\\[1pt]
    $\mathcal{R}_\theta = F(y_\theta,u)$};
\node[lab, above=2pt of cost] {penalized cost};

\node[eqbox, anchor=east] (grad) at (9.55, 1.15) {
    $g = D_u^{NO}J(u) + 2\mu\,(D_u\mathcal{R}_\theta)^{*}\mathcal{R}_\theta$};
\node[lab, below=2pt of grad] {backpropagated gradient};
\node[eqbox] (upd) at (2.3, 1.15) {$u \,\leftarrow\, u - \eta\, g$};
\node[lab, below=2pt of upd] {optimization step};

\draw[arr] (u)  -- (no);
\draw[arr] (no) -- (y);
\draw[arr] (y)  -- (cost);
\draw[keyarr] (cost.south) -- (cost.south |- grad.north)
    node[midway, right=3pt, font=\scriptsize, align=left, text=keytext]
    {Backpropagation\\through $G_\theta$};
\draw[arr] (grad) -- (upd);
\draw[arr] (upd.west) -| (u.south);

\end{tikzpicture}}
  \caption{The baseline surrogate-based optimization loop
    (Section~\ref{sec:NO_for_OPC}): the gradient of the penalized cost
    $J_\mu$ is obtained by automatic differentiation backpropagated
    through the neural operator $G_\theta$.}
  \label{fig:method_backprop}
\end{figure}
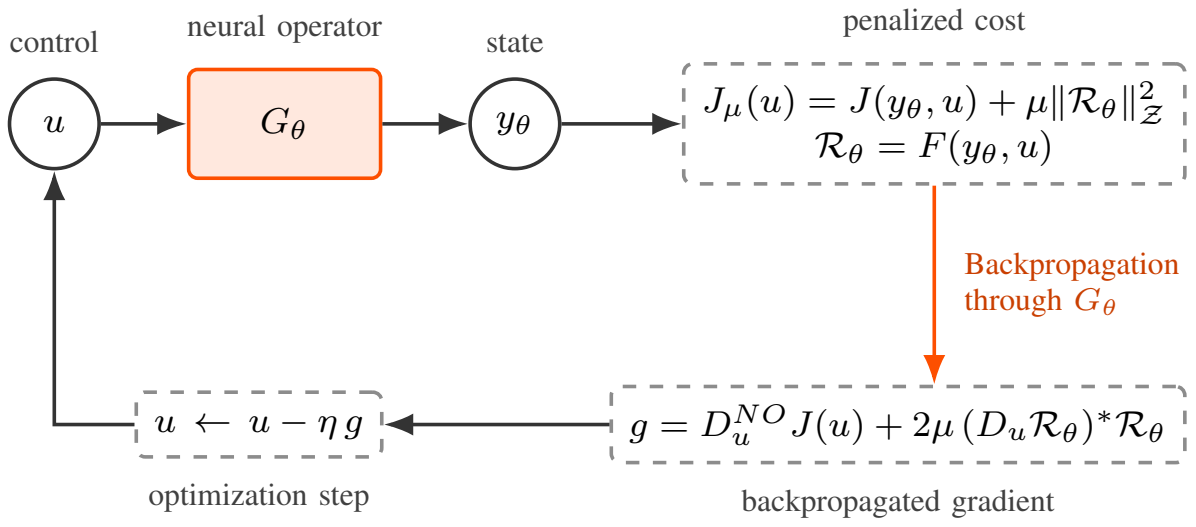

We seek the optimal control $u^\star$ by fixing the network parameters $\theta$ and minimizing $J_\mu$ via an iterative gradient-based optimization method. In each iteration $k$, the gradient of the objective with respect to the control, $\nabla_u J_\mu(u_k)$, is computed using automatic differentiation backpropagated through the neural operator. The control is then updated using a descent step, such as:
\begin{equation}\notag
u_{k+1} = u_k - \eta_k \nabla_u J_\mu(u_k),
\end{equation}
where $\eta_k > 0$ is the step size and the gradient $\nabla_u J_\mu(u_k)\in\mathcal{U}$ is identified with the derivative $D_u J_\mu(u_k)\in\mathcal{U}^*$. This approach effectively treats the pre-trained neural operator as a differentiable surrogate for the differential equation, allowing the use of efficient off-the-shelf unconstrained optimizers (e.g., L-BFGS or Adam) to solve the control problem without repeatedly querying a numerical DE solver. The method requires a forward pass, evaluation of the residuals, automatic differentiation, and an update. We refer to this method as the direct backpropagation method (Figure~\ref{fig:method_backprop}) and summarize it in the following steps:

\begin{enumerate}
  \item \textbf{Forward pass:}
  \begin{equation}\notag
    y_\theta = G_\theta(u).
  \end{equation}

  \item \textbf{Residual:}
  \begin{equation}\notag
    \mathcal{R}_\theta(u) = F(y_\theta, u).
  \end{equation}

  \item \textbf{Backpropagated gradient} (differentiation through $G_\theta$):
  \begin{equation}\notag
    D^{\mathrm{NO}}_u J(u)
    = D_uG_\theta(u)^*D_yJ(y_\theta,u)+D_uJ(y_\theta,u).
  \end{equation}

  \item \textbf{Penalty gradient and update:} with step size $\eta > 0$,
  \begin{equation}\notag
    g = D^{\mathrm{NO}}_u J(u)
      + 2\mu\,\bigl(D_u \mathcal{R}_\theta(u)\bigr)^{*} \mathcal{R}_\theta(u),
  \end{equation}
  \begin{equation}\notag
    u \;\leftarrow\; u - \eta\, g.
  \end{equation}
\end{enumerate}

The penalty $\mu\|\mathcal{R}_\theta\|_{\mathcal{Z}}^2$ in $\mathcal{P}_\mu$ counteracts a specific failure mode. Without it, the optimizer can decrease $J(G_\theta(u),u)$ along directions that exploit the neural operator's approximation errors rather than improving the true cost, hence the following definition.

\begin{definition}[{[\citen{lundqvist2025}, Def.~3.5]}]\label{definition_cheating_direction}
A direction $d\in\mathcal{U}$ at a point $u$ is called a cheating direction if
\begin{equation}\notag
(D^{\mathrm{NO}}_u J(u),\, d)_{\mathcal{U}} < 0 \quad \text{and} \quad (D_u \|\mathcal{R}_\theta(u)\|_{\mathcal{Z}}^2,\, d)_{\mathcal{U}} > 0,
\end{equation}
i.e., the cost functional decreases along $d$ while the residual penalty increases. Here, $(\cdot,\cdot)_{\mathcal{U}}$ denotes the inner product of $\mathcal{U}$, with the derivatives identified with their gradients in $\mathcal{U}$ as above.
\end{definition}

Definition~\ref{definition_cheating_direction} gives a residual-based indicator of directions along which the optimizer may exploit surrogate errors. It is a proxy, i.e., an imperfect criterion for such directions, since a descent direction of the true cost can also increase the residual. Cheating directions exist, because $D^{\mathrm{NO}}_u J(u)$ and $D_u\|\mathcal{R}_\theta(u)\|_{\mathcal{Z}}^2$ are derivatives of different functionals and are not collinear in general. We state this formally as a proposition.

\begin{proposition}[{[\citen{lundqvist2025}, Prop.~3.6]}]\label{prop:cheating_direction}
Let $D^{\mathrm{NO}}_u J(u)\neq 0$ and $D_u \|\mathcal{R}_\theta(u)\|_{\mathcal{Z}}^2\neq 0$. Further, let $D^{\mathrm{NO}}_u J(u)\neq c\, D_u \|\mathcal{R}_\theta(u)\|_{\mathcal{Z}}^2$ for any constant $c\neq 0$. Then there exists a cheating direction $d$ as in Definition~\ref{definition_cheating_direction}.
\end{proposition}
\begin{proof}
We refer to the proof of~\cite[Prop.~3.6]{lundqvist2025}.
\end{proof}
The cheating direction is analogous to an adversarial perturbation in a common machine learning framework~\cite{goodfellow2015adversarial}. Here, the gradient descent optimizer serves as the adversary and is free to exploit surrogate errors for minimizing the cost functional $J$. Further, as noted in~\cite{luo2025efficient,yao2025difno}, inaccurate surrogate gradients create spurious minimizers.

The penalty suppresses cheating directions locally. For a given cheating direction $d$ at $u$, there is a threshold $\mu^*$ beyond which $d$ is no longer a descent direction of $J_\mu$. We formalize this in the following corollary.

\begin{corollary}[{[\citen{lundqvist2025}, Cor.~3.8]}]\label{cor:suppression}
Let $d$ be a cheating direction at $u$ in the sense of
Definition~\ref{definition_cheating_direction}. Then for every $\mu>\mu^*$, where
\begin{equation}\notag
\mu^\ast := \frac{-\,(D^{\mathrm{NO}}_u J(u),\, d)_{\mathcal{U}}}
                 {(D_u \|\mathcal{R}_\theta(u)\|_{\mathcal{Z}}^2,\, d)_{\mathcal{U}}} > 0,
\end{equation}
the direction $d$ is no longer a descent direction of $J_\mu$, since
\begin{align}\notag
(D_u J_\mu(u),\, d)_{\mathcal{U}}
&= (D^{\mathrm{NO}}_u J(u),\, d)_{\mathcal{U}}
  + \mu\,(D_u \|\mathcal{R}_\theta(u)\|_{\mathcal{Z}}^2,\, d)_{\mathcal{U}}\\
&> 0 .\label{eq:suppression}
\end{align}
\end{corollary}
\begin{proof}
The result follows directly by solving for $\mu$ from the right-hand side of~\eqref{eq:suppression}~\cite{lundqvist2025}.
\end{proof}
From Corollary~\ref{cor:suppression}, the threshold $\mu^*$ depends on $u$ and $d$, so no fixed $\mu$ suppresses all cheating directions at all controls. In practice, $\mu$ is therefore a tuning parameter. A small $\mu$ leaves cheating directions open, while a large $\mu$ lets the penalty dominate the cost.

To summarize, the method of this section is the surrogate-based optimization loop used throughout the literature, stabilized by the residual penalty of~\cite{lundqvist2025}, which suppresses cheating directions (Proposition~\ref{prop:cheating_direction}, Corollary~\ref{cor:suppression}). None of these works, ours included, connects $\mathcal{P}_\mu$ to $\mathcal{P}$ through the residual. Closely related, the work in~\cite{luo2025efficient,yao2025difno,gong2026shape} bounds the gradient error of the unpenalized problem through state and derivative errors. The next section connects $\mathcal{P}_\mu$ to $\mathcal{P}$ through the residual.

\section{Theoretical Analysis}\label{sec:theoretical_analysis}
\subsection{Preliminaries}
In our theoretical analysis, we start by considering continuous domains and later derive the corresponding bounds of the discrete representations. This is motivated by the fact that neural operators approximate maps between function spaces. For example, the DeepONet can be evaluated at any space-time point $(x,t)\in \Omega \times\mathcal{T}$, where $\Omega$ is the spatial domain of the DE and $\mathcal{T}$ is the time domain.

We take $\mathcal{U}:=L^2(\Omega\times\mathcal{T})$ as the Hilbert space in which gradients and errors are measured, with $\mathcal{U}:=L^2(\Omega)$ for stationary problems, $\mathcal{U}:=L^2(\mathcal{T})$ for ODEs, and the corresponding product space for vector-valued controls. The admissible set $\mathcal{U}_{ad}\subset\mathcal{U}$ is a bounded set on which all subsequent estimates are stated. It lies in the open subset of $\mathcal{U}$ on which $G$ is defined. The optimization problems are unconstrained, and $\mathcal{U}_{ad}$ only delimits the region in which the estimates hold and on which the constants of Assumptions~\ref{assumption_2}--\ref{assumption_3} are assumed to be uniform. No other constraints are imposed on the controls.

The spaces $\mathcal{Y}$ and $\mathcal{Z}=\mathcal{Z}_\Omega\times\mathcal{Z}_{\partial\Omega}\times\mathcal{Z}_0$ depend on the differential equation. For time-dependent problems, they are evolution spaces, i.e., spaces of functions of time with values in a spatial function space. The space $\mathcal{Y}$ contains functions regular enough for $N$, $B$ and the initial trace to be defined, $\mathcal{Z}_{\partial\Omega}$ and $\mathcal{Z}_0$ are the corresponding boundary and initial trace spaces, and $\mathcal{Z}$ carries the product norm, i.e., $\|(z_\Omega,z_{\partial\Omega},z_0)\|_{\mathcal{Z}}^2=\|z_\Omega\|_{\mathcal{Z}_\Omega}^2+\|z_{\partial\Omega}\|_{\mathcal{Z}_{\partial\Omega}}^2+\|z_0\|_{\mathcal{Z}_0}^2$. Our analysis does not depend on the specific choice of spaces. It requires only that Assumptions~\ref{assumption_1}--\ref{assumption_3}, which we state later in this subsection, hold.

We impose the boundary and initial conditions through the constraint operator $F$ of~\eqref{eq:F_components}, and not by restricting $\mathcal{Y}$ to functions that satisfy them, because a neural operator in general satisfies them only approximately. Its prediction $y_\theta$ is thus an element of $\mathcal{Y}$, and $F(y_\theta,u)$ measures the violation of all three conditions. If $F$ contained only the dynamics, a state with wrong boundary or initial values could have zero residual without being the exact state.

Throughout, we write $\|\cdot\|$ for full norms (e.g., the norm of a Banach or Hilbert space) and reserve $|\cdot|$ for seminorms, most commonly the seminorm $|v|_{H^m}$ of Definition~\ref{def:regularized_gradients}. For scalar expressions, $|\cdot|$ denotes ordinary absolute value. We denote by $\mathcal{B}(\mathcal{X},\mathcal{V})$ the space of bounded linear operators from a Banach space $\mathcal{X}$ to a Banach space $\mathcal{V}$, equipped with the operator norm. We write $\langle\cdot,\cdot\rangle_{\mathcal{X}^*,\mathcal{X}}$ for the duality pairing between $\mathcal{X}^*$ and $\mathcal{X}$, and $(\cdot,\cdot)_{\mathcal{X}}$ for the inner product of a Hilbert space $\mathcal{X}$. We omit the subscripts of the duality pairing when the spaces are clear from the context.

For the analysis, first, we list the following key definitions.

\begin{definition}[True and approximate states]\label{def:2}
For a control $u\in\mathcal{U}_{ad}$, let $y:=G(u)$ denote the true solution of the differential equation system~\eqref{eq:dynamics}--\eqref{eq:initial} and let $y_\theta:=G_\theta(u)$ denote its approximation by the neural operator. Unless stated otherwise, $u$ is arbitrary but fixed, and we do not write the dependence of $y$ and $y_\theta$ on $u$.
\end{definition}

\begin{definition}[Implicit form]\label{def:1}

Let $F:\mathcal{Y}\times\mathcal{U}\to\mathcal{Z}$ be the constraint operator~\eqref{eq:F_components}, which contains the dynamics, boundary and initial conditions. The exact state $y=G(u)$ satisfies $F(y,u)=0$.
\end{definition}

\begin{definition}[Residual definition]\label{def:3}
Define the residual
\begin{equation}\notag
\mathcal{R}_\theta := F(y_\theta,u),
\end{equation}
together with~\eqref{eq:res_full}.
\end{definition}

\begin{definition}[Adjoint variables]\label{def:adjoints}
The adjoint variable at the exact state $y$ is the $p\in\mathcal Z^*$ satisfying
\begin{equation}\notag
D_yF(y,u)^*p + D_yJ(y,u)=0 \quad \text{in } \mathcal{Y}^*.
\end{equation}
The adjoint variable at the state $y_\theta$ predicted by the neural operator is the $p_\theta\in\mathcal Z^*$ satisfying
\begin{equation}\label{eq:approximate_adjoint}
D_yF(y_\theta,u)^*p_\theta + D_yJ(y_\theta,u)=0 \quad \text{in } \mathcal{Y}^*.
\end{equation}
Here $D_yF(\cdot,u)^*:\mathcal{Z}^*\to\mathcal{Y}^*$ is the adjoint of $D_yF(\cdot,u):\mathcal{Y}\to\mathcal{Z}$, as in~\eqref{eq:adjoint_abstract}.
\end{definition}

\begin{definition}[True, neural-operator reduced and adjoint gradients]\label{def:reduced_gradients}
The true reduced gradient and the neural-operator
reduced gradient of $J$ at $u$ are, respectively,
\begin{align}\label{eq:true_reduced_gradient}
D_u^{\mathrm{true}}J(u) &:= D_uJ(y,u)+D_uF(y,u)^{*}\,p,\\
D_u^{\mathrm{NO}}J(u)
  &:= D_u\bigl(J(G_\theta(u),u)\bigr)\nonumber\\
  &\;= D_uG_\theta(u)^*D_yJ(y_\theta,u)+D_uJ(y_\theta,u),\label{eq:def_NO_gradient}
\end{align}
where the chain rule has been applied to the neural-operator reduced gradient and
$p\in\mathcal Z^{*}$ is the adjoint variable from
Definition~\ref{def:adjoints}. Further, we define the adjoint gradient
evaluated at the state $y_\theta$ as
\begin{equation}\label{eq:def_adjoint_gradient}
D_u^{\theta}J(u) := D_uJ(y_\theta,u)+D_uF(y_\theta,u)^{*}\,p_\theta,
\end{equation}
where $p_\theta$ solves~\eqref{eq:approximate_adjoint}.
\end{definition}

\begin{definition}[Regularization operator and regularized gradients]\label{def:regularized_gradients}
For $m\in\{1,2\}$, let
\begin{equation}\notag
|v|_{H^m}^2:=\|\partial_t^m v\|_{L^2}^2+\sum_{i=1}^d\|\partial_{x_i}^m v\|_{L^2}^2,
\end{equation}
where the temporal term is absent for stationary problems and the spatial sum for an ODE, and let $|v|_{H^0}:=\|v\|_{L^2}$. For $m=2$ this directional seminorm contains only the pure second derivatives, as evaluated in Section~\ref{sec:experiments}. Thus, it is not the full $H^2$ seminorm. Let $\mathcal{U}_m:=\{v\in\mathcal{U}:|v|_{H^m}<\infty\}$, so that $\mathcal{U}_0=\mathcal{U}$. For $m\in\{1,2\}$, we equip $\mathcal{U}_m$ with the norm $(\|v\|_{\mathcal{U}}^2+|v|_{H^m}^2)^{1/2}$. The regularization operator $A_m:\mathcal{U}_m\to\mathcal{U}_m^*$ is the symmetric, positive semidefinite operator with $\langle A_m v,v\rangle_{\mathcal{U}_m^*,\mathcal{U}_m}=|v|_{H^m}^2$ for all $v\in\mathcal{U}_m$. Thus $A_0=I$ gives Tikhonov regularization, and $m\in\{1,2\}$ gives Sobolev (smoothing) regularization. For $\lambda>0$, the regularized true and neural-operator problems minimize $J(G(u),u)+\tfrac{\lambda}{2}|u|_{H^m}^2$ and $J(G_\theta(u),u)+\tfrac{\lambda}{2}|u|_{H^m}^2$ over $\mathcal{U}_{ad}\cap\mathcal{U}_m$, with derivatives in $\mathcal{U}_m^*$
\begin{align*}
D_u^{\mathrm{true},\lambda}J(u) &:= D_u^{\mathrm{true}}J(u) + \lambda\, A_m u, \\
D_u^{\mathrm{NO},\lambda}J(u)   &:= D_u^{\mathrm{NO}}J(u)   + \lambda\, A_m u .
\end{align*}
\end{definition}

We assume that $\mathcal{U}$ and $\mathcal{Z}$ are Hilbert spaces. Then $u\mapsto\|\mathcal{R}_\theta(u)\|_{\mathcal{Z}}^2$ is differentiable wherever $\mathcal{R}_\theta$ is, and
\begin{equation}\label{eq:penalty_derivative}
D_u\|\mathcal{R}_\theta(u)\|_{\mathcal{Z}}^2=2\,(D_u\mathcal{R}_\theta(u))^{*}\mathcal{R}_\theta(u)\quad\text{in }\mathcal{U}^*,
\end{equation}
where, here and in all penalty gradients below, $\mathcal{R}_\theta(u)\in\mathcal{Z}$ is identified with the functional $(\mathcal{R}_\theta(u),\cdot)_{\mathcal{Z}}\in\mathcal{Z}^*$ by the Riesz isomorphism, which we suppress in the notation. This identification preserves norms, so every estimate below holds with $\|\mathcal{R}_\theta\|_{\mathcal{Z}}$. The adjoint variables, $p$ and $p_\theta$, remain elements of $\mathcal{Z}^*$ throughout. 

Further, for our analysis statements, we need to assume some properties of the cost functional $J$ and differential equation $F$.

\begin{assumption}[Fr\'echet differentiability]\label{assumption_1}
The following differentiability properties hold:
\begin{romanlist}
\item\label{assumption_1_i} $F(y,u)$ and $J(y,u)$ are $C^2$ Fr\'echet differentiable with respect to $y$ and $u$;
\item\label{assumption_1_ii} the neural operator $G_\theta$ is defined and Fr\'echet differentiable on an open set $\mathcal{U}_\rho\subset\mathcal{U}$ containing $\mathcal{U}_{ad}$, and $D_uG_\theta$ is bounded on $\mathcal{U}_{ad}$.
\end{romanlist}
\end{assumption}

\begin{remark}\label{rem:observations}
Assumption~\ref{assumption_1}\ref{assumption_1_ii} requires that $G_\theta$ is differentiable with respect to the $L^2$ norm of the control. A network that samples the control at points does not have this property. A change of the control on a very small set can change the samples while the $L^2$ norm of the change is arbitrarily small, i.e., point evaluation is not a bounded functional on $L^2$. In the continuous analysis, we therefore assume that the network observes the control through bounded functionals $\ell_j\in\mathcal{U}^*$, for instance, local averages over sets of positive measure, and write the DeepONet as $G_\theta(u)=\sum_k b_k(\ell_1(u),\dots,\ell_m(u))\,\tau_k$. With smooth activations and trunk functions in $\mathcal{Y}$ this map satisfies Assumption~\ref{assumption_1}\ref{assumption_1_ii}. For the FNO, we do not verify Assumption~\ref{assumption_1}\ref{assumption_1_ii} in the function-space setting. Its layers act on grid values and apply the activation pointwise to the whole field, and such maps are in general not differentiable on $L^2$. For the FNO, Assumption~\ref{assumption_1}\ref{assumption_1_ii} is therefore a hypothesis. In the experiments, the controls are finite-dimensional, where point samples are bounded functionals, and the discrete setting of Section~\ref{sec:finite_dim} applies.
\end{remark}

\begin{assumption}[Residual stability and adjoint well-posedness]\label{assumption_2}
For every $u\in\mathcal{U}_{ad}$, there exist a neighborhood $\mathcal{N}_u\subset\mathcal{Y}$ of $y$ and a constant $C_{\mathrm{stab}}>0$ independent of $u$, such that:
\begin{romanlist}
\item\label{assumption_2_i} for all $\tilde y\in\mathcal{N}_u$,
\begin{equation}\label{eq:residual_stability}
\|\tilde y-y\|_{\mathcal{Y}}\le C_{\mathrm{stab}}\|F(\tilde y,u)\|_{\mathcal{Z}};
\end{equation}
\item\label{assumption_2_ii} for all $\tilde y\in\mathcal{N}_u$, $D_yF(\tilde y,u):\mathcal{Y}\to\mathcal{Z}$ is a bounded isomorphism, and hence so is $D_yF(\tilde y,u)^*:\mathcal{Z}^*\to\mathcal{Y}^*$;
\item\label{assumption_2_iii} the surrogate state satisfies $y_\theta=G_\theta(u)\in\mathcal{N}_u$.
\end{romanlist}
\end{assumption}

\begin{remark}\label{rem:assumption2}
Part~\ref{assumption_2_i} of Assumption~\ref{assumption_2} holds near the exact state whenever $F$ is $C^1$ and the linearization $D_yF(y,u)$ is an isomorphism. This follows from the inverse function theorem, with any constant $C_{\mathrm{stab}}>\|D_yF(y,u)^{-1}\|_{\mathcal{B}(\mathcal{Z},\mathcal{Y})}$. The assumption therefore adds two things. First, one constant $C_{\mathrm{stab}}$ serves all controls in $\mathcal{U}_{ad}$. Second, by~\ref{assumption_2_iii}, the prediction is close enough to the exact state. The residual alone cannot confirm~\ref{assumption_2_iii}, because~\ref{assumption_2_i} is a local statement. A state outside $\mathcal{N}_u$ can have a small residual and still be far from $y$. By~\ref{assumption_2_ii}, the adjoint equations of Definition~\ref{def:adjoints} have unique solutions at every $\tilde y\in\mathcal{N}_u$, so $p$ and $p_\theta$ are well defined. Together with Assumption~\ref{assumption_1}\ref{assumption_1_i}, part~\ref{assumption_2_ii} of Assumption~\ref{assumption_2} also implies, by the implicit function theorem, that $G$ is continuously differentiable near every $u\in\mathcal{U}_{ad}$ and that the true gradient $D_u^{\mathrm{true}}J(u)$ is the derivative of the reduced functional $j(u):=J(G(u),u)$. In particular, $D_u^{\mathrm{true}}J$ is continuous on a neighborhood of $\mathcal{U}_{ad}$.
\end{remark}

\begin{assumption}[Lipschitz continuity in the state]\label{assumption_3}
There exist constants $L_J,L_{DJ},L_G>0$, independent of $u\in\mathcal{U}_{ad}$, such that on $\mathcal{N}_u$ the maps $\tilde y\mapsto J(\tilde y,u)$ and $\tilde y\mapsto D_yJ(\tilde y,u)$ are Lipschitz continuous with constants $L_J$ and $L_{DJ}$, and the map
\begin{equation}\notag
\tilde y\mapsto D_uJ(\tilde y,u)+D_uF(\tilde y,u)^*\tilde p,
\end{equation}
where $\tilde p$ solves $D_yF(\tilde y,u)^*\tilde p=-D_yJ(\tilde y,u)$, is Lipschitz continuous with constant $L_G$. At $\tilde y=y$ and $\tilde y=y_\theta$, this map gives $D_u^{\mathrm{true}}J(u)$ and $D_u^{\theta}J(u)$ of Definition~\ref{def:reduced_gradients}.
\end{assumption}

\subsection{Error Bounds}

Throughout our analysis, we derive conditions under which a physics-informed neural operator can be used as a useful and effective surrogate for control problems. Further, we justify our empirical observation~\cite{lundqvist2025} on why solving $\mathcal{P}_\mu$ provides good approximations of $\mathcal{P}$. Our strategy for this is to bound the state error $\|y-y_\theta\|$ and the gradient error $\|D_u^{\mathrm{true}}J(u)-D_u^{\mathrm{NO}}J(u)\|$ by the residual $\mathcal{R}_\theta$. We state these two bounds in Lemma~\ref{lemma:residual} and Lemma~\ref{lemma:gradient_error}, where the latter follows from the exact decomposition of the backpropagated gradient in Lemma~\ref{lemma:identity} and holds up to one additional term that the residual does not bound. The two bounds are the main building blocks for our main theorems, Theorems~\ref{thm:stationary_consistency} and~\ref{thm:ac}, setting up the stationary conditions. We derive our conditions in the function-space setting and treat the finite case, which we actually do in practice, in Section~\ref{sec:finite_dim}.

First, we start our error analysis by bounding the state error $\|y-y_\theta\|$ by the residual $\mathcal{R}_\theta$. 

\begin{lemma}\label{lemma:residual}
Under Assumption~\ref{assumption_2}\ref{assumption_2_i} and~\ref{assumption_2_iii}, the state error is bounded by
\begin{equation}\notag
\|y-y_\theta\|_\mathcal{Y}\leq C_{\mathrm{stab}} \|\mathcal{R}_\theta\|_\mathcal{Z}.
\end{equation}

\end{lemma}
\begin{proof}
By Assumption~\ref{assumption_2} and Definition~\ref{def:3} it holds that
\begin{equation*}
\|y_\theta-y\|_\mathcal{Y}
\le
C_{\mathrm{stab}}\|F(y_\theta,u)\|_\mathcal{Z}=C_{\mathrm{stab}}\|\mathcal{R}_\theta\|_\mathcal{Z}.\qedhere
\end{equation*}

\end{proof}
Lemma~\ref{lemma:residual} bounds the state approximation error by the residual, essentially providing the mechanism for training a neural operator by physics-informed training. This result is fundamental to our analysis, and it follows directly from Assumption~\ref{assumption_2}\ref{assumption_2_i} evaluated at the prediction. We state it as a lemma because the bounds below build on it. In Section~\ref{sec:experiments}, we illustrate Lemma~\ref{lemma:residual} empirically in Figure~\ref{fig:lemma1}.

\begin{remark}
Residual-to-state bounds of this kind as in Lemma~\ref{lemma:residual} are classical in a posteriori error analysis~\cite{verfurth2013posteriori,ainsworth2000posteriori,rozza2008reduced} as well as for physics-informed neural networks and operators~\cite{hillebrecht2023rigorous,ernst2025posteriori,qiu2025variationally} and machine learning~\cite{klein2025multifidelity,kleikamp2026overcoming}. However, our Lemma~\ref{lemma:residual} states such a bound abstractly, for nonlinear problems satisfying Assumption~\ref{assumption_2}, while other works rely on coercivity~\cite{rozza2008reduced,klein2025multifidelity,kleikamp2026overcoming} or other assumptions and properties as in~\cite{ernst2025posteriori,qiu2025variationally,hillebrecht2023rigorous}. Depending on the DE, it is possible to derive alternative proofs and bounds that connect the states to the residual. For example, for an ODE system, utilizing Grönwall's inequality, one can derive a bound that connects the state to the residual plus a constant that depends on the initial condition error, amplified by a factor that grows exponentially in time.
\end{remark}

Lemma~\ref{lemma:residual} directly gives a bound on the cost error $|J(y,u)-J(y_\theta,u)|$ between the true state $y$ and the predicted state $y_\theta$. We state it in the following corollary.

\begin{corollary}\label{corollary:1}
Under Assumption~\ref{assumption_2}\ref{assumption_2_i}, \ref{assumption_2_iii} and Assumption~\ref{assumption_3},
\begin{equation}\notag
|J(y,u) - J(y_\theta,u)| \;\leq\; L_J\, C_{\mathrm{stab}}\, \|\mathcal{R}_\theta\|_{\mathcal{Z}}.
\end{equation}
\end{corollary}

\begin{proof}
Since $J$ is Lipschitz continuous with respect to $y$ by Assumption~\ref{assumption_3}, we obtain
\begin{equation}\notag
|J(y,u)-J(y_\theta,u)| \leq L_J\|y-y_\theta\|_{\mathcal{Y}}.
\end{equation}
Applying Lemma~\ref{lemma:residual} gives
\begin{equation}\notag
\|y-y_\theta\|_{\mathcal{Y}} \leq C_{\mathrm{stab}}\|\mathcal{R}_\theta\|_{\mathcal{Z}},
\end{equation}
and therefore
\begin{equation*}
|J(y,u)-J(y_\theta,u)| \leq L_J\|y-y_\theta\|_\mathcal{Y}\leq L_J C_{\mathrm{stab}} \|\mathcal{R}_\theta\|_{\mathcal{Z}}.\qedhere
\end{equation*}
\end{proof}

For optimization, Lemma~\ref{lemma:residual} and Corollary~\ref{corollary:1} are not enough, and hence we need an error bound on the gradients. For this, we study the error between the true gradient $D_u^{\mathrm{true}}J(u)$, which we evaluate via the adjoint equations for the true state, and the neural operator approximation $D_u^{\mathrm{NO}}J(u)$, which we compute by automatic differentiation through the neural operator. However, we first compare the backpropagated gradient with the adjoint gradient at the same surrogate state, as we use this result in our proof of Lemma~\ref{lemma:gradient_error} and later in the adjoint-corrected gradient method of Section~\ref{sec:ac}.

\begin{lemma}\label{lemma:identity}
Let $p_\theta \in \mathcal{Z}^*$ be the adjoint variable at the surrogate state from Definition~\ref{def:adjoints}. Further, let $D_{u}^{\theta}J$ be the adjoint gradient at the surrogate state from Definition~\ref{def:reduced_gradients}, equation~\eqref{eq:def_adjoint_gradient}. Then, under Assumption~\ref{assumption_2}\ref{assumption_2_ii} and~\ref{assumption_2_iii}, and with $J$, $F$, and $G_\theta$ Fr\'echet
differentiable at $(y_\theta,u)$,
\begin{equation}\notag
D^{\mathrm{NO}}_u J(u) - D^{\theta}_u J(u)
= -\bigl(D_u \mathcal{R}_\theta(u)\bigr)^{*} p_\theta
\end{equation}
and in particular
\begin{equation}\notag
\bigl\|D^{\mathrm{NO}}_u J(u) - D^{\theta}_u J(u)\bigr\|_{\mathcal{U}^*}
= \bigl\|(D_u \mathcal{R}_\theta)^{*} p_\theta\bigr\|_{\mathcal{U}^*}.
\end{equation}
\end{lemma}
\begin{proof}
Since $y_\theta(u)=G_\theta(u)$, for the first term the chain rule yields
\begin{equation}\notag
D_u^{\mathrm{NO}}J(u)=D_uG_\theta(u)^*D_yJ(y_\theta,u)+D_uJ(y_\theta,u),
\end{equation}
as in Definition~\ref{def:reduced_gradients}. Further, by Definition~\ref{def:3}, we can state $\mathcal{R}_\theta=F(G_\theta(u),u)$, and hence, by differentiating with respect to $u$ and considering the chain rule,
\begin{equation}\notag
D_u\mathcal{R}_\theta
=
D_yF(y_\theta,u)\,D_uG_\theta(u)+D_uF(y_\theta,u).
\end{equation}
Since $p_\theta$ satisfies the adjoint equation
\begin{equation}\notag
D_yF(y_\theta,u)^*p_\theta + D_yJ(y_\theta,u)=0,
\end{equation}
it follows by applying $D_uG_\theta(u)^*$ that
\begin{equation}\notag
D_uG_\theta(u)^*D_yJ(y_\theta,u)
=
-\,D_uG_\theta(u)^*D_yF(y_\theta,u)^*p_\theta.
\end{equation}
Since $D_uG_\theta(u)^*D_yF(y_\theta,u)^*=(D_yF(y_\theta,u)D_uG_\theta(u))^*$, the identity for $D_u\mathcal{R}_\theta$ gives
\begin{align}\notag
D_uG_\theta(u)^*D_yJ(y_\theta,u)
&= -\bigl(D_u\mathcal{R}_\theta-D_uF(y_\theta,u)\bigr)^{*}p_\theta\\\notag
&= D_uF(y_\theta,u)^{*}p_\theta-(D_u\mathcal{R}_\theta)^{*}p_\theta.
\end{align}
Substituting this into the expression for $D_u^{\mathrm{NO}}J(u)$ gives
\begin{equation}\notag
D_u^{\mathrm{NO}}J(u)
=
D_uJ(y_\theta,u)+D_uF(y_\theta,u)^*p_\theta-(D_u\mathcal{R}_\theta)^*p_\theta,
\end{equation}
where the first two terms on the right-hand side equal $D_u^\theta J(u)$. Therefore,
\begin{equation}\notag
D_u^{\mathrm{NO}}J(u)-D_u^{\theta}J(u)=-(D_u\mathcal{R}_\theta)^*p_\theta,
\end{equation}
and hence
\begin{equation*}
\|D_u^{\mathrm{NO}}J(u)-D_u^{\theta}J(u)\|_{\mathcal{U}^*}
=
\|(D_u\mathcal{R}_\theta)^*p_\theta\|_{\mathcal{U}^*}.\qedhere
\end{equation*}
\end{proof}

The next lemma extends the residual bound of Lemma~\ref{lemma:residual} to the gradients with an additional sensitivity term.

\begin{lemma}\label{lemma:gradient_error}
Under Assumptions~\ref{assumption_1}--\ref{assumption_3}, there exists a constant $C>0$ such that
\begin{equation}\notag
\|D_u^{\mathrm{NO}}J(u)-D_u^{\mathrm{true}}J(u)\|_{\mathcal{U}^*}
\leq
C\,\|\mathcal{R}_\theta\|_{\mathcal Z}
+\|(D_u\mathcal{R}_\theta)^*p_\theta\|_{\mathcal{U}^*}.
\end{equation}
\end{lemma}

\begin{proof}
By adding and subtracting $D_{u}^\theta J(u)$ and using the triangle inequality, we get
\begin{align}\notag
\|D_u^{\mathrm{NO}}J(u)-D_u^{\mathrm{true}}J(u)\|_{\mathcal{U}^*}
&\leq
\|D_u^{\mathrm{NO}}J(u)-D_u^{\theta}J(u)\|_{\mathcal{U}^*}\\
&+
\|D_u^{\theta}J(u)-D_u^{\mathrm{true}}J(u)\|_{\mathcal{U}^*}.\notag
\end{align}
The first term on the right-hand side equals $\|(D_u\mathcal{R}_\theta)^*p_\theta\|_{\mathcal{U}^*}$ by Lemma~\ref{lemma:identity}. For the second term, $D_u^{\theta}J(u)$ and $D_u^{\mathrm{true}}J(u)$ are the map of Assumption~\ref{assumption_3} at $y_\theta$ and $y$, which both lie in $\mathcal{N}_u$ by Assumption~\ref{assumption_2}. Thereby, applying Lipschitz continuity on the gradient difference yields
\begin{equation}\notag
\|D_u^{\theta}J(u)-D_u^{\mathrm{true}}J(u)\|_{\mathcal{U}^*}
\leq
L_G\|y_\theta-y\|_{\mathcal Y}.
\end{equation}
Then, by applying Lemma~\ref{lemma:residual}, we obtain
\begin{equation}\notag
\|D_u^{\theta}J(u)-D_u^{\mathrm{true}}J(u)\|_{\mathcal{U}^*}
\leq
L_GC_\mathrm{stab}\|\mathcal{R}_\theta\|_{\mathcal Z}.
\end{equation}

Combining the two estimates yields
\begin{align}\notag
\|D_u^{\mathrm{NO}}J(u)-D_u^{\mathrm{true}}J(u)\|_{\mathcal{U}^*}
&\leq
L_GC_{\mathrm{stab}}\|\mathcal{R}_\theta\|_{\mathcal Z}\\
&+
\|(D_u\mathcal{R}_\theta)^*p_\theta\|_{\mathcal{U}^*}.\notag
\end{align}
Making $C = L_GC_\mathrm{stab}$ completes the proof.
\end{proof}

From Lemma~\ref{lemma:gradient_error}, the gradient error is small when the residual is small, up to the second term $\|(D_u\mathcal{R}_\theta)^*p_\theta\|_{\mathcal{U}^*}$, which we refer to as the sensitivity term, since it is the sensitivity $D_u\mathcal{R}_\theta$ of the residual, weighted by the adjoint $p_\theta$. The residual is directly penalized in $\mathcal{P}_\mu$, but the sensitivity term is not.

Further, the sensitivity term becomes more transparent when it is further factorized to the pure norm of the sensitivity operator and the adjoint state variable norm, thus the following corollary.

\begin{corollary}\label{cor:adjoint_split}
From Lemma~\ref{lemma:gradient_error}, it holds that
\begin{align}\notag
\|D_u^{\mathrm{NO}}J(u)-D_u^{\mathrm{true}}J(u)\|_{\mathcal{U}^*}
&\leq
C\|\mathcal{R}_\theta\|_{\mathcal Z}\\
&+
\|D_u\mathcal{R}_\theta\|_{\mathcal{B}(\mathcal{U},\mathcal Z)}
\|p_\theta\|_{\mathcal Z^*}.\notag
\end{align}
\end{corollary}

\begin{proof}
By Lemma~\ref{lemma:gradient_error}, it remains to estimate the second term. Using the operator norm inequality, we obtain
\begin{equation}\notag
\|(D_u\mathcal{R}_\theta)^*p_\theta\|_{\mathcal{U}^*}
\leq
\|(D_u\mathcal{R}_\theta)^*\|_{\mathcal{B}(\mathcal Z^*,\mathcal{U}^*)}
\|p_\theta\|_{\mathcal Z^*}.
\end{equation}
Since
\begin{equation}\notag
\|(D_u\mathcal{R}_\theta)^*\|_{\mathcal{B}(\mathcal Z^*,\mathcal{U}^*)}
=
\|D_u\mathcal{R}_\theta\|_{\mathcal{B}(\mathcal{U},\mathcal Z)},
\end{equation}
the claim follows.
\end{proof}
From Corollary~\ref{cor:adjoint_split}, it is evident that the sensitivity term $\|(D_u\mathcal{R}_\theta)^*p_\theta\|_{\mathcal{U}^*}$ is small when either $\|D_u\mathcal{R}_\theta\|_{\mathcal{B}(\mathcal{U},\mathcal{Z})}$ or $\|p_\theta\|_{\mathcal{Z}^*}$ is small. This can happen in two cases. First, the cost itself can make the adjoint $p_\theta$ small, for example, with reachable target tracking and unregularized problems. We formalize this case in the upcoming Corollary~\ref{cor:vanishing_adjoint}. Second, training can make the operator norm $\|D_u\mathcal{R}_\theta\|_{\mathcal{B}(\mathcal{U},\mathcal{Z})}$ small. However, for the latter, physics-informed training only considers the residual and not its sensitivities. Derivative-informed training~\cite{oleary2024dino,luo2025efficient,yao2025difno} targets the Jacobian error directly but requires derivative samples of the true operator. To avoid derivative samples, we remove the term at use time and instead use the adjoint-corrected gradient method presented in Section~\ref{sec:ac}.

\begin{remark}\label{remark:sensitiviy_term}
By the chain rule, the dynamics component of $D_u\mathcal{R}_\theta$ is
\begin{equation}\notag
\bigl(D_y N(y_\theta) - D_y f(y_\theta,u)\bigr)\, D_u G_\theta(u) - D_u f(y_\theta,u),
\end{equation}
while the boundary and initial components contain only $D_uG_\theta(u)$, through $D_yB(y_\theta)$ and the initial trace, since $g$ and $h$ do not depend on $u$.
The last term in the dynamics component is determined by the DE. It is independent of $\theta$ when $f$ is affine in $u$ with a coefficient that does not depend on $y$. For the equations in Section~\ref{sec:experiments}, $D_uf$ is the identity or a fixed embedding, for example $u\mapsto(0,u)$ for the first-order Duffing system. The first term factors through the network's input--output Jacobian $D_u G_\theta$ and it is not directly penalized by the residual penalty $\mu\|\mathcal{R}_\theta\|^2$. Consequently, $\|D_u \mathcal{R}_\theta\|$ does not vanish automatically with physics-informed training.
\end{remark}

\begin{remark}\label{rem:derivative_informed}
Lemma~\ref{lemma:gradient_error} has the form of the bound of Luo et
al.~\cite[Prop.~3.1]{luo2025efficient},
\begin{equation}\notag
\begin{split}
&\|D^{\mathrm{NO}}_u J(u) - D^{\mathrm{true}}_u J(u)\|_{\mathcal{U}^*}\\
&\quad \le L_{DJ}\,\|D_u G\|\,\|y - y_\theta\|_{\mathcal{Y}}\\
&\qquad + \|D_yJ(y_\theta,u)\|_{\mathcal{Y}^*}\,\|D_u G - D_u G_\theta\|,
\end{split}
\end{equation}
where $L_{DJ}$ is the Lipschitz constant of $D_yJ(\cdot,u)$. Luo et~al.\ state this bound for a functional of the state alone, which corresponds here to a cost of the form $J(y,u)=J_1(y)+J_2(u)$. Our Lemma~\ref{lemma:gradient_error} differs by two substitutions. First, the state error is replaced by the residual (Lemma~\ref{lemma:residual}). Second, the Jacobian error $D_u G - D_u G_\theta$, weighted by $D_yJ(y_\theta,u)$, is replaced by $D_u\mathcal{R}_\theta$, weighted by $p_\theta$. Both remove the dependence on the true solution operator, so every term of Lemma~\ref{lemma:gradient_error} can be evaluated during optimization up to constants, and Lemma~\ref{lemma:identity} makes the second term exact. Yao et~al.~\cite[Prop.~2.1]{yao2025difno} give a bound of the same type at stationary points of the surrogate cost, in which $\|D_yJ\|$ is bounded through the Lipschitz constant of the derivative of the cost. Residual-based bounds on the objective and its gradient also appear in~\cite[Thm.~4.3]{klein2025multifidelity}. They replace both errors by residual estimates for linear parabolic problems with a kernel model, and with the sensitivity residual weighted by a bound on $\|D_yJ\|$ rather than by $p_\theta$.
\end{remark}

\subsection{Regularization}

Next, we study the effect of regularization. Tikhonov and Sobolev regularizers of the control are standard in optimal control, in particular for ill-posed problems, and we ask whether they also reduce the effect of the surrogate error.

A trivial statement from Lemma~\ref{lemma:gradient_error} is that regularization does not affect the gradient error, as the regularizing terms cancel each other, since both $D_u^{\mathrm{true},\lambda}J$ and $D_u^{\mathrm{NO},\lambda}J$ add the same $\lambda A_m u$. However, using a regularizer, whether Tikhonov ($m=0$) or smoothing Sobolev ($m\in\{1,2\}$) regularization, allows a bound on the error in the corresponding seminorm. By Lemma~\ref{lemma:gradient_error}, we can derive an error estimate in the regularizing seminorm for stationary points under two further conditions.
\begin{assumption}[Poincar\'e-type inequality and monotonicity]\label{assumption:prop1_local}
For the regularization order $m\in\{0,1,2\}$, the following hold.
\begin{romanlist}
    \item\label{assumption:prop1_local_i} There exists $C_P>0$ such that $\|u_1-u_2\|_{\mathcal{U}}\leq C_P|u_1-u_2|_{H^m}$ for all $u_1,u_2\in\mathcal{U}_{ad}\cap\mathcal{U}_m$.
    \item\label{assumption:prop1_local_ii} $D_u^{\mathrm{true}}J$ is monotone on $\mathcal{U}_{ad}$, i.e., \begin{equation}\notag
\langle D_u^{\mathrm{true}}J(u_1)-D_u^{\mathrm{true}}J(u_2),\,u_1-u_2\rangle_{\mathcal{U}^*,\mathcal{U}}\geq 0
\end{equation}
for all $u_1,u_2\in\mathcal{U}_{ad}$.
\end{romanlist}
\end{assumption}

For $m=0$, condition~\ref{assumption:prop1_local_i} holds with $C_P=1$. For $m\in\{1,2\}$ it fails if two admissible controls differ by an element of the kernel of $|\cdot|_{H^m}$, for example, the constants for $m=1$, and the functions that are affine in each variable separately (such as $a+bt+cx_1+d\,tx_1$) for $m=2$. For $m=1$, this is excluded by a zero-mean constraint or homogeneous boundary conditions on the controls, and for $m=2$, by homogeneous Dirichlet conditions or orthogonality to the kernel. Condition~\ref{assumption:prop1_local_ii} is a convexity-type condition. It holds if $\mathcal{U}_{ad}$ is convex and the reduced objective $u\mapsto J(G(u),u)$ is convex on it, which is in general not the case for nonlinear problems.

Condition~\ref{assumption:prop1_local_i} also makes $|\cdot|_{H^m}$ positive on the nonzero differences of admissible controls, $\mathcal{E}_m:=\{u_1-u_2:\ u_1,u_2\in\mathcal{U}_{ad}\cap\mathcal{U}_m\}$. We measure a functional $\ell\in\mathcal{U}_m^*$ against the seminorm on this set by
\begin{equation}\label{eq:dual_seminorm}
\|\ell\|_{*,m}:=\sup_{v\in\mathcal{E}_m\setminus\{0\}}\frac{\langle\ell,v\rangle_{\mathcal{U}_m^*,\mathcal{U}_m}}{|v|_{H^m}}.
\end{equation}
For $\ell\in\mathcal{U}^*$, condition~\ref{assumption:prop1_local_i} gives $\|\ell\|_{*,m}\le C_P\|\ell\|_{\mathcal{U}^*}$, and the Cauchy--Schwarz inequality for the seminorm gives $\|A_mu\|_{*,m}\le|u|_{H^m}$ for $u\in\mathcal{U}_m$. The regularized gradients of Definition~\ref{def:regularized_gradients} are therefore finite in $\|\cdot\|_{*,m}$ for every $u\in\mathcal{U}_m$, although $\lambda A_mu$ is in general not an element of $\mathcal{U}^*$.

\begin{proposition}\label{prop:regularization_effect}
Let $m\in\{0,1,2\}$, $\lambda>0$, and let $G_\theta$ be fixed. Under Assumptions~\ref{assumption_1}--\ref{assumption:prop1_local}, let $u_\lambda^\star\in\mathcal{U}_{ad}\cap\mathcal{U}_m$ be a stationary point of the regularized true problem, $D_u^{\mathrm{true},\lambda}J(u_\lambda^\star)=0$. Then for every $u\in\mathcal{U}_{ad}\cap\mathcal{U}_m$,
\begin{align}\label{eq:prop1_bound}
|u-u_\lambda^\star|_{H^m}\le{}&\frac{1}{\lambda}\,\|D_u^{\mathrm{NO},\lambda}J(u)\|_{*,m}\\
&+\frac{C_P}{\lambda}\bigl(C\,\|\mathcal{R}_\theta(u)\|_{\mathcal Z}+\|(D_u\mathcal{R}_\theta)^*p_\theta\|_{\mathcal{U}^*}\bigr).\nonumber
\end{align}
If $u$ is a stationary point of the regularized neural-operator problem, $D_u^{\mathrm{NO},\lambda}J(u)=0$, the first term vanishes.
\end{proposition}

\begin{proof}
Let $u\in\mathcal{U}_{ad}\cap\mathcal{U}_m$ be fixed and define $e:=u-u_\lambda^\star$. By the
stationarity of $u_\lambda^\star$ for the regularized true problem, we have
\begin{equation}\notag
D_u^{\mathrm{true}}J(u_\lambda^\star)+\lambda A_m u_\lambda^\star=0.
\end{equation}
Adding and subtracting, and regrouping, we get
\begin{align}\notag
D_u^{\mathrm{true}}J(u)&-D_u^{\mathrm{true}}J(u_\lambda^\star)+\lambda A_m e\\\notag
&= D_u^{\mathrm{NO},\lambda}J(u)\\\notag
&\quad -\bigl(D_u^{\mathrm{NO}}J(u)-D_u^{\mathrm{true}}J(u)\bigr).
\end{align}
We apply both sides to $e$ in the duality pairing $\langle\cdot,\cdot\rangle_{\mathcal{U}_m^*,\mathcal{U}_m}$, thus
\begin{align}\notag
&\bigl\langle D_u^{\mathrm{true}}J(u)-D_u^{\mathrm{true}}J(u_\lambda^\star),\,e\bigr\rangle
+\lambda\langle A_m e,e\rangle\\\notag
&\quad=\bigl\langle D_u^{\mathrm{NO},\lambda}J(u),\,e\bigr\rangle
-\bigl\langle D_u^{\mathrm{NO}}J(u)-D_u^{\mathrm{true}}J(u),\,e\bigr\rangle.
\end{align}
By the monotonicity of $D_u^{\mathrm{true}}J$ on $\mathcal{U}_{ad}$
(Assumption~\ref{assumption:prop1_local}\ref{assumption:prop1_local_ii}) the first term on the
left is nonnegative, and by the definition of $A_m$ we have
$\langle A_m e,e\rangle=|e|_{H^m}^2$. Since $e\in\mathcal{E}_m$,~\eqref{eq:dual_seminorm} bounds the first term on the right by $\|D_u^{\mathrm{NO},\lambda}J(u)\|_{*,m}\,|e|_{H^m}$. For the second term, with $\ell:=D_u^{\mathrm{NO}}J(u)-D_u^{\mathrm{true}}J(u)\in\mathcal{U}^*$, we have $|\langle\ell,e\rangle|\le\|\ell\|_{\mathcal{U}^*}\|e\|_{\mathcal{U}}\le C_P\|\ell\|_{\mathcal{U}^*}|e|_{H^m}$ by Assumption~\ref{assumption:prop1_local}\ref{assumption:prop1_local_i}. Hence
\begin{equation}\notag
\lambda\,|e|_{H^m}^2\le\bigl(\|D_u^{\mathrm{NO},\lambda}J(u)\|_{*,m}+C_P\|\ell\|_{\mathcal{U}^*}\bigr)\,|e|_{H^m},
\end{equation}
and dividing by $\lambda\,|e|_{H^m}$ (the case $e=0$ is trivial),
\begin{align}\notag
|e|_{H^m}
\;&\le\;
\frac{1}{\lambda}\,\|D_u^{\mathrm{NO},\lambda}J(u)\|_{*,m}\\
     &+\frac{C_P}{\lambda}\,\|D_u^{\mathrm{NO}}J(u)-D_u^{\mathrm{true}}J(u)\|_{\mathcal{U}^*}.\notag
\end{align}
Bounding the last term with Lemma~\ref{lemma:gradient_error},
\begin{equation}\notag
\begin{split}
\|D_u^{\mathrm{NO}}J(u)-D_u^{\mathrm{true}}J(u)\|_{\mathcal{U}^*}
&\le C\,\|\mathcal{R}_\theta(u)\|_{\mathcal Z}\\
&\quad+\|(D_u\mathcal{R}_\theta)^*p_\theta\|_{\mathcal{U}^*},
\end{split}
\end{equation}
yields~\eqref{eq:prop1_bound}. If, in addition, $u$ is a stationary point of
the regularized neural-operator problem, then
$D_u^{\mathrm{NO},\lambda}J(u)=0$ and the first term vanishes.
\end{proof}

The bound of Proposition~\ref{prop:regularization_effect} carries the prefactor $C_P/\lambda$. The residual, sensitivity and stationarity terms are evaluated at the control $u$, which in practice depends on $\lambda$, and $u_\lambda^\star$ changes with $\lambda$ as well, so no decay rate in $\lambda$ follows. In Section~\ref{sec:experiments}, the measured error decreases on average more slowly than $1/\lambda$. A similar factor $1/\hat\lambda$, with $\hat\lambda$ the strong convexity constant of the cost, appears in the bound of Gong et~al.~\cite[Thm.~2.1]{gong2026shape} and in the proof of Yao et~al.~\cite[Prop.~2.2(i)]{yao2025difno}, but with the error measured in the full norm of $\mathcal{U}$. Strong convexity implies that $D_u^{\mathrm{true}}J$ is strongly monotone, which is stronger than Assumption~\ref{assumption:prop1_local}\ref{assumption:prop1_local_ii}. In addition, the gradient error at the surrogate stationary point is bounded by the state and Jacobian errors relative to the true solution operator, whereas the right-hand side of Proposition~\ref{prop:regularization_effect} consists of the residual and the sensitivity term.

Again, the residual term and the sensitivity term need not vanish. Further, there is a trade-off: as the regularization increases ($\lambda\to\infty$), the regularized minimizer $u_\lambda^\star$ is biased toward minimizers of the seminorm $|\cdot|_{H^m}$ (zero in the $m=0$ Tikhonov case, constants for $m=1$, functions affine in each variable separately for $m=2$, or zero under homogeneous boundary conditions), so the bound is informative only at moderate $\lambda$. Proposition~\ref{prop:regularization_effect} is thereby not enough to provide stationary conditions, but may help in practice to decrease the error of the obtained control. 

\subsection{Stationarity and Convergence}
We finally combine Lemma~\ref{lemma:gradient_error} with assumptions on the iterate sequence to give a consistency result.

\begin{theorem}\label{thm:stationary_consistency}
Let Assumptions~\ref{assumption_1}--\ref{assumption_3} hold, let $G_\theta$ be a fixed neural operator and let $\{u_n\}\subset\mathcal{U}_{ad}$ be a sequence of iterates such that
\begin{align*}
&\|D_u^{\mathrm{NO}}J(u_n)\|_{\mathcal{U}^*}\to 0, \\
&\|\mathcal{R}_\theta(u_n)\|_{\mathcal Z}\to 0, \\
&\|(D_u\mathcal{R}_\theta(u_n))^*\,p_\theta(u_n)\|_{\mathcal{U}^*}\to 0
\end{align*}
as $n\to\infty$, and let $\bar u\in\mathcal{U}_{ad}$ be an accumulation point of $\{u_n\}$ in the norm of $\mathcal{U}$. Then $\bar u$ is a stationary point of $\mathcal{P}$:
\begin{equation}\notag
D_u^{\mathrm{true}}J(\bar u)=0.
\end{equation}
\end{theorem}

\begin{proof}
By Lemma~\ref{lemma:gradient_error}, if 
\begin{equation}\notag
\|\mathcal{R}_\theta(u_n)\|_{\mathcal Z}\to 0
\end{equation}
and 
\begin{equation}\notag
\|(D_u\mathcal{R}_\theta(u_n))^*\,p_\theta(u_n)\|_{\mathcal{U}^*}\to 0
\end{equation}
then 
\begin{equation}\notag
\|D_u^{\mathrm{NO}}J(u_n)-D_u^{\mathrm{true}}J(u_n)\|_{\mathcal{U}^*} \to 0.
\end{equation}
By adding and subtracting and using the triangle inequality, we can write
\begin{align*}
\|D_u^{\mathrm{true}}J(u_n)\|_{\mathcal{U}^*}\leq{}&\|D_u^{\mathrm{true}}J(u_n)-D_u^{\mathrm{NO}}J(u_n)\|_{\mathcal{U}^*}\\
&+ \|D_u^{\mathrm{NO}}J(u_n)\|_{\mathcal{U}^*}.
\end{align*}
Both terms go to zero, so $\|D_u^{\mathrm{true}}J(u_n)\|_{\mathcal{U}^*}\to 0$. Let $u_{n_k}\to\bar u$ in $\mathcal{U}$ be a subsequence. By the continuity of $D_u^{\mathrm{true}}J$ (Remark~\ref{rem:assumption2}),
\begin{equation}\notag
\|D_u^{\mathrm{true}}J(\bar u)\|_{\mathcal{U}^*}=\lim_{k\to\infty}\|D_u^{\mathrm{true}}J(u_{n_k})\|_{\mathcal{U}^*}=0,
\end{equation}
which completes the proof.
\end{proof}

Theorem~\ref{thm:stationary_consistency} concerns limit points at which the surrogate is exact. It is a consistency statement about the limit and does not assert that any optimizer produces a convergent sequence. It is also stated for an abstract sequence of iterates. We connect, therefore, the theorem to our actual algorithm for $\mathcal{P}_\mu$ defined in Section~\ref{sec:NO_for_OPC} with the following corollaries.

\begin{corollary}
\label{cor:pmu_thm1}
Fix $\mu>0$ and let $u_\mu\in\mathcal{U}_{ad}$ be a stationary point of
$\mathcal{P}_\mu$, i.e.\
\begin{equation}\notag
D_u^{\mathrm{NO}}J(u_\mu)
+2\mu\,(D_u\mathcal{R}_\theta(u_\mu))^{*}\mathcal{R}_\theta(u_\mu)=0.
\end{equation}
Then under the assumptions of Lemma~\ref{lemma:gradient_error},
\begin{align*}
\|D_u^{\mathrm{true}}J(u_\mu)\|_{\mathcal{U}^*}
\;\le\;
&\,C\,\|\mathcal{R}_\theta(u_\mu)\|_{\mathcal Z}\\
&+\|(D_u\mathcal{R}_\theta(u_\mu))^{*}p_\theta(u_\mu)\|_{\mathcal{U}^*}\\
&+2\mu\,\|(D_u\mathcal{R}_\theta(u_\mu))^{*}\mathcal{R}_\theta(u_\mu)\|_{\mathcal{U}^*}.
\end{align*}
\end{corollary}

\begin{proof}
The triangle inequality gives
\begin{align}\notag
\|D_u^{\mathrm{true}}J(u_\mu)\|_{\mathcal{U}^*}
&\le \|D_u^{\mathrm{true}}J(u_\mu)-D_u^{\mathrm{NO}}J(u_\mu)\|_{\mathcal{U}^*}\\
&+\|D_u^{\mathrm{NO}}J(u_\mu)\|_{\mathcal{U}^*}.\notag
\end{align}
The first term is bounded by $C\|\mathcal{R}_\theta\|_{\mathcal Z}+\|(D_u\mathcal{R}_\theta)^{*}p_\theta\|_{\mathcal{U}^*}$ via Lemma~\ref{lemma:gradient_error} and the second equals $2\mu\|(D_u\mathcal{R}_\theta)^{*}\mathcal{R}_\theta\|_{\mathcal{U}^*}$ by $\mathcal{P}_\mu$ stationarity.
\end{proof}

\begin{remark}
The three terms in Corollary~\ref{cor:pmu_thm1} correspond to three distinct sources of sub-optimality:
\begin{enumerate}
\item[(i)] $C\,\|\mathcal{R}_\theta(u_\mu)\|_{\mathcal Z}$ — the physics residual of the surrogate. Training reduces it and $\mathcal{P}_\mu$ penalizes it directly, but for fixed $\mu$ neither guarantees that it vanishes.
\item[(ii)] $\|(D_u\mathcal{R}_\theta)^{*}p_\theta\|_{\mathcal{U}^*}$ —
the sensitivity term, which depends on the trained surrogate and on the cost. The penalty does not directly bound it, it need not decay with longer training, and it is not minimized in $\mathcal{P}_\mu$.
\item[(iii)] $2\mu\|(D_u\mathcal{R}_\theta)^{*}\mathcal{R}_\theta\|_{\mathcal{U}^*}$ — the penalty-gradient term, which equals $\|D_u^{\mathrm{NO}}J(u_\mu)\|_{\mathcal{U}^*}$ by the stationarity condition of Corollary~\ref{cor:pmu_thm1}. Since $2\mu\|(D_u\mathcal{R}_\theta)^{*}\mathcal{R}_\theta\|_{\mathcal{U}^*}\le2\mu\|D_u\mathcal{R}_\theta\|_{\mathcal{B}(\mathcal{U},\mathcal{Z})}\|\mathcal{R}_\theta\|_{\mathcal{Z}}$, it is controlled by the residual of~(i) for fixed $\mu$, provided $\|D_u\mathcal{R}_\theta\|_{\mathcal{B}(\mathcal{U},\mathcal{Z})}$ stays bounded.

\end{enumerate}
Terms~(i) and~(iii) both vanish when the residual vanishes. Term~(ii) does not, so the bound of Corollary~\ref{cor:pmu_thm1} does not tend to zero with the residual unless the sensitivity term does.
\end{remark}

The bound of Corollary~\ref{cor:pmu_thm1} treats terms~(ii) and~(iii) separately. At a stationary point of $\mathcal{P}_\mu$, the fields behind the two terms can cancel, which gives a sharper bound.

\begin{corollary}\label{cor:pmu_sharp}
Fix $\mu>0$, let $u_\mu\in\mathcal{U}_{ad}$ be a stationary point of $\mathcal{P}_\mu$ as in Corollary~\ref{cor:pmu_thm1}, and let the assumptions of Lemma~\ref{lemma:gradient_error} hold. Then, with $\mathcal{R}_\theta$, $D_u\mathcal{R}_\theta$ and $p_\theta$ evaluated at $u_\mu$,
\begin{equation}\label{eq:pmu_identity}
D_u^{\theta}J(u_\mu)=(D_u\mathcal{R}_\theta)^{*}\bigl(p_\theta-2\mu\,\mathcal{R}_\theta\bigr)
\end{equation}
and
\begin{equation}\notag
\begin{split}
\|D_u^{\mathrm{true}}J(u_\mu)\|_{\mathcal{U}^*}\le{}& C\,\|\mathcal{R}_\theta\|_{\mathcal{Z}}\\
&+\|(D_u\mathcal{R}_\theta)^{*}(p_\theta-2\mu\,\mathcal{R}_\theta)\|_{\mathcal{U}^*},
\end{split}
\end{equation}
where $\mathcal{R}_\theta$ is identified with an element of $\mathcal{Z}^*$ as in~\eqref{eq:penalty_derivative}.
\end{corollary}
\begin{proof}
By Lemma~\ref{lemma:identity} and the stationarity condition,
\begin{equation}\notag
\begin{split}
D_u^{\theta}J(u_\mu)&=D_u^{\mathrm{NO}}J(u_\mu)+(D_u\mathcal{R}_\theta)^{*}p_\theta\\
&=-2\mu\,(D_u\mathcal{R}_\theta)^{*}\mathcal{R}_\theta+(D_u\mathcal{R}_\theta)^{*}p_\theta,
\end{split}
\end{equation}
which is~\eqref{eq:pmu_identity}. By the triangle inequality and the estimate of $D_u^{\theta}J-D_u^{\mathrm{true}}J$ in the proof of Lemma~\ref{lemma:gradient_error},
\begin{equation}\notag
\|D_u^{\mathrm{true}}J(u_\mu)\|_{\mathcal{U}^*}\le C\,\|\mathcal{R}_\theta\|_{\mathcal{Z}}+\|D_u^{\theta}J(u_\mu)\|_{\mathcal{U}^*},
\end{equation}
and~\eqref{eq:pmu_identity} gives the bound. The last claim follows from the triangle inequality for the second term.
\end{proof}

By~\eqref{eq:pmu_identity}, the adjoint gradient vanishes at $u_\mu$ if the functionals $2\mu\mathcal{R}_\theta$ and $p_\theta$ agree on the range of $D_u\mathcal{R}_\theta$. The penalty thus acts through $2\mu\mathcal{R}_\theta$ as an estimate of the adjoint $p_\theta$, in the same way as the constraint violation estimates the multiplier in the classical quadratic penalty method. By the triangle inequality, the second term of Corollary~\ref{cor:pmu_sharp} is at most $\|(D_u\mathcal{R}_\theta)^{*}p_\theta\|_{\mathcal{U}^*}+2\mu\|(D_u\mathcal{R}_\theta)^{*}\mathcal{R}_\theta\|_{\mathcal{U}^*}$. It is small when $(D_u\mathcal{R}_\theta)^{*}p_\theta$ and $2\mu(D_u\mathcal{R}_\theta)^{*}\mathcal{R}_\theta$ nearly cancel, even if each of them is large, as we observe in Section~\ref{sec:exp_stationary}.

There are, however, problems for which the adjoint is small on its own. Corollary~\ref{cor:vanishing_adjoint} bounds $p_\theta$ by the state derivative of the cost at the exact state and by the residual. In particular, when $D_yJ(G(u^\star),u^\star)=0$ at the true optimum, $p_\theta(u^\star)$ is bounded by the residual.

\begin{corollary}
\label{cor:vanishing_adjoint}
Let Assumptions~\ref{assumption_1}--\ref{assumption_3} hold and suppose that $\|(D_yF(\tilde y,u)^*)^{-1}\|_{\mathcal{B}(\mathcal{Y}^*,\mathcal{Z}^*)}\le C_{\mathrm{adj}}$ for all $u\in\mathcal{U}_{ad}$ and $\tilde y\in\mathcal{N}_u$. Then, for every $u\in\mathcal{U}_{ad}$,
\begin{equation}\notag
\|p_\theta\|_{\mathcal{Z}^*}\le C_{\mathrm{adj}}\bigl(\|D_yJ(y,u)\|_{\mathcal{Y}^*}+L_{DJ}C_{\mathrm{stab}}\|\mathcal{R}_\theta\|_{\mathcal{Z}}\bigr).
\end{equation}
Consequently, the sensitivity term $\|(D_u\mathcal{R}_\theta(u_n))^{*}p_\theta(u_n)\|_{\mathcal{U}^*}$ tends to zero along every sequence $\{u_n\}\subset\mathcal{U}_{ad}$ that converges in $\mathcal{U}$ to a control $u^\star\in\mathcal{U}_{ad}$ with $D_yJ(G(u^\star),u^\star)=0$, provided that $\|\mathcal{R}_\theta(u_n)\|_{\mathcal{Z}}\to0$ and that $\|D_u\mathcal{R}_\theta(u_n)\|_{\mathcal{B}(\mathcal{U},\mathcal{Z})}$ stays bounded.
\end{corollary}

\begin{proof}
By Assumption~\ref{assumption_2}\ref{assumption_2_iii}, $y_\theta\in\mathcal{N}_u$. Hence, by Definition~\ref{def:adjoints}, the bound on the inverse, the triangle inequality, Assumption~\ref{assumption_3} and Lemma~\ref{lemma:residual},
\begin{equation}\notag
\begin{split}
&\|p_\theta\|_{\mathcal{Z}^*}=\|(D_yF(y_\theta,u)^*)^{-1}D_yJ(y_\theta,u)\|_{\mathcal{Z}^*}\\
&\quad\le C_{\mathrm{adj}}\|D_yJ(y_\theta,u)\|_{\mathcal{Y}^*}\\
&\quad\le C_{\mathrm{adj}}\bigl(\|D_yJ(y,u)\|_{\mathcal{Y}^*}+\|D_yJ(y_\theta,u)-D_yJ(y,u)\|_{\mathcal{Y}^*}\bigr)\\
&\quad\le C_{\mathrm{adj}}\bigl(\|D_yJ(y,u)\|_{\mathcal{Y}^*}+L_{DJ}\|y_\theta-y\|_{\mathcal{Y}}\bigr)\\
&\quad\le C_{\mathrm{adj}}\bigl(\|D_yJ(y,u)\|_{\mathcal{Y}^*}+L_{DJ}C_{\mathrm{stab}}\|\mathcal{R}_\theta\|_{\mathcal{Z}}\bigr).
\end{split}
\end{equation}
For the sequence, the map $u\mapsto D_yJ(G(u),u)$ is continuous at $u^\star$ by Remark~\ref{rem:assumption2} and Assumption~\ref{assumption_1}\ref{assumption_1_i}, so the first term of the bound tends to zero along $\{u_n\}$. Hence $\|p_\theta(u_n)\|_{\mathcal{Z}^*}\to0$, and the claim follows from the operator norm inequality, as in the proof of Corollary~\ref{cor:adjoint_split}.
\end{proof}

For conditions met in Corollary~\ref{cor:vanishing_adjoint}, the problem $\mathcal{P}_\mu$ is consistent with Theorem~\ref{thm:stationary_consistency} in the usual sense, i.e., along stationary points of $\mathcal{P}_\mu$, all three conditions in Theorem~\ref{thm:stationary_consistency} hold if the residual vanishes. The residual appears explicitly in the objective of $\mathcal{P}_\mu$ and is thereby directly penalized. For example, a problem with a tracking cost with a reachable target, no terminal cost, and no regularization would have a vanishing adjoint $p$ at the optimum. This exact condition is restrictive. If $D_yJ(G(u^\star),u^\star)=0$ at a stationary point $u^\star$ of $\mathcal{P}$, then $p=0$ and hence $D_uJ(G(u^\star),u^\star)=0$. With a Tikhonov term in the cost, this implies $u^\star=0$. The stationary point is then the trivial zero control, which is usually not the solution of interest. The bound of Corollary~\ref{cor:vanishing_adjoint} is, however, quantitative. The adjoint $p_\theta$, and with it the sensitivity term, is small whenever $\|D_yJ(y,u)\|_{\mathcal{Y}^*}$ and the residual are small, as for the recovery problems of Section~\ref{sec:experiments}.

In summary, we have shown that the physics residual
$\|\mathcal{R}_\theta\|_{\mathcal Z}$ bounds the state error (Lemma~\ref{lemma:residual}), the cost error (Corollary~\ref{corollary:1}) and the gradient error up to an additional sensitivity term (Lemma~\ref{lemma:gradient_error}). Theorem~\ref{thm:stationary_consistency}
combines these into a consistency statement under three vanishing
conditions on the iterates. Of these, the residual is directly penalized, and the outer optimizer is designed to drive the penalized stationarity residual toward zero. However, the individual penalty-gradient term need not vanish, and the penalty does not directly bound the sensitivity term. At a control $u^\star$ with $D_yJ(G(u^\star),u^\star)=0$, the sensitivity term is bounded by the residual (Corollary~\ref{cor:vanishing_adjoint}). Otherwise, the adjoint-corrected gradient of Section~\ref{sec:ac} removes it from the gradient-error bound at the cost of one linear adjoint solve per iteration.

\subsection{Adjoint-Corrected Gradients}\label{sec:ac}
\begin{figure}[t]
  \centering
  \resizebox{0.99\columnwidth}{!}{\definecolor{aorange}{HTML}{FD4F00}
\definecolor{aamber}{HTML}{F5B041}
\definecolor{abrown}{HTML}{8C3A00}
\definecolor{ablue}{HTML}{2E5C8A}
\colorlet{netfill}{aorange!13}\colorlet{netdraw}{aorange}
\colorlet{varfill}{white}\colorlet{vardraw}{black!80}\colorlet{eqfill}{white}\colorlet{eqdraw}{black!45}
\colorlet{labcol}{black!75}\colorlet{arrcol}{black!80}\colorlet{keycol}{aorange}\colorlet{keytext}{aorange!80!black}
\colorlet{solvefill}{aamber!35}\colorlet{solvedraw}{abrown}\colorlet{keycol2}{abrown}\colorlet{keytext2}{abrown}
\begin{tikzpicture}[
    >={Latex[length=1.6mm,width=1.4mm]},
    every node/.style = {font=\footnotesize},
    var/.style = {
        circle, draw=vardraw, thick, inner sep=1pt, minimum size=7mm, fill=varfill,
    },
    netbox/.style = {
        draw=netdraw, rounded corners=2pt, thick,
        minimum width=15mm, minimum height=8.5mm,
        align=center, fill=netfill,
    },
    eqbox/.style = {
        draw=eqdraw, dashed, rounded corners=2pt, thick,
        inner sep=4pt, align=center, fill=eqfill,
    },
    solvebox/.style = {
        draw=solvedraw, rounded corners=2pt, thick,
        inner sep=4pt, align=center, fill=solvefill,
    },
    lab/.style = {font=\scriptsize, text=labcol},
    arr/.style = {-Latex, thick, color=arrcol},
    keyarr/.style = {-Latex, thick, color=keycol},
    keyarr2/.style = {-Latex, thick, color=keycol2},
]

\node[var]    (u)  at (0.7, 3.7) {$u$};
\node[lab, above=2pt of u] {control};
\node[netbox] (no) at (2.5, 3.7) {$G_\theta$};
\node[lab, above=2pt of no] {neural operator};
\node[var]    (y)  at (4.3, 3.7) {$y_\theta$};
\node[lab, above=2pt of y] {state};
\node[eqbox, anchor=east] (cost) at (9.55, 3.7) {
    $J_\mu(u) = J(y_\theta,u) + \mu\|\mathcal{R}_\theta\|_{\mathcal{Z}}^{2}$\\[1pt]
    $\mathcal{R}_\theta = F(y_\theta,u)$};
\node[lab, above=2pt of cost] {penalized cost};

\node[solvebox, anchor=east] (adj) at (9.55, 2.2) {
    $D_yF(y_\theta,u)^{*}p_\theta = -\,D_yJ(y_\theta,u)$};
\node[lab, left=6pt of adj, align=right]
    {linear adjoint solve\\at the surrogate state};

\node[eqbox, anchor=east] (grad) at (9.55, 0.7) {
    $D_u^{\theta}J(u) = D_uJ(y_\theta,u) + D_uF(y_\theta,u)^{*}p_\theta$\\[1pt]
    $g = D_u^{\theta}J(u) + 2\mu\,(D_u\mathcal{R}_\theta)^{*}\mathcal{R}_\theta$};
\node[lab, below=2pt of grad] {adjoint-corrected gradient};
\node[eqbox] (upd) at (2.3, 0.7) {$u \,\leftarrow\, u - \eta\, g$};
\node[lab, below=2pt of upd] {optimization step};

\draw[arr] (u)  -- (no);
\draw[arr] (no) -- (y);
\draw[arr] (y)  -- (cost);
\draw[keyarr2] (cost.south) -- (cost.south |- adj.north);
\draw[keyarr2] (adj.south)  -- (adj.south |- grad.north)
    node[midway, right=3pt, font=\scriptsize, text=keytext2] {$p_\theta$};
\draw[arr] (grad) -- (upd);
\draw[arr] (upd.west) -| (u.south);

\end{tikzpicture}}
    \caption{The adjoint-corrected optimization loop (Section~\ref{sec:ac}). Backpropagation of the cost through $G_\theta$ is replaced by a linear adjoint solve at the surrogate state $y_\theta$, which removes the sensitivity term $\|(D_u\mathcal{R}_\theta)^{*}p_\theta\|$ of Lemma~\ref{lemma:gradient_error} by Lemma~\ref{lemma:identity}. The residual-penalty term is unchanged.}
  \label{fig:method_adjoint}
\end{figure}
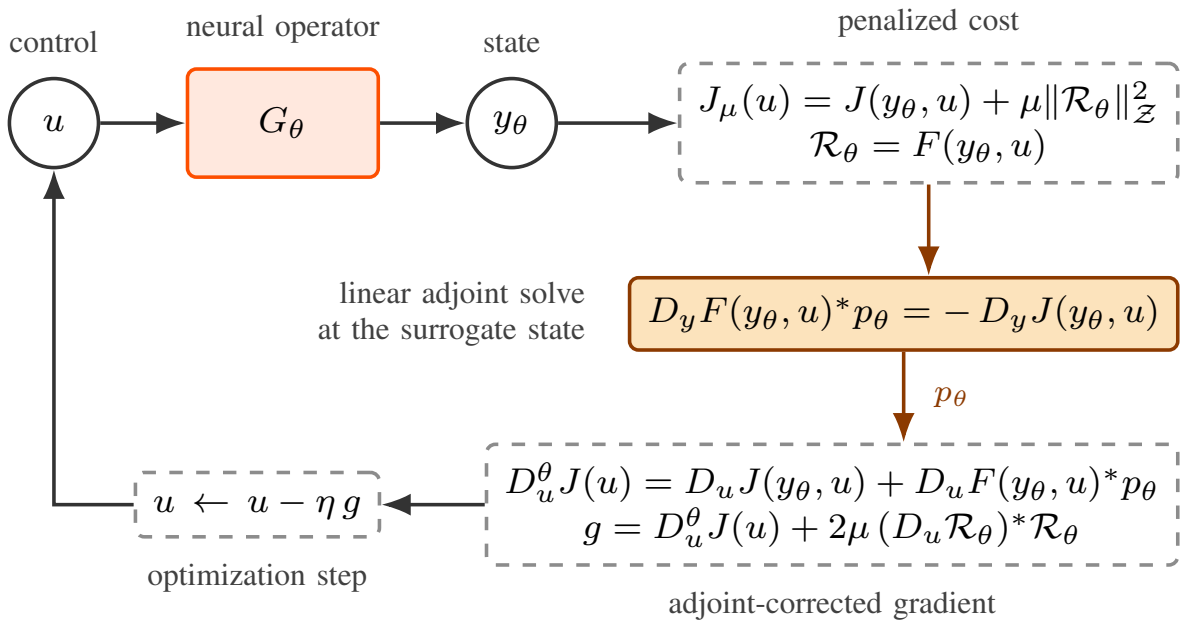

To eliminate the error induced by the sensitivity term $\|(D_u\mathcal{R}_\theta)^{*}p_\theta\|_{\mathcal{U}^*}$ in Lemma~\ref{lemma:gradient_error}, we propose an adjoint-corrected gradient method (Figure~\ref{fig:method_adjoint}). The adjoint-corrected method requires an additional solve for the adjoint variable $p_\theta$ from the adjoint equation evaluated at the estimated state $y_\theta$, i.e., solving the linear equation
\begin{equation}\notag
    D_y F(y_\theta, u)^{*}\, p_\theta = -\,D_y J(y_\theta, u) \quad \text{in } \mathcal{Y}^*.
\end{equation}
Similar to the backpropagation method, the adjoint-corrected gradient method requires a forward pass of the neural operator for the state and evaluation of the residual, but no conventional forward solve of the differential equation itself.  The gradient is then constructed after solving the adjoint equation. Thus, we summarize the method in the following steps:
\begin{enumerate}
  \item \textbf{Forward pass:}
  \begin{equation}\notag
    y_\theta = G_\theta(u).
  \end{equation}

  \item \textbf{Residual:}
  \begin{equation}\notag
    \mathcal{R}_\theta(u) = F(y_\theta, u).
  \end{equation}

  \item \textbf{Linear adjoint solve at the surrogate state:} find
  $p_\theta \in \mathcal{Z}^{*}$ from
  \begin{equation}\notag
    D_y F(y_\theta, u)^{*}\, p_\theta = -\,D_y J(y_\theta, u).
  \end{equation}

  \item \textbf{Adjoint-corrected gradient:}
  \begin{equation}\notag
    D^{\theta}_u J(u) = D_u J(y_\theta, u) + D_u F(y_\theta, u)^{*}\, p_\theta \quad \text{in } \mathcal{U}^*.
  \end{equation}

  \item \textbf{Penalty gradient and update:} with step size $\eta > 0$,
  \begin{align*}
    g &= D^{\theta}_u J(u) + 2\mu\,\bigl(D_u \mathcal{R}_\theta(u)\bigr)^{*} \mathcal{R}_\theta(u),\\
    \qquad
    u &\leftarrow u - \eta\, g.
  \end{align*}
\end{enumerate}
The method applies to any trained operator whose prediction $y_\theta$ is regular enough for $F$, $D_yF$ and $D_uF$ to be evaluated at $y_\theta$, and for which the adjoint equation at $y_\theta$ is well posed (Assumption~\ref{assumption_2}\ref{assumption_2_ii}--\ref{assumption_2_iii}).

By Lemma~\ref{lemma:identity}, the direction
\begin{equation}\label{eq:corrected_field}
g^\theta_\mu(u):=D^\theta_uJ(u)+2\mu\,(D_u\mathcal{R}_\theta(u))^*\mathcal{R}_\theta(u)
\end{equation}
equals $D_uJ_\mu(u)+(D_u\mathcal{R}_\theta(u))^*p_\theta(u)$, the gradient of $J_\mu$ plus a correction term. The correction is in general not the gradient of any functional, so $g^\theta_\mu$ is a search direction and not a gradient, and we make no claim on the convergence of descent methods driven by it. For $\mu>0$, the penalty term still requires the derivative of $G_\theta$. The adjoint solve replaces backpropagation only for the cost term.

\begin{remark}\label{rem:bilevel}
The reduced form of $\mathcal{P}$ has the nested structure familiar from bilevel optimization, in which the outer problem minimizes $J(y,u)$ over $u$ and the inner problem solves $F(y,u)=0$ for $y$. In bilevel optimization, the gradient of the outer objective is obtained either by unrolling, i.e., differentiating through the iterations of an inner solver like automatic differentiation, or by implicit differentiation, which solves
\begin{equation}\notag
D_yF(y,u)^{*}p=-D_yJ(y,u)
\end{equation}
and forms $D_uJ(y,u)+D_uF(y,u)^{*}p$~\cite{blondel2022efficient}. The backpropagated gradient~\eqref{eq:def_NO_gradient} corresponds to unrolling, with the neural operator in the role of the solver, and the adjoint-corrected gradient to implicit differentiation evaluated at the predicted state $y_\theta$. 
\end{remark}

\begin{remark}\label{rem:post_hoc}
The adjoint-corrected gradient can be read as a swap of Jacobians. Let, by Assumption~\ref{assumption_2}\ref{assumption_2_ii},
\begin{equation}\label{eq:S_theta}
S_\theta := -D_yF(y_\theta,u)^{-1}D_uF(y_\theta,u)
\end{equation}
denote the Jacobian that the linearized equation assigns to the solution
operator at the predicted state. Solving~\eqref{eq:approximate_adjoint} for $p_\theta$ gives
\begin{equation}\notag
p_\theta = -\bigl(D_yF(y_\theta,u)^{*}\bigr)^{-1}D_yJ(y_\theta,u),
\end{equation}
so that the adjoint term in the adjoint gradient~\eqref{eq:def_adjoint_gradient} becomes
\begin{equation}\notag
\begin{split}
&D_uF(y_\theta,u)^{*}p_\theta\\
&\quad= -D_uF(y_\theta,u)^{*}\bigl(D_yF(y_\theta,u)^{*}\bigr)^{-1}D_yJ(y_\theta,u)\\
&\quad= -\bigl(D_yF(y_\theta,u)^{-1}D_uF(y_\theta,u)\bigr)^{*}D_yJ(y_\theta,u)\\
&\quad= S_\theta^{*}\,D_yJ(y_\theta,u),
\end{split}
\end{equation}
where the second equality uses $A^{*}(B^{*})^{-1} = (B^{-1}A)^{*}$ and the
third is~\eqref{eq:S_theta}. Inserting this into~\eqref{eq:def_adjoint_gradient} yields
\begin{equation}\notag
D^{\theta}_u J(u) = S_\theta^{*}D_yJ(y_\theta,u) + D_uJ(y_\theta,u),
\end{equation}
which is the backpropagated gradient~\eqref{eq:def_NO_gradient} with the
operator's own Jacobian $D_uG_\theta(u)$ replaced by $S_\theta$. The former is
a property of the trained network and need not agree with the sensitivity of
the differential equation, whereas the latter is determined by the equation
itself. Derivative-informed training~\cite{yao2025difno,luo2025efficient}
addresses the same mismatch from the other side, by training $D_uG_\theta$
toward the true Jacobian using derivative samples of the true operator,
whereas we leave the trained operator untouched and replace its Jacobian at use
time, which requires only the prediction $y_\theta$ and one linear solve.
Residual-based corrections~\cite{cao2023residual,jha2023corrector} use the same
linearized operator to correct the predicted state rather than the gradient.
Moreover, by~\eqref{eq:S_theta} and the chain rule, $D_u\mathcal{R}_\theta=D_yF(y_\theta,u)\,(D_uG_\theta(u)-S_\theta)$, so the sensitivity term of Lemma~\ref{lemma:gradient_error} equals $\|(D_uG_\theta(u)-S_\theta)^{*}D_yJ(y_\theta,u)\|_{\mathcal{U}^*}$. It measures the mismatch between the two Jacobians and is the counterpart of the term with $D_uG-D_uG_\theta$ in Remark~\ref{rem:derivative_informed}.
\end{remark}

For the adjoint-corrected gradient, we can derive a similar error bound between the gradient $D_u^\theta J$ and the true gradient $D_u^{\mathrm{true}}J$, which we state in the following corollary. 

\begin{corollary}\label{cor:ac-grad}
Under Assumption~\ref{assumption_1}\ref{assumption_1_i} and Assumptions~\ref{assumption_2}--\ref{assumption_3}, with $C=L_GC_{\mathrm{stab}}$ as in Lemma~\ref{lemma:gradient_error},
\begin{equation}\notag
\bigl\|D^{\theta}_u J(u) - D^{\mathrm{true}}_u J(u)\bigr\|_{\mathcal{U}^*}
\le C\, \|\mathcal{R}_\theta(u)\|_{\mathcal{Z}}.
\end{equation}
\end{corollary}
\begin{proof}
The proof is the second term estimate in Lemma~\ref{lemma:gradient_error}.
\end{proof}

Since the sensitivity term no longer appears in Corollary~\ref{cor:ac-grad}, the conclusion of Theorem~\ref{thm:stationary_consistency} holds for the adjoint-corrected gradient under two vanishing conditions instead of three. We thereby update the conditions in the following theorem. 

\begin{theorem}\label{thm:ac}
Let Assumption~\ref{assumption_1}\ref{assumption_1_i} and Assumptions~\ref{assumption_2}--\ref{assumption_3} hold, let $G_\theta$ be a fixed neural operator, and let $\{u_n\}\subset\mathcal{U}_{ad}$ be a sequence of iterates such that
\begin{align*}
&\|D^{\theta}_u J(u_n)\|_{\mathcal{U}^*} \to 0, \\
&\|\mathcal{R}_\theta(u_n)\|_\mathcal{Z} \to 0
\end{align*}
as $n \to \infty$, and let $\bar{u} \in \mathcal{U}_{ad}$ be an
accumulation point of $\{u_n\}$ in the norm of $\mathcal{U}$. Then
$\bar{u}$ is a stationary point of $\mathcal{P}$:
\begin{equation}\notag
D^{\mathrm{true}}_u J(\bar{u}) = 0.
\end{equation}
\end{theorem}
\begin{proof}
By Corollary~\ref{cor:ac-grad}, if
\begin{equation}\notag
\|\mathcal{R}_\theta(u_n)\|_{\mathcal Z}\to 0
\end{equation}
then
\begin{equation}\notag
\|D_u^{\theta}J(u_n)-D_u^{\mathrm{true}}J(u_n)\|_{\mathcal{U}^*} \to 0.
\end{equation}
By adding and subtracting and using the triangle inequality, we have
\begin{align*}
\|D_u^{\mathrm{true}}J(u_n)\|_{\mathcal{U}^*}\leq{}&\|D_u^{\mathrm{true}}J(u_n)-D_u^{\theta}J(u_n)\|_{\mathcal{U}^*}\\
&+ \|D_u^{\theta}J(u_n)\|_{\mathcal{U}^*}.
\end{align*}
Both terms go to zero, so $\|D_u^{\mathrm{true}}J(u_n)\|_{\mathcal{U}^*}\to 0$. Let $u_{n_k}\to\bar u$ in $\mathcal{U}$ be a subsequence. By the continuity of $D_u^{\mathrm{true}}J$ (Remark~\ref{rem:assumption2}),
\begin{equation}\notag
\|D_u^{\mathrm{true}}J(\bar u)\|_{\mathcal{U}^*}=\lim_{k\to\infty}\|D_u^{\mathrm{true}}J(u_{n_k})\|_{\mathcal{U}^*}=0,
\end{equation}
which completes the proof.
\end{proof}

\begin{remark}\label{rem:sequence_surrogates}
The constants $C_{\mathrm{stab}}$ and $L_G$ of Assumptions~\ref{assumption_2}--\ref{assumption_3} depend on $F$ and $J$ only, and not on $\theta$. The proofs of Theorems~\ref{thm:stationary_consistency} and~\ref{thm:ac} therefore remain valid when the fixed operator $G_\theta$ is replaced by a sequence $G_{\theta_n}$ that satisfies Assumption~\ref{assumption_2}\ref{assumption_2_iii}, and for Theorem~\ref{thm:stationary_consistency} also Assumption~\ref{assumption_1}\ref{assumption_1_ii}, for every $n$, with the residual, the adjoint and the gradients in the hypotheses evaluated for $\theta_n$ at $u_n$. In this form, the theorems are consistency statements for surrogates that improve along the sequence, for example by further training, and they do not require one fixed surrogate to be exact at $\bar u$.
\end{remark}

Like Theorem~\ref{thm:stationary_consistency}, Theorem~\ref{thm:ac} concerns limit points at which the surrogate is exact, and it is stated for an abstract sequence of iterates. The following corollary connects it to the adjoint-corrected method, whose endpoints are zeros of the corrected field~\eqref{eq:corrected_field}, not stationary points of $\mathcal{P}_\mu$.

\begin{corollary}\label{cor:ac-stat}
Fix $\mu \ge 0$ and let $u_\mu \in \mathcal{U}_{ad}$ be a zero of the corrected field, $g^\theta_\mu(u_\mu)=0$, i.e.
\begin{equation}\notag
D^{\theta}_u J(u_\mu) + 2\mu \bigl(D_u \mathcal{R}_\theta(u_\mu)\bigr)^{*} \mathcal{R}_\theta(u_\mu) = 0.
\end{equation}
Then, under Assumption~\ref{assumption_1}\ref{assumption_1_i} and Assumptions~\ref{assumption_2}--\ref{assumption_3}, and Assumption~\ref{assumption_1}\ref{assumption_1_ii} if $\mu>0$,
\begin{equation}\notag
\begin{split}
\|D^{\mathrm{true}}_u J(u_\mu)\|_{\mathcal{U}^*}
&\le \Bigl(C + 2\mu\, \|D_u \mathcal{R}_\theta(u_\mu)\|_{\mathcal{B}(\mathcal{U},\mathcal{Z})}\Bigr)\\
&\quad\cdot\|\mathcal{R}_\theta(u_\mu)\|_{\mathcal{Z}}.
\end{split}
\end{equation}
\end{corollary}
\begin{proof}
Adding and subtracting and applying the triangle inequality gives
\begin{align*}
\|D^{\mathrm{true}}_u J(u_\mu)\|_{\mathcal{U}^*}
\le{}& \|D^{\mathrm{true}}_u J(u_\mu)-D_u^{\theta}J(u_\mu)\|_{\mathcal{U}^*}\\
&+\|D^{\theta}_u J(u_\mu)\|_{\mathcal{U}^*}.
\end{align*}
The first term of the right-hand side gives $C\, \|\mathcal{R}_\theta(u_\mu)\|_{\mathcal{Z}}$ by Corollary~\ref{cor:ac-grad}. Further, writing $D^{\theta}_u J(u_\mu)=- 2\mu \bigl(D_u \mathcal{R}_\theta(u_\mu)\bigr)^{*} \mathcal{R}_\theta(u_\mu)$, inserting it into the second term and factoring out $\|\mathcal{R}_\theta(u_\mu)\|_{\mathcal{Z}}$ completes the proof.
\end{proof}

Corollary~\ref{cor:ac-grad}, Theorem~\ref{thm:ac} and Corollary~\ref{cor:ac-stat} with $\mu=0$ use no derivative of $G_\theta$ and they require only that the prediction lies in $\mathcal{N}_u$ (Assumption~\ref{assumption_2}\ref{assumption_2_iii}). The adjoint-corrected gradient is therefore defined and estimated without Assumption~\ref{assumption_1}\ref{assumption_1_ii}, which the backpropagated gradient needs (Remark~\ref{rem:observations}).

In computations, the endpoint satisfies the stationarity condition only up to a defect, and the bounds extend as follows.

\begin{corollary}[Inexact endpoints]\label{cor:inexact}
For $u\in\mathcal{U}_{ad}$ define the stationarity defects $\varepsilon_{\mathrm{BP}}(u):=\|D_uJ_\mu(u)\|_{\mathcal{U}^*}$, where $D_uJ_\mu=D_u^{\mathrm{NO}}J+2\mu(D_u\mathcal{R}_\theta)^*\mathcal{R}_\theta$, and $\varepsilon_{\mathrm{AC}}(u):=\|g^\theta_\mu(u)\|_{\mathcal{U}^*}$ with $g^\theta_\mu$ from~\eqref{eq:corrected_field}. Then
\begin{align*}
\|D_u^{\mathrm{true}}J(u)\|_{\mathcal{U}^*}&\le C\|\mathcal{R}_\theta(u)\|_{\mathcal{Z}}+\|(D_u\mathcal{R}_\theta)^*p_\theta\|_{\mathcal{U}^*}\\
&\quad+2\mu\,\|(D_u\mathcal{R}_\theta)^*\mathcal{R}_\theta\|_{\mathcal{U}^*}+\varepsilon_{\mathrm{BP}}(u),\\
\|D_u^{\mathrm{true}}J(u)\|_{\mathcal{U}^*}&\le C\|\mathcal{R}_\theta(u)\|_{\mathcal{Z}}+2\mu\,\|(D_u\mathcal{R}_\theta)^*\mathcal{R}_\theta\|_{\mathcal{U}^*}\\
&+\varepsilon_{\mathrm{AC}}(u).
\end{align*}
The first estimate requires the assumptions of Lemma~\ref{lemma:gradient_error}. The second requires Assumption~\ref{assumption_1}\ref{assumption_1_i} and Assumptions~\ref{assumption_2}--\ref{assumption_3}, and Assumption~\ref{assumption_1}\ref{assumption_1_ii} only if $\mu>0$. The defect $\varepsilon_{\mathrm{AC}}$ is not an objective-stationarity measure.
\end{corollary}
\begin{proof}
Add and subtract the computed field, then apply Lemma~\ref{lemma:gradient_error}, respectively Corollary~\ref{cor:ac-grad}, and the triangle inequality.
\end{proof}

With the adjoint-corrected gradient, the remaining error term, the residual, is directly penalized in $\mathcal{P}_\mu$. However, as we will show in Section~\ref{sec:exp_penalty}, the penalty term is not strictly necessary for the adjoint-corrected gradient method but provides value to the process in two cases, namely:
\begin{enumerate}
    \item when the physics-informed neural operator is inaccurate, the residual penalty helps to guide the optimizer and prevents the optimizer from exploiting surrogate errors.
    \item when the solution lies out-of-distribution for the neural operator's prediction capabilities, the residual penalty acts as a safeguard.
\end{enumerate}

\subsection{Finite-Dimensional Spaces}\label{sec:finite_dim}
In our practical implementation, we replace the spaces $\mathcal{U},\mathcal{Y},\mathcal{Z}$ with their grid-discretized counterparts  $\mathcal{U}_h,\mathcal{Y}_h,\mathcal{Z}_h$ and the integrals defining their norms with quadrature integration on the same grid. The implemented networks act on finite-dimensional control vectors $u_h\in\mathcal{U}_h$. On these spaces, coordinate extraction and point interpolation are bounded linear maps, so the discrete analogue of Assumption~\ref{assumption_1}\ref{assumption_1_ii} holds for the networks of Section~\ref{sec:experiments}. We do not identify grid values with a bounded point evaluation on $L^2$, and we claim no observation or stability constants that are uniform in the grid. Our analysis and bounds remain applicable for the discretized setting, which we formalize in the following proposition.

\begin{proposition}\label{prop:finite_dim}
Let $\mathcal{U}_h,\mathcal{Y}_h,\mathcal{Z}_h$ be finite-dimensional spaces of grid functions with the discrete norms of the implementation, and let $F^h:\mathcal{Y}_h\times\mathcal{U}_h\to\mathcal{Z}_h$ and $J^h:\mathcal{Y}_h\times\mathcal{U}_h\to\mathbb{R}$ be the discrete constraint operator and cost. Assume that the discrete analogues of Assumptions~\ref{assumption_1}--\ref{assumption_3} hold, in particular the discrete residual stability
\begin{equation}\notag
\|\tilde y_h-y_h\|_{\mathcal{Y}_h}\le C_{\mathrm{stab}}^h\|F^h(\tilde y_h,u_h)\|_{\mathcal{Z}_h}
\end{equation}
for all $\tilde y_h\in\mathcal{N}_{u_h}$, and the invertibility of $D_yF^h$. Then Lemmas~\ref{lemma:residual}--\ref{lemma:gradient_error}, Theorems~\ref{thm:stationary_consistency} and~\ref{thm:ac}, and their corollaries hold for the discrete problems $\mathcal{P}_h$ and $\mathcal{P}_{\mu,h}$, with all spaces, norms, derivatives and constants replaced by their discrete counterparts. Under the discrete analogue of Assumption~\ref{assumption:prop1_local}, the same holds for Proposition~\ref{prop:regularization_effect}.
\end{proposition}

\begin{proof}
The proofs of the continuous results use only the chain rule, the triangle inequality, residual stability, the Lipschitz bounds, and the solvability of the adjoint equation. Since these are assumed for the discrete maps, the same arguments apply.
\end{proof}

The discrete spaces carry the inner products of their discrete norms, which are sums over the grid with quadrature weights. The identification of $\mathcal{R}_\theta$ with an element of $\mathcal{Z}_h^*$ in the penalty gradient~\eqref{eq:penalty_derivative} is then the one that automatic differentiation of $\|\mathcal{R}_\theta\|_{\mathcal{Z}_h}^2$ performs. For a discrete $L^2$ norm with equal weights, it is a multiplication by a constant.

A numerical scheme for the differential equation is a discrete constraint operator $F^h$ in the sense of Proposition~\ref{prop:finite_dim}. We write
\begin{equation}\label{eq:res_solver}
\mathcal{R}_\theta^h:=F^h(\Pi_h y_\theta,u)
\end{equation}
for the residual of the scheme at the network state, where $\Pi_h$ maps the prediction to the unknowns of the scheme. These are the nodal values of the prediction, or an interpolation of them when the scheme places its unknowns on a different grid. The collocation residual $\mathcal{R}_\theta$ of~\eqref{eq:res_full}, evaluated as in training by automatic or spectral differentiation of $y_\theta$, is a different discretization of $F(y_\theta,u)$. The two agree only up to discretization error. The results of Proposition~\ref{prop:finite_dim} hold when the residual and the adjoint belong to the same discrete operator. If the true gradient and the adjoint $p_\theta$ are computed with the scheme $F^h$, the matching residual is $\mathcal{R}_\theta^h$, not $\mathcal{R}_\theta$.

Our error bounds are conditional on residual stability, local well-posedness of the state linearization and its adjoint, and uniform Lipschitz constants, formulated for compatible state, control and residual spaces. In the discrete setting, the constants of Proposition~\ref{prop:finite_dim} may depend on the grid.

Under its assumptions, Proposition~\ref{prop:finite_dim} covers the computations of Section~\ref{sec:experiments}, where the penalty uses the collocation residual and the bounds take the mixed form stated there. Next, we illustrate empirically our derived bounds for grid-discretized settings by numerical experiments.

\begin{table*}[t]
  \centering
  \caption{Parameters of the experiments.}
  \label{tab:setup}
  \begingroup\scriptsize\setlength{\tabcolsep}{1.5pt}
\begin{tabular*}{\textwidth}{@{}l@{\extracolsep{\fill}}llll@{}}
\toprule
 & Duffing & Allen--Cahn & Semilinear elliptic & Navier--Stokes\\
\midrule
Equation & $\ddot y+\delta\dot y+y+y^3=u$ & $\partial_t y=\varepsilon\partial_x^2y+y-y^3+u$ & $-\nu\Delta y+y^3=u$ & \begin{tabular}[t]{@{}l@{}}$-\nu\Delta y+(y\cdot\nabla)y+\nabla q=u$,\\ $\nabla\cdot y=0$\end{tabular}\\
Coefficient & $\delta=0.3$ & $\varepsilon=0.01$ & $\nu=0.02$ & $\nu=0.02$\\
Domain & $t\in(0,1)$ & $(0,1)\times(0,1)$ & $\Omega=(0,1)^2$ & $\Omega=(0,1)^2$\\
Initial value & $y(0)=1$, $\dot y(0)=0$ & $y(x,0)=0$ & -- & --\\
Boundary values & -- & $y(0,t)=y(1,t)=0$ & $y=0$ on $\partial\Omega$ & $y=0$ on $\partial\Omega$\\
Grid & $N_t=101$ & $N_t=N_x=32$ & $64\times64$ nodes & $64\times64$ nodes\\
Reference solver & RK4 & IMEX (implicit diffusion) & five-point scheme, Newton, PCG & MAC scheme, Newton, sparse LU\\
Cost 1 & \begin{tabular}[t]{@{}l@{}}terminal, $y_T=0$,\\ $\lambda_J=0.1$\end{tabular} & \begin{tabular}[t]{@{}l@{}}tracking, $y_d=\frac12\sin\pi x$,\\ $\lambda_J=0.1$\end{tabular} & \begin{tabular}[t]{@{}l@{}}tracking, $y_d=1.5\sin\pi x_1\sin\pi x_2$,\\ $\lambda_J=0.1$\end{tabular} & \begin{tabular}[t]{@{}l@{}}tracking, one vortex,\\ $\lambda_J=0.1$\end{tabular}\\
Cost 2 & running, $Q=I$, $R=0.05$ & recovery, $y_d=G(u_d)$, $\lambda_J=10^{-3}$ & recovery, $y_d=G(u_d)$, $\lambda_J=10^{-3}$ & recovery, $y_d=G(u_d)$, $\lambda_J=10^{-3}$\\
\midrule
DeepONet & $m=101$, $K=128$ & $m=1024$, $K=1024$ & $m=4096$, $K=1024$ & $m=8192$, $K=768$\\
FNO & 1-D, 16 modes, width 64 & 2-D, 12$\times$12 modes, width 32 & 2-D, 16$\times$16 modes, width 32 & 2-D, 16$\times$16 modes, width 32\\
 & \multicolumn{4}{l@{}}{elliptic and Navier--Stokes: output projected onto the retained modes}\\
Activation & \multicolumn{4}{l@{}}{$\tanh$ (DeepONet branch and trunk), GELU (FNO)}\\
Batch size & 50 & 100 (DeepONet), 50 (FNO) & 100 (DeepONet), 50 (FNO) & 100 (DeepONet), 50 (FNO)\\
Loss weights & IC 10 & IC and BC 50 & BC 50 & BC 50, divergence 1\\
Training & \multicolumn{4}{l@{}}{300\,000 steps, Adam, cosine decay from $10^{-4}$, no data term}\\
Training controls & \multicolumn{4}{l@{}}{GRF or polynomial, $\max|u|$ uniform in $[0,3]$}\\
\midrule
Iterations & 2000 & 1500 (tracking), 3000 (recovery) & 1500 (tracking), 3000 (recovery) & 1500 (tracking), 3000 (recovery)\\
Step size & 0.05 & 0.05 (tracking), 0.1 (recovery) & 0.05 (tracking), 0.1 (recovery) & 0.05 (tracking), 0.1 (recovery)\\
Optimizer & \multicolumn{4}{l@{}}{Adam, step size halved every 500 iterations, $u_0=0$}\\
Reference optimum & \multicolumn{4}{l@{}}{exact gradient, with the same optimizer (Duffing, Allen--Cahn tracking) or L-BFGS-B in float64 (Allen--Cahn recovery, elliptic, Navier--Stokes)}\\
\bottomrule
\end{tabular*}
\endgroup

\end{table*}

\section{Numerical Experiments}\label{sec:experiments}

We illustrate the theoretical results of Section~\ref{sec:theoretical_analysis} on four differential equations with eight optimal-control problems. Experiments are organized by theoretical claims so that each figure relates to one or more statements, with the exception of the last subsection, where we compare computational costs for the 2-D PDEs against a classical adjoint method. First, we introduce our problems, and then we present our results.

\subsection{Problem Setups}\label{sec:setups}
We present the following optimal control problems and their respective differential equation constraints, with their parameters listed in Table~\ref{tab:setup}. The problems are described in increasing order of difficulty, considering computational cost as well as technical implementation effort.
\paragraph{Duffing oscillator (ODE)} We study the forced damped Duffing equation~\cite{kovacic2011duffing}
\begin{equation}
\begin{split}
&\ddot y + \delta\dot y + y + y^3 = u(t),\quad t\in[0,T],\\
&y(0)=y_0,\quad \dot y(0)=\dot y_0,
\end{split}
\end{equation}
with a terminal cost with control regularization and a quadratic running cost
\begin{align}
J^{\mathrm{term}}(u) &= \|y(T)-y_T\|^2+\lambda_J\|u\|_{L^2}^2, \label{eq:cost_mayer}\\
J^{\mathrm{run}}(u) &= \int_0^T\bigl(y^\top Q y + R\,u^2\bigr)\,dt, \label{eq:cost_lqr}
\end{align}
used as the two cost variants. We call them the terminal cost and the running cost. We chose these cost functions as they represent common cost functions in optimal control problems, i.e., a cost on the state at the final time and a quadratic cost over the whole time interval. We write the equation as a first-order system for $y=(y_1,y_2):=(y,\dot y)$, with $\mathcal{Y}=H^1(0,T;\mathbb{R}^2)$ and $\mathcal{Z}=L^2(0,T;\mathbb{R}^2)\times\mathbb{R}^2$, where the second component of $F$ is the initial condition. In~\eqref{eq:cost_mayer}, $\|y(T)-y_T\|$ is the Euclidean norm of $(y_1,y_2)(T)-y_T$, and the target is $y_T=(0,0)$.

\paragraph{Allen--Cahn equation (parabolic PDE)} For the second differential equation, we study the Allen--Cahn partial differential equation
\begin{equation}
\begin{split}
&\partial_t y = \varepsilon\,\partial_x^2 y + y - y^3 + u(x,t),\\
&(x,t)\in (0,1)\times(0,T),
\end{split}
\end{equation}
with homogeneous Dirichlet boundary conditions and zero initial condition, both imposed through $F$ as in~\eqref{eq:F_components}, and the tracking cost
\begin{equation}\label{eq:tracking_cost}
J^{\mathrm{std}}(u)=\varepsilon_{\mathrm{obj}}\|y-y_d\|^2+\lambda_J\|u\|^2.
\end{equation}
Both norms are $L^2$ norms over $\Omega\times(0,T)$, and $\varepsilon_{\mathrm{obj}}=1$ in all experiments. The tracking setup uses the smooth target $y_d(x)=\tfrac12\sin(\pi x)$, which is not reachable because $y(x,0)=0\neq y_d(x)$. The recovery setup uses $y_d=G(u_d)$, the state that our reference solver computes for a random control $u_d$. This target is reachable, and with the small control cost $\lambda_J=10^{-3}$ the optimal state almost attains it, so the adjoint $p$ at the optimum is small. Under Assumption~\ref{assumption_2}\ref{assumption_2_ii}, $p=0$ if and only if $D_yJ=2\varepsilon_{\mathrm{obj}}(y-y_d)=0$. The control $u_d$ is a Gaussian random field (Table~\ref{tab:setup}). As candidate spaces we take $\mathcal{Y}=L^2(0,T;H^1(\Omega))\cap H^1(0,T;H^{-1}(\Omega))$ with $H^{-1}(\Omega):=H^1_0(\Omega)'$, $\mathcal{Z}_\Omega=L^2(0,T;H^{-1}(\Omega))$ and $\mathcal{Z}_0=L^2(\Omega)$. The boundary space $\mathcal{Z}_{\partial\Omega}$ for nonzero Dirichlet residuals is an anisotropic trace space with fractional regularity in time, which we do not specify. We do not verify Assumption~\ref{assumption_2} for these spaces.

\paragraph{Semilinear elliptic equation (2-D elliptic PDE)}
For the third differential equation, we study the semilinear elliptic equation
\begin{equation}
-\nu\Delta y + y^3 = u(x),\quad x\in\Omega=(0,1)^2,
\end{equation}
with homogeneous Dirichlet boundary conditions imposed through $F$ as in~\eqref{eq:F_components}. The equation is stationary, so $F$ has no initial condition component. We use the tracking cost $J^{\mathrm{std}}$ of~\eqref{eq:tracking_cost} with norms over $\Omega$. The tracking setup uses the target $y_d=1.5\sin(\pi x_1)\sin(\pi x_2)$. The target is reachable by the smooth control $u=-\nu\Delta y_d+y_d^3$. Because of the control cost with $\lambda_J=0.1$, exact tracking is nevertheless not optimal, and the optimal state misses the target by $23\,\%$ in $L^2$. Hence $D_yJ\neq0$ at the optimum and, since $D_yF^*$ is an isomorphism, the adjoint does not vanish. As for Allen--Cahn, the recovery setup uses $y_d=G(u_d)$ for a Gaussian random field $u_d$ and $\lambda_J=10^{-3}$. We take $\mathcal{Y}=H^1(\Omega)$, $\mathcal{Z}_\Omega=H^{-1}(\Omega):=H^1_0(\Omega)'$ and $\mathcal{Z}_{\partial\Omega}=H^{1/2}(\partial\Omega)$.

\paragraph{Navier--Stokes equations (2-D PDE system)} 
For the fourth differential equation, we study the stationary incompressible Navier--Stokes equations
\begin{equation}
\begin{split}
-\nu\Delta y+(y\cdot\nabla)y+\nabla q&=u(x),\\
\nabla\cdot y&=0,\quad x\in\Omega=(0,1)^2,
\end{split}
\end{equation}
for the velocity $y=(y_1,y_2)$ and the pressure $q$, with the no-slip condition $y=0$ on $\partial\Omega$ imposed through $F$. The control $u=(u_1,u_2)$ is a distributed force, as in~\cite{soane2019multigrid}. The state is the pair $(y,q)$, and the tracking cost $J^{\mathrm{std}}$ of~\eqref{eq:tracking_cost} acts on the velocity only. With $\nu=0.02$, the Reynolds number $\max|y|/\nu$ stays below $65$ on the training data and at the optima. This moderate value does not by itself establish uniqueness or the invertibility assumed below. The tracking setup uses one vortex, $y_d=\nabla^\perp\psi_d$ with $\nabla^\perp:=(\partial_{x_2},-\partial_{x_1})$ and $\psi_d=\pi^{-1}\sin^2(\pi x_1)\sin^2(\pi x_2)$. This target is divergence-free and zero on $\partial\Omega$, with $\max|y_d|=1$, and it is reachable by the smooth control $u=-\nu\Delta y_d+(y_d\cdot\nabla)y_d$ with $q=0$. Because of the control cost, the optimal velocity misses it by $11\,\%$ in $L^2$, so $D_yJ\neq0$ at the optimum and the adjoint does not vanish. The recovery setup uses $y_d=G(u_d)$ and $\lambda_J=10^{-3}$, with $u_d=\nabla^\perp\phi$ for a Gaussian random field $\phi$, scaled to $\max|u_d|=2$. We take $u_d$ divergence-free, because a gradient field in the control changes only the pressure. We take $\mathcal{Y}=H^1(\Omega)^2\times L^2_0(\Omega)$, where the zero mean fixes the pressure constant, $\mathcal{Z}_\Omega=H^{-1}(\Omega)^2\times L^2(\Omega)$ and $\mathcal{Z}_{\partial\Omega}=H^{1/2}(\partial\Omega)^2$, and restrict the residual space to the compatible elements
\begin{equation}\notag
\mathcal{Z}=\Bigl\{(f,s,g)\in\mathcal{Z}_\Omega\times\mathcal{Z}_{\partial\Omega}:\ \int_\Omega s\,dx=\int_{\partial\Omega}g\cdot n\,ds\Bigr\},
\end{equation}
where $s$ is the continuity and $g$ the boundary component of the residual. By the divergence theorem, $F$ maps $\mathcal{Y}\times\mathcal{U}$ into $\mathcal{Z}$, and the residual of any prediction lies in $\mathcal{Z}$. Assumption~\ref{assumption_2}\ref{assumption_2_ii} then amounts to well-posedness of the linearized (Oseen-type) problem at $\tilde y$, which we assume but do not verify.

\paragraph{Reference solvers and gradients} 

 The reference discrete gradient $D_u^{\mathrm{true}}J$ is obtained from the discrete adjoint of the reference solver by solving the adjoint equation~\eqref{eq:adjoint_abstract} at the reference state and evaluating~\eqref{eq:true_reduced_gradient}. We derive these adjoints by hand, so $D_u^{\mathrm{true}}J$ is the exact gradient of the discrete reduced cost. The reference solvers are a fourth-order Runge--Kutta (RK4) scheme for the Duffing problems, an implicit--explicit (IMEX) scheme for Allen--Cahn, a five-point finite-difference scheme for the elliptic problem, and a staggered marker-and-cell (MAC) scheme for Navier--Stokes. Appendix~\ref{app:solvers} gives the details.

\begin{table*}[t!]
  \centering
  \caption{End-to-end relative control error $\|u_\theta - u_{\mathrm{ref}}\|_{L^2}/\|u_{\mathrm{ref}}\|_{L^2}$ in percent
    for both gradient methods, without penalty ($\mu=0$) and at the best
    $\mu$ of the sweep. The reference $u_{\mathrm{ref}}$ is the discrete optimum of the original problem, computed with the reference solver. The best setting is selected by the error to $u_{\mathrm{ref}}$, which is not available in practice. The ratio is the backpropagation best divided by the adjoint-corrected best. Bold marks the smaller of the two best errors. Each entry comes from one trained model and one optimization run from $u_0=0$. A dagger ($\dagger$) marks a best $\mu$ that is the smallest positive value ($10^{-4}$) or the largest value ($10^{2}$) of the grid. At $\mu=10^{2}$, a larger penalty may give a smaller error. The cost gap is the relative excess of the true cost $J(G(u_\theta),u_\theta)$ over $J(G(u_{\mathrm{ref}}),u_{\mathrm{ref}})$ in percent, evaluated with the reference solver. On the recovery problems, $J(G(u_{\mathrm{ref}}),u_{\mathrm{ref}})$ is of the order $10^{-3}$. The norms $\|u_{\mathrm{ref}}\|_{L^2}$ are $1.43$ and $1.17$ (Duffing), $0.37$ and $0.95$ (Allen--Cahn), $0.64$ and $0.95$ (elliptic), and $0.58$ and $0.79$ (Navier--Stokes), in the order of the rows.}
  \label{tab:combined}
  \resizebox{\textwidth}{!}{\begingroup\scriptsize\setlength{\tabcolsep}{4pt}
\begin{tabular}{llccccccc}
\toprule
 & & \multicolumn{2}{c}{backprop [\%]} & \multicolumn{2}{c}{adjoint-corrected [\%]} & & \multicolumn{2}{c}{cost gap at best $\mu$ [\%]} \\
\cmidrule(lr){3-4}\cmidrule(lr){5-6}\cmidrule(lr){8-9}
Problem & Arch. & $\mu{=}0$ & best $\mu$ & $\mu{=}0$ & best $\mu$ & ratio & backprop & adjoint-corrected\\
\midrule
Duffing (terminal) & DeepONet & $99.7$ & $3.75$ {\scriptsize ($\mu{=}10$)} & $0.110$ & {\boldmath$0.109$} {\scriptsize ($\mu{=}10^{-3}$)} & $34.6\times$ & $0.079$ & $<\!0.001$ \\
Duffing (terminal) & FNO & $6.70$ & $1.82$ {\scriptsize ($\mu{=}100{}^{\dagger}$)} & $0.052$ & {\boldmath$0.052$} {\scriptsize ($\mu{=}10^{-4}{}^{\dagger}$)} & $34.7\times$ & $0.018$ & $<\!0.001$ \\
\midrule
Duffing (running) & DeepONet & $174$ & $5.64$ {\scriptsize ($\mu{=}10$)} & $0.202$ & {\boldmath$0.165$} {\scriptsize ($\mu{=}10^{-3}$)} & $34.2\times$ & $0.026$ & $<\!0.001$ \\
Duffing (running) & FNO & $5.83$ & $3.57$ {\scriptsize ($\mu{=}10$)} & $0.106$ & {\boldmath$0.106$} {\scriptsize ($\mu{=}0$)} & $33.6\times$ & $0.011$ & $<\!0.001$ \\
\midrule
Allen--Cahn (tracking) & DeepONet & $119$ & $7.82$ {\scriptsize ($\mu{=}10$)} & $1.69$ & {\boldmath$1.68$} {\scriptsize ($\mu{=}0.01$)} & $4.6\times$ & $0.396$ & $0.084$ \\
Allen--Cahn (tracking) & FNO & $16.8$ & $14.6$ {\scriptsize ($\mu{=}0.1$)} & $2.52$ & {\boldmath$2.40$} {\scriptsize ($\mu{=}0.01$)} & $6.1\times$ & $1.06$ & $0.091$ \\
\midrule
Allen--Cahn (recovery) & DeepONet & $95.0$ & $8.83$ {\scriptsize ($\mu{=}0.1$)} & $4.69$ & {\boldmath$3.21$} {\scriptsize ($\mu{=}10^{-3}$)} & $2.7\times$ & $11.5$ & $2.62$ \\
Allen--Cahn (recovery) & FNO & $16.1$ & {\boldmath$15.6$} {\scriptsize ($\mu{=}10^{-3}$)} & $44.1$ & $36.9$ {\scriptsize ($\mu{=}0.01$)} & $0.4\times$ & $53.4$ & $184$ \\
\midrule
Semilinear elliptic (tracking) & DeepONet & $96.5$ & $3.14$ {\scriptsize ($\mu{=}10$)} & $0.696$ & {\boldmath$0.338$} {\scriptsize ($\mu{=}0.01$)} & $9.3\times$ & $0.068$ & $<\!0.001$ \\
Semilinear elliptic (tracking) & FNO & $3.47$ & $3.22$ {\scriptsize ($\mu{=}1$)} & $0.283$ & {\boldmath$0.283$} {\scriptsize ($\mu{=}10^{-3}$)} & $11.4\times$ & $0.066$ & $0.002$ \\
\midrule
Semilinear elliptic (recovery) & DeepONet & $99.8$ & $10.3$ {\scriptsize ($\mu{=}0.1$)} & $7.54$ & {\boldmath$3.78$} {\scriptsize ($\mu{=}10^{-3}$)} & $2.7\times$ & $2.37$ & $0.530$ \\
Semilinear elliptic (recovery) & FNO & $8.16$ & $7.90$ {\scriptsize ($\mu{=}10^{-3}$)} & $1.91$ & {\boldmath$1.85$} {\scriptsize ($\mu{=}10^{-4}{}^{\dagger}$)} & $4.3\times$ & $0.801$ & $0.636$ \\
\midrule
Navier--Stokes (tracking) & DeepONet & $101$ & $11.0$ {\scriptsize ($\mu{=}1$)} & $1.06$ & {\boldmath$0.869$} {\scriptsize ($\mu{=}0.01$)} & $12.6\times$ & $6.80$ & $0.036$ \\
Navier--Stokes (tracking) & FNO & $6.78$ & $6.54$ {\scriptsize ($\mu{=}1$)} & $1.17$ & {\boldmath$1.16$} {\scriptsize ($\mu{=}0.01$)} & $5.6\times$ & $0.407$ & $0.092$ \\
\midrule
Navier--Stokes (recovery) & DeepONet & $97.3$ & $19.4$ {\scriptsize ($\mu{=}0.01$)} & $29.0$ & {\boldmath$9.46$} {\scriptsize ($\mu{=}10^{-3}$)} & $2.1\times$ & $108$ & $62.0$ \\
Navier--Stokes (recovery) & FNO & $16.0$ & $15.6$ {\scriptsize ($\mu{=}10^{-3}$)} & $9.79$ & {\boldmath$9.75$} {\scriptsize ($\mu{=}10^{-4}{}^{\dagger}$)} & $1.6\times$ & $152$ & $172$ \\
\bottomrule
\end{tabular}
\endgroup
}
\end{table*}

\paragraph{Neural operators} We train a physics-informed DeepONet (modified-MLP with skip connections
branch/trunk with latent dimension $K$, see~\cite{wang2022improved}) and the physics-informed FNO (1-D spectral in time for Duffing and 2-D spectral for Allen--Cahn, with
cosine-tapered extension, and 2-D spectral in space for the elliptic and Navier--Stokes problems, with zero extension to a $128\times128$ grid) with the physics-informed loss~\eqref{eq:total_loss}--\eqref{eq:loss_phys} without data terms. The branch and trunk networks of the DeepONet use the hyperbolic tangent activation and the FNO uses GELU, which are both $C^\infty$ (as Assumption~\ref{assumption_1}\ref{assumption_1_ii} and the problems require). For the elliptic and Navier--Stokes problems, the output of the FNO is band-limited, that is, projected after the last layer onto the $16$ Fourier modes per axis that the spectral layers retain. This projection is linear and part of the model. Each training control is a periodic Gaussian random field (GRF) or a polynomial, with equal probability. The GRF has zero mean and the power spectrum $\exp(-\ell^2|k|^2)$ over the integer wavenumbers $k$, with the length scale $\ell$ uniform in $[0.1,1]$ for Duffing and in $[0.1,3]$ for the other problems. The polynomial has a degree uniform in $\{0,\dots,6\}$ in each coordinate and random coefficients. Each control is scaled to $\max|u|=1$ and then multiplied by an amplitude uniform in $[0,3]$. For Navier--Stokes, the two components are drawn independently and the pair is scaled by its largest Euclidean norm over the grid, so the training controls are not divergence-free. Every training step draws a new batch of controls. The DeepONet loss also draws new random collocation points in every step. These are $200$ times for Duffing and $1000$ interior points for the PDEs, together with $200$ boundary and $200$ initial points for Allen--Cahn and $400$ boundary points for the elliptic and Navier--Stokes problems. The FNO loss uses the grid points. We used $300\ 000$ training steps, a batch size of $50$ or $100$, and a learning rate with cosine decay from $10^{-4}$. Table~\ref{tab:setup} also lists the network and training parameters. For Navier--Stokes, both networks predict the velocity and the pressure, $(y_1,y_2,q)$, with $K$ DeepONet basis functions per output, and $\mathcal{R}_{\theta,\mathrm{dyn}}$ contains the momentum and continuity residuals with equal weight. We trained one model per equation and architecture, with a fixed random seed, on single workstation GPUs.

\paragraph{Residuals and norms}
The experiments use two discrete residuals of the same prediction $y_\theta$. The first is the collocation residual $\mathcal{R}_\theta$, which is the residual of the training loss. Its dynamics component is obtained by automatic differentiation (DeepONet) or spectral differentiation (FNO) at the interior grid points, since at $t=0$ and on the spatial boundary the initial and boundary conditions take the place of the differential equation. Its boundary and initial components are evaluated at the grid points where they apply. The second is the scheme residual $\mathcal{R}_\theta^h$ of~\eqref{eq:res_solver}, where $F^h$ is the reference scheme of Appendix~\ref{app:solvers}. It measures how well the prediction satisfies the equations of the reference solver.

We use each residual where it belongs. The training loss and the penalty in $\mathcal{P}_\mu$ use $\mathcal{R}_\theta$, because it is the residual that the network evaluates and differentiates. Figure~\ref{fig:lemma1} also uses $\mathcal{R}_\theta$. The reference discrete gradient $D_u^{\mathrm{true}}J$ and the adjoint $p_\theta$ come from the reference scheme. The results that involve them, Lemmas~\ref{lemma:identity}--\ref{lemma:gradient_error} and Corollaries~\ref{cor:ac-grad}--\ref{cor:inexact}, therefore hold with $F=F^h$, and their checks in Figure~\ref{fig:lemma2} and Table~\ref{tab:stationarity} use $\mathcal{R}_\theta^h$.

All residual and state norms are discrete $L^2$ norms with trapezoidal weights, and the components of $\mathcal{R}_\theta$ are combined in the product norm (Appendix~\ref{app:solvers}). Gradients are represented in $\mathcal{U}_h$. Automatic differentiation returns the Euclidean gradient $g$ with respect to the grid values, and we report the discrete $L^2$ norm of $g/\Delta$, where $\Delta$ is the cell volume ($\Delta t$, $\Delta t\,\Delta x$ or $h^2$). The adjoint vectors are treated in the same way.

\begin{remark}\label{rem:mixed}
The penalty uses $\mathcal{R}_\theta$, while $D_u^{\mathrm{true}}J$ and $p_\theta$ are defined through $F^h$. The bounds of Corollary~\ref{cor:inexact} with $F=F^h$ therefore contain both residuals. At any computed $u$ they read
\begin{align*}
\|D_u^{\mathrm{true}}J(u)\|_{\mathcal{U}^*}&\le C\|\mathcal{R}_\theta^h(u)\|_{\mathcal{Z}_h}+\|(D_u\mathcal{R}_\theta^h)^*p_\theta\|_{\mathcal{U}^*}\\
&\quad+2\mu\|(D_u\mathcal{R}_\theta)^*\mathcal{R}_\theta\|_{\mathcal{U}^*}+\varepsilon_{\mathrm{BP}}(u),\\
\|D_u^{\mathrm{true}}J(u)\|_{\mathcal{U}^*}&\le C\|\mathcal{R}_\theta^h(u)\|_{\mathcal{Z}_h}+2\mu\|(D_u\mathcal{R}_\theta)^*\mathcal{R}_\theta\|_{\mathcal{U}^*}\\
&\quad+\varepsilon_{\mathrm{AC}}(u),
\end{align*}
with the defects evaluated for the implemented update fields. By Lemma~\ref{lemma:identity} the sensitivity term equals $\|D_u^{\mathrm{NO}}J(u)-D_u^\theta J(u)\|_{\mathcal{U}^*}$, which is how we compute it. These are the estimates reported in Table~\ref{tab:stationarity}. In the same mixed form, Lemma~\ref{lemma:identity} and the definition of $D_uJ_\mu$ give $(D_u\mathcal{R}_\theta^h)^*p_\theta-2\mu(D_u\mathcal{R}_\theta)^*\mathcal{R}_\theta=D_u^\theta J(u)-D_uJ_\mu(u)$, and the bound of Corollary~\ref{cor:pmu_sharp} becomes
\begin{equation}\notag
\begin{split}
&\|D_u^{\mathrm{true}}J(u)\|_{\mathcal{U}^*}\le C\|\mathcal{R}_\theta^h(u)\|_{\mathcal{Z}_h}+\varepsilon_{\mathrm{BP}}(u)\\
&\qquad+\|(D_u\mathcal{R}_\theta^h)^*p_\theta-2\mu(D_u\mathcal{R}_\theta)^*\mathcal{R}_\theta\|_{\mathcal{U}^*}.
\end{split}
\end{equation}
\end{remark}

The experiments illustrate how the errors relate to these computable discrete residuals. They do not verify the assumptions of Section~\ref{sec:theoretical_analysis}. The spaces listed above indicate the natural setting of each problem, and we do not verify Assumptions~\ref{assumption_2}--\ref{assumption_3} for them. The discrete $L^2$ norms are also not discretizations of the norms of $\mathcal{Y}$ and $\mathcal{Z}$. For instance, the discrete $L^2$ norm of the boundary residual does not bound its $H^{1/2}(\partial\Omega)$ norm. The constants that we measure may therefore depend on the grid, and the experiments do not prove uniform stability, membership in the neighborhoods $\mathcal{N}_u$, or mesh-independent constants for the nonlinear PDEs.

\paragraph{Implementation}
We used the JAX library~\cite{jax2018github} together with the Optax optimizer~\cite{deepmind2020optax}. All optimization runs used workstations with an Intel Core i5-12600K CPU, 32\,GB of memory and one NVIDIA GeForce RTX 3080 (10\,GB) GPU, with JAX~0.9.2 in float32 at the highest matrix-multiplication precision. The Navier--Stokes solver runs on the CPU in float64.

\subsection{Baseline Performance}

We compare the two methods, direct backpropagation and the adjoint-corrected gradient method, for both architectures, DeepONet and FNO. To find the best performance of each combination, we sweep the penalty parameter over a fixed grid with a factor of $10$ between values, $\mu \in \{10^{-4},\dots,10^{2}\}$, and also use $\mu=0$. We add no other regularization, so that the underlying cost $J$ is the same for all methods, with the control cost $\lambda_J\|u\|^2$ of each problem ($R\,u^2$ in the running cost for the Duffing oscillator) fixed at the value in Table~\ref{tab:setup}. For evaluation, we calculate the $L^2$ error to the reference discrete optimum $u_{\mathrm{ref}}$, which we computed with the reference solver and its exact gradient.

The best-performing penalty parameters, selected by the $L^2$ error to $u_{\mathrm{ref}}$, are summarized in Table~\ref{tab:combined}. The ratio column shows the ratio of the two methods, which is the error of backpropagation divided by the error of the adjoint-corrected gradient method. The adjoint-corrected gradient method outperforms backpropagation by a ratio of $33.6$ to $34.7$ on the two Duffing problems, and by a factor of $4.6$ to $6.1$ on the Allen--Cahn tracking problem, $9.3$ to $11.4$ for the semilinear elliptic tracking problem, and $5.6$ to $12.6$ for the Navier--Stokes tracking problem. Without tuning, the adjoint-corrected error at $\mu=0$ is still $4.5$ to $35$ times smaller than the backpropagation error at its best $\mu$ on these five problems. On the two Duffing problems and the three tracking problems, the true cost of the computed control is at most $0.1\,\%$ above the reference cost for the adjoint-corrected method, and $0.01$ to $6.8\,\%$ above it for backpropagation, both at their best $\mu$ (cost gap in Table~\ref{tab:combined}). On the recovery problems, where the reference cost is below $10^{-3}$, the gap is $0.5$ to $184\,\%$ for the adjoint-corrected method and $0.8$ to $152\,\%$ for backpropagation.

For the tracking problems, the adjoint $p$ does not vanish at the optimum. For the recovery problems it is small, because the target is reachable and the control cost is small ($\lambda_J=10^{-3}$), so by Corollary~\ref{cor:vanishing_adjoint} the sensitivity term $\|(D_u\mathcal{R}_\theta)^*p_\theta\|_{\mathcal{U}^*}$ is small as well. In this setting, 
the ratio is smaller than for the corresponding tracking problems. However, the adjoint-corrected gradient still performs better than backpropagation, except for the FNO on the Allen--Cahn recovery problem, where the ratio is $0.4$. The penalty parameter does not explain this ratio, because backpropagation is also better at $\mu=0$ ($16.1\,\%$ against $44.1\,\%$).

For the Duffing and Allen--Cahn problems, we also tested an additional regularizer $\lambda|u|_{H^m}^2$ of the control with $m\in\{0,1,2\}$, which is Definition~\ref{def:regularized_gradients} with $2\lambda$ in place of $\lambda$, with the seminorm evaluated by finite differences on the grid. We swept at the best $\mu$ of each method with $\lambda$ from $10^{-4}$ to $10^{-1}$ for $m=0$, from $10^{-5}$ to $10^{-2}$ for $m=1$, and from $10^{-7}$ to $10^{-4}$ for $m=2$. It mainly helps backpropagation. On the Allen--Cahn tracking problem, it lowers the backpropagation error by a factor of up to $3.9$, which reduces the advantage of the adjoint-corrected method to a factor of $1.6$ to $2.8$. On the recovery problem, it lowers the error of both methods by a factor of $1.5$ to $2.3$. On the Duffing problems, it changes the errors by at most a factor of $1.4$, except in one case where the added regularization happens to cancel most of the model error. Because this regularization changes the optimal control, we do not use it in Table~\ref{tab:combined}.

\begin{figure}[t]
  \centering
  \includegraphics[width=\columnwidth]{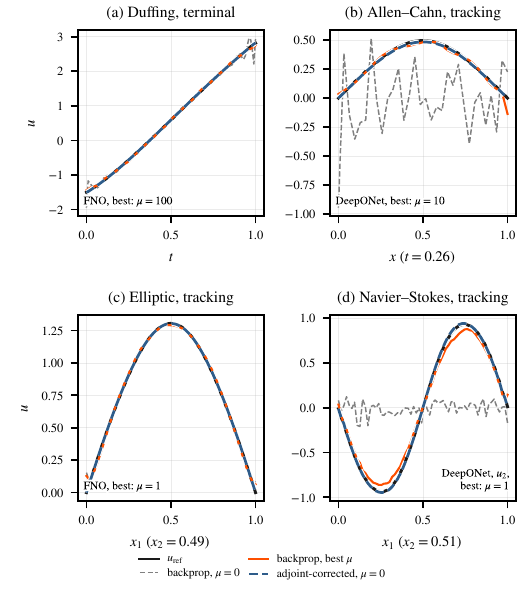}
    \caption{Example controls for the four equations. The curves show $u_{\mathrm{ref}}$, backpropagation without penalty ($\mu=0$) and at its best $\mu$, and the adjoint-corrected result at $\mu=0$. The 2-D controls are shown along the line $x_2=\mathrm{const}$ where $u_{\mathrm{ref}}$ is largest. The Allen--Cahn control is shown at $t=0.26$, and the Navier--Stokes panel shows the component $u_2$.}
  \label{fig:qualitative_results}
\end{figure}

A qualitative snapshot of the obtained results is shown in Figure~\ref{fig:qualitative_results} for the Duffing problem with the terminal cost and the three tracking problems. With a tuned penalty, backpropagation gives a good approximation of the reference optimum $u_{\mathrm{ref}}$. Without the penalty, it oscillates strongly in the two DeepONet panels (Allen--Cahn and Navier--Stokes), while the adjoint-corrected method is smooth and follows $u_{\mathrm{ref}}$ in all four panels without any tuning. Appendix~\ref{app:solutions} shows the controls and states of all eight problems.

\begin{figure*}[t]
  \centering
  \includegraphics[width=\textwidth]{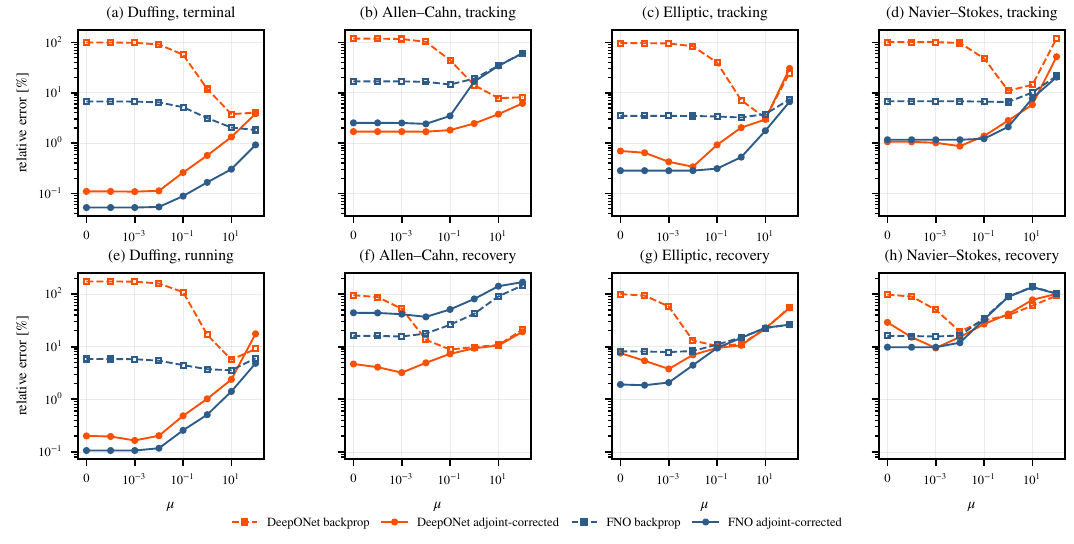}
  \caption{Sweeps of the penalty $\mu$ for both architectures and methods, for the four differential equations (columns) and the two costs (rows). The y-axes show the relative control error $\|u_\theta-u_{\mathrm{ref}}\|_{L^2}/\|u_{\mathrm{ref}}\|_{L^2}$ in percent.}
  \label{fig:mu_sweeps}
\end{figure*}

The sensitivity of the methods to the penalty parameter $\mu$ is shown in Figure~\ref{fig:mu_sweeps} for both methods and all eight problems. From the figure, it is evident that for the backpropagation method, the penalty parameter should be sufficiently large for the method to perform well. The high error for low penalty values is driven by the cheating direction (see Definition~\ref{definition_cheating_direction} and Proposition~\ref{prop:cheating_direction}). At $\mu=0$ the backpropagation method ends at controls where the neural operator is inaccurate. A sufficiently large penalty blocks the cheating directions that occur in these runs, in line with Corollary~\ref{cor:suppression}. The effect is large for the DeepONet, with a factor of $5$ to $31$, and small for the FNO on the six PDE problems, where the penalty lowers the error by $2$ to $13\,\%$. The penalty acts on the residual and not on the sensitivity term of Lemma~\ref{lemma:gradient_error}. This is consistent with the gap to the adjoint-corrected error that remains at the best $\mu$ for both architectures (Table~\ref{tab:combined}), and which the correction removes. 
For even larger $\mu$, the error of backpropagation grows again in 15 of the 16 curves, so most curves have their minimum at an intermediate $\mu$. The error of the adjoint-corrected method is flat or decreases for small $\mu$ and grows for large $\mu$, consistent with the term $2\mu\|D_u\mathcal{R}_\theta\|\|\mathcal{R}_\theta\|$ in Corollary~\ref{cor:ac-stat}. The increase is mainly because the computed control moves away from $u_{\mathrm{ref}}$.

Table~\ref{tab:combined} and Figure~\ref{fig:mu_sweeps} show that a well-trained physics-informed neural operator with the adjoint-corrected gradient method benefits little from the residual penalty for the five problems with a non-vanishing adjoint, and shows its lowest $L^2$ error at $\mu=0$ or at a small $\mu\le10^{-2}$. The exception is the DeepONet on the elliptic tracking problem, where the penalty halves the error ($0.696\,\%$ to $0.338\,\%$). However, using the residual penalty and $\mu>0$ acts as a safety net, as it prevents the optimizer from exploiting model errors. 

\begin{figure}[t]
  \centering
  \includegraphics[width=\columnwidth]{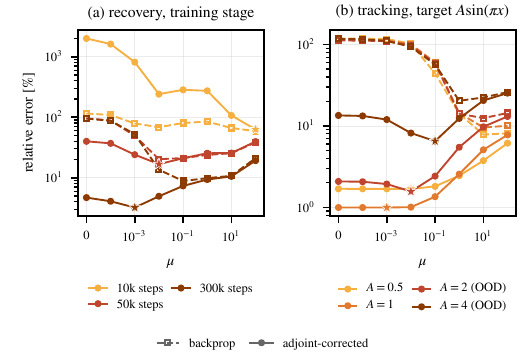}
  \caption{Effects of the penalty for the adjoint-corrected and backpropagation methods with the DeepONet, for (left) the Allen--Cahn recovery problem after $10\,000$, $50\,000$ and $300\,000$ training steps and (right) the Allen--Cahn tracking problem with target $A\sin(\pi x)$. For $A=2$ and $A=4$ the optimal control lies outside the training range (OOD). The y-axes show the relative control error as in Figure~\ref{fig:mu_sweeps}, where each target has its own $u_{\mathrm{ref}}$. Stars mark the minimum of each adjoint-corrected curve.}
  \label{fig:mu_OOD_sweeps}
\end{figure}

\subsection{Incomplete Training and Out-of-Distribution Targets}\label{sec:exp_penalty}
We demonstrate the benefit of the residual penalty for the adjoint-corrected method in two cases. First, we show the benefit for poorly trained neural operators by studying the effects of the penalty parameter $\mu$ by sweeping $\mu$ with the same grid as earlier for models with incomplete training, i.e., where the model is at different training stages. Second, we show how the model can reach better accuracy for control solutions that are not inside its training distribution by increasing the amplitude of the target state, so that the optimal control exceeds the maximum amplitude of the controls of the training distribution. For example, the models were trained on controls with a maximum amplitude of $3$, while the optimal controls for the targets $2\sin(\pi x)$ and $4\sin(\pi x)$ reach $5.5$ and $9.0$. 

In Figure~\ref{fig:mu_OOD_sweeps} the incomplete-training sweep (left panel) and the out-of-distribution (OOD) sweep (right panel) are shown. The incomplete-training sweep shows that for poorly trained or unconverged models, both methods benefit from the residual penalty, as the curves have a clear minimum at $\mu\neq0$. After $10\,000$ training steps, the adjoint-corrected method without penalty even diverges to a relative error of about $2000\,\%$, while the penalty brings it down to $63\,\%$. With these two incompletely trained models, the best errors of backpropagation and of the adjoint-corrected method are about equal ($59\,\%$ and $63\,\%$ after $10\,000$ steps, $20\,\%$ and $17\,\%$ after $50\,000$ steps). The correction gives no advantage while the residual is large, which is consistent with the residual terms of Corollary~\ref{cor:ac-stat}. Similarly, for the out-of-distribution targets ($A=2$ and $A=4$) the adjoint-corrected method is best at $\mu=10^{-2}$ and $\mu=10^{-1}$, while for $A\le1$ the penalty makes no difference. Backpropagation needs a large penalty for all targets. 

\begin{figure*}[t]
  \centering
  \includegraphics[width=\textwidth]{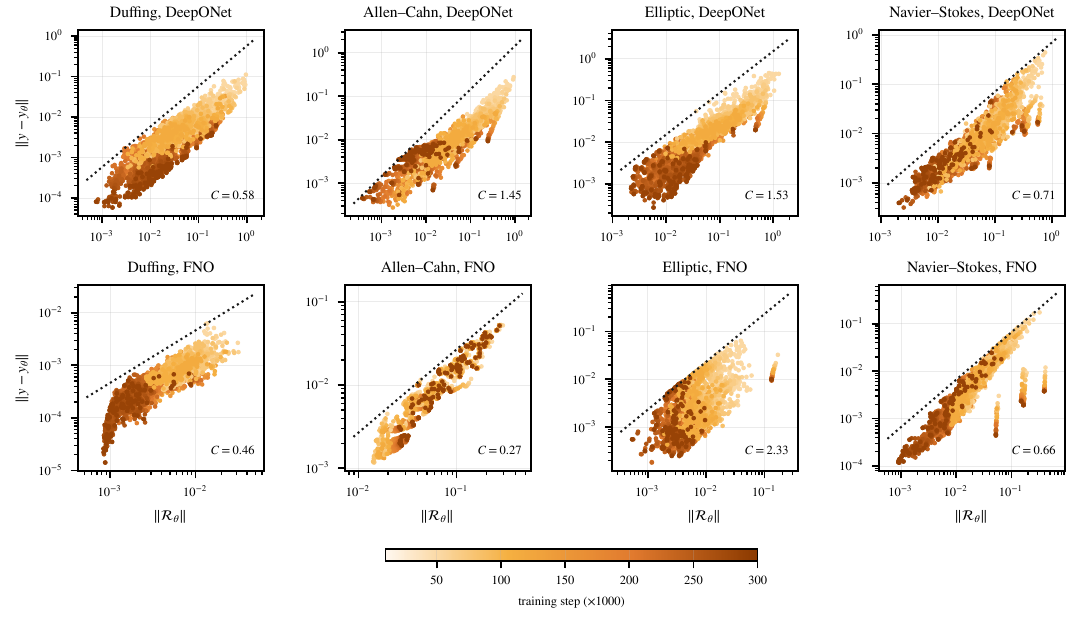}
    \caption{State error
        $\|y-y_\theta\|_{L^2}$ against the collocation residual
        $\|\mathcal{R}_\theta\|_{L^2}$ (Lemma~\ref{lemma:residual}) on random controls at all training
        checkpoints, for the four differential equations (columns) and the two
        architectures (rows). The color shows the training step. The dotted line is $C\|\mathcal{R}_\theta\|$ with $C$ the largest observed ratio in each panel, between $0.27$ and $2.33$, an empirically required constant.}
  \label{fig:lemma1}
\end{figure*}

\subsection{Lemma~\ref{lemma:residual}: State Error and Residual}

For each (equation, architecture) pair, we evaluate $\|y-y_\theta\|$
and $\|\mathcal{R}_\theta\|$ on $N=100$ random controls from the training distribution, which were not used in training, at thirty
training checkpoints (every $10\,000$ steps). Figure~\ref{fig:lemma1} shows the resulting
log-log scatter. The largest observed ratio $\|y-y_\theta\|/\|\mathcal{R}_\theta\|$ is between $0.27$ and $2.33$ in the eight panels, and we use it as $C$ in the dotted line $C\|\mathcal{R}_\theta\|$. Here, $C$ is an empirically required constant. It is not a bound for $C_{\mathrm{stab}}^h$, because Lemma~\ref{lemma:residual} with $F=F^h$ concerns the scheme residual $\mathcal{R}_\theta^h$ and the figure uses the collocation residual $\mathcal{R}_\theta$. The ratio stays of order one at all checkpoints.

\begin{figure*}[t]
  \centering
  \includegraphics[width=\textwidth]{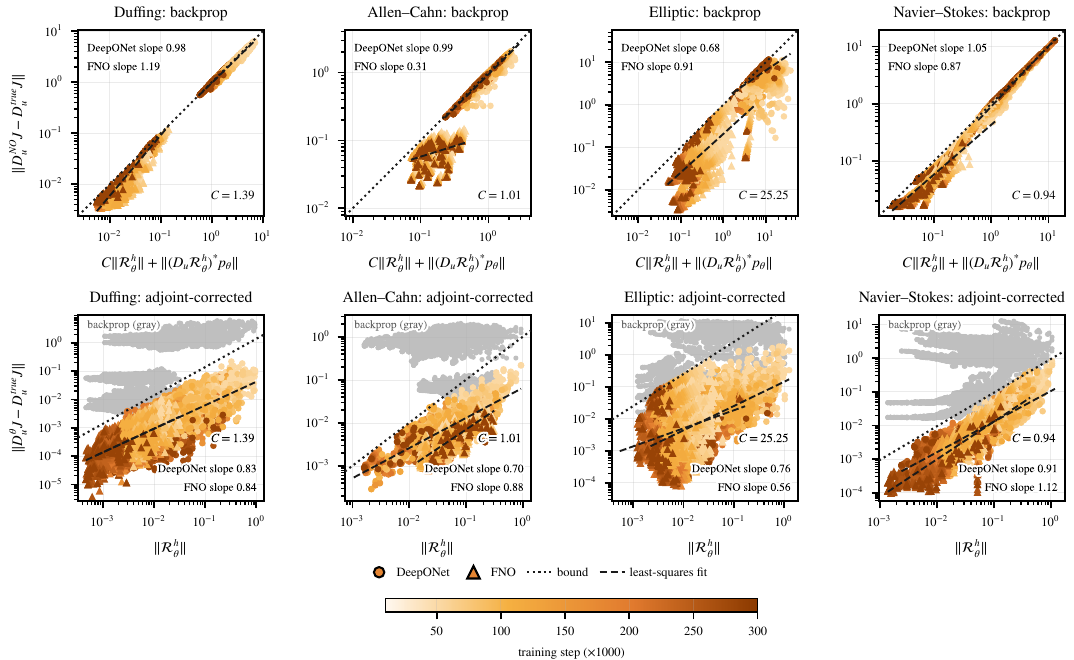}
    \caption{Gradient errors on random controls at all training checkpoints, against the scheme residual $\mathcal{R}_\theta^h$ of~\eqref{eq:res_solver}. The top row shows the backpropagation error against the bound of Lemma~\ref{lemma:gradient_error}. The bottom row shows the adjoint-corrected error against the bound of Corollary~\ref{cor:ac-grad}, with the backpropagation error in gray. Each column combines both cost functions of the problem. The dotted lines are the bounds with $C$ the largest observed ratio in the bottom row ($1.39$, $1.01$, $25.3$ and $0.94$), so the top row holds by construction, and the dashed lines are least-squares fits.}
  \label{fig:lemma2}
\end{figure*}

\subsection{Lemma~\ref{lemma:gradient_error} and Corollary~\ref{cor:ac-grad}: Gradient Errors}

Similar to the state error and residual, we evaluate, for each (equation, architecture) pair, the gradient error of Lemma~\ref{lemma:gradient_error} and Corollary~\ref{cor:ac-grad}, i.e., $\|D_u^{\mathrm{NO}}J-D_u^{\mathrm{true}}J\|$ and $\|D_u^{\theta}J-D_u^{\mathrm{true}}J\|$ against their upper error bounds, $C\|\mathcal{R}_\theta^h\| + \|(D_u\mathcal{R}_\theta^h)^*p_\theta\|$ and $C\|\mathcal{R}_\theta^h\|$, with the scheme residual $\mathcal{R}_\theta^h$ of~\eqref{eq:res_solver} and the largest observed ratio as $C$. Again, we use $N=100$ random controls at thirty
training checkpoints. Figure~\ref{fig:lemma2} shows the resulting
log-log scatter with the fitted slopes. The top row shows the error of the backpropagation method, while the bottom row shows the error of the adjoint-corrected gradient method. By the choice of $C$, all points lie below the dotted lines, and the informative part is how the errors scale with the bound terms. In the top row the bound holds by construction, since $C$ is the largest ratio of the bottom row and Lemma~\ref{lemma:identity} gives the decomposition exactly. The sensitivity term is almost the whole backpropagation error. In the bottom row, the adjoint-corrected error decreases with the residual (slopes $0.70$ to $0.91$ for the DeepONet and $0.56$ to $1.12$ for the FNO). The gray points in the bottom row show the backpropagation error, which does not decrease with the residual.

We compute the sensitivity term $\|(D_u\mathcal{R}_\theta^h)^*p_\theta\|$ with the same discretization as the adjoint solver. With this choice, the identity of Lemma~\ref{lemma:identity} holds exactly (up to rounding errors below $2\cdot10^{-4}$), which we checked on all controls. If the sensitivity term is instead computed from the collocation residual $\mathcal{R}_\theta$, the two sides of the identity differ by $0.3$ to $18\,\%$ for the DeepONet and by more for the FNO. This difference is not an error of the identity. It shows the mismatch of the two discretizations, because $\mathcal{R}_\theta$ and the adjoint solver belong to different discrete operators.

The band limit of the FNO output (Section~\ref{sec:setups}) matters for the elliptic problem. Without it, the prediction carries grid-scale components near the boundary, which the spectral derivative of the training residual resolves and the five-point stencil of $F^h$ does not, and $\|\mathcal{R}_\theta^h\|$ stops decreasing early in training. With it, the adjoint-corrected error of the elliptic FNO decreases with the scheme residual (slope $0.56$ in Figure~\ref{fig:lemma2}). Two limitations remain for the elliptic problem, with both architectures. The constant $C=25.3$ is an order of magnitude above the other panels, and among the controls of one checkpoint, a larger $\|\mathcal{R}_\theta^h\|$ does not come with a larger adjoint-corrected error, in contrast to the other problems. The boundary part of the residual does not explain this. It is about $15\,\%$ of the interior part, and the controls with a larger boundary part do not have larger errors. The gradient error grows with the state error instead. Lemma~\ref{lemma:residual} bounds the state error by the residual only from above, and over the controls the state error is between $0.04$ and $2.3$ times $\|\mathcal{R}_\theta^h\|$. For the control that gives $C=25.3$, the state error is $2.3$ times $\|\mathcal{R}_\theta^h\|$, and the gradient error is $10.9$ times the state error.

\begin{figure}[t]
  \centering
  \includegraphics[width=\columnwidth]{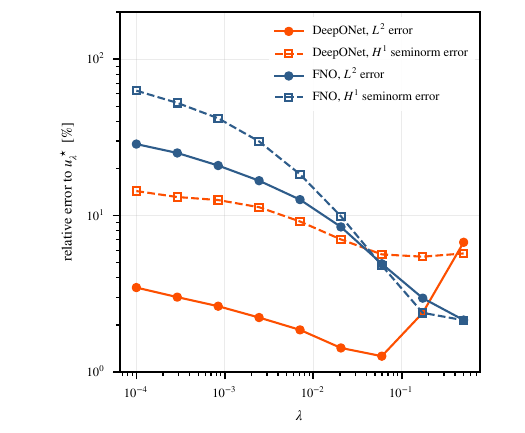}
    \caption{Relative error in percent to the regularized optimum $u^\star_\lambda$ for the Allen--Cahn recovery problem with the $H^1$ regularizer $\lambda|u|_{H^1}^2$ and the backpropagation method at $\mu=1$. Solid lines show the $L^2$ error divided by $\|u^\star_\lambda\|_{L^2}$ and dashed lines the $H^1$ seminorm error divided by $|u^\star_\lambda|_{H^1}$. Only the dashed curves correspond to Proposition~\ref{prop:regularization_effect} with $m=1$. Assumption~\ref{assumption:prop1_local}\ref{assumption:prop1_local_i} does not hold for $m=1$ here and the problem is not convex, so the figure illustrates the trend, not the bound.}
  \label{fig:prop1}
\end{figure}

\subsection{Proposition~\ref{prop:regularization_effect}: Sobolev Regularization}

We demonstrate the effects of the regularization on the $L^2$ error between the reference discrete optimum $u^\star_\lambda$ of the regularized problem and our obtained control $u_\theta$ of the backpropagation method for the Allen--Cahn recovery problem. We obtained $u^\star_\lambda$ by using the IMEX forward solver together with the adjoint method. Here the cost has no other regularization ($\lambda_J=0$), so $\lambda$ is the only one.

Holding the penalty fixed at $\mu=1$, we sweep the strength $\lambda$ of the $H^1$ regularizer $\lambda|u|_{H^1}^2$ and measure the error to $u_\lambda^\star$ in the $L^2$ norm and in the $H^1$ seminorm (Figure~\ref{fig:prop1}). Proposition~\ref{prop:regularization_effect} with $m=1$ concerns the $H^1$ seminorm error, shown by the dashed curves. An $L^2$ bound would follow only through Assumption~\ref{assumption:prop1_local}\ref{assumption:prop1_local_i}, which does not hold here because no boundary or mean constraint is imposed on the control. In addition, the recovery problem need not be convex. The figure therefore illustrates the trend of the proposition, not its bound. Both errors decrease as the regularization increases, on average more slowly than $1/\lambda$, with fitted log-log slopes between $-0.26$ and $-0.81$. The optimum $u^\star_\lambda$ shrinks as well, and $|u^\star_\lambda|_{H^1}$ falls from $4.9$ to $0.17$ over the sweep. Figure~\ref{fig:prop1} therefore shows the errors relative to the norm of $u^\star_\lambda$. For the FNO, the relative error decreases over the whole sweep, from $63\,\%$ to $2\,\%$ in the $H^1$ seminorm. For the DeepONet, it decreases from $14\,\%$ to $6\,\%$ and then stays at this level.

For large $\lambda$, the relative $L^2$ error of the DeepONet increases again (from $1.3\,\%$ to $6.7\,\%$), while the two FNO curves keep decreasing. Proposition~\ref{prop:regularization_effect} does not predict a decrease that continues indefinitely, since only the factors $1/\lambda$ and $C_P/\lambda$ shrink with $\lambda$, while the stationarity, residual and sensitivity terms that they multiply are evaluated at the obtained control. Stronger regularization moves the control into a different region, where the surrogate is not necessarily more accurate, so these terms need not shrink and may grow. The decay is therefore visible only as long as the gain from these factors outweighs the change in the surrogate error, after which a curve settles at the level set by the surrogate itself.

\begin{table*}[t]
  \centering
    \caption{Stationarity bounds at the endpoints $u_\mu$ of the runs in Table~\ref{tab:combined}, for backpropagation at its best $\mu$ and for the adjoint-corrected method at $\mu=0$, with the scheme residual $\mathcal{R}_\theta^h$ of~\eqref{eq:res_solver}. $\varepsilon_{\mathrm{BP}}$ and $\varepsilon_{\mathrm{AC}}$ are the norms of the last update fields, and $C_{\min}=\max(0,\|D_u^{\mathrm{true}}J\|-\varepsilon_{\mathrm{AC}})/\|\mathcal{R}_\theta^h\|$ is the smallest constant for which the bound of Corollary~\ref{cor:inexact} holds at $\mu=0$. All runs used their full iteration budget. All norms are $L^2$ norms. Bold marks the smaller of the two reference discrete gradients.}
  \label{tab:stationarity}
  \begingroup\scriptsize\setlength{\tabcolsep}{1.2pt}
\begin{tabular}{llccccccccccc}
\toprule
 & & \multicolumn{6}{c}{backprop, best $\mu$ (Cor.~\ref{cor:inexact})} & \multicolumn{5}{c}{adjoint-corrected, $\mu=0$ (Cor.~\ref{cor:inexact})}\\
\cmidrule(lr){3-8}\cmidrule(lr){9-13}
Problem & Arch. & $\mu$ & $\|D_u^{\mathrm{true}}J\|$ & $\|\mathcal{R}_\theta^h\|$ & \begin{tabular}[b]{@{}c@{}}$\|(D_u\mathcal{R}_\theta^h)^{*}$\\$p_\theta\|$\end{tabular} & \begin{tabular}[b]{@{\hspace{0.6em}}c@{}}$2\mu\|(D_u\mathcal{R}_\theta)^{*}$\\$\mathcal{R}_\theta\|$\end{tabular} & $\varepsilon_{\mathrm{BP}}$ & $\|D_u^{\mathrm{true}}J\|$ & $\|\mathcal{R}_\theta^h\|$ & $\|p_\theta\|$ & $\varepsilon_{\mathrm{AC}}$ & $C_{\min}$\\
\midrule
Duffing (terminal) & DeepONet & $10$ & $1.2\!\times\!10^{-2}$ & $1.9\!\times\!10^{-2}$ & $5.7\!\times\!10^{-1}$ & $5.6\!\times\!10^{-1}$ & $3.6\!\times\!10^{-5}$ & {\boldmath$1.5\!\times\!10^{-3}$} & $9.2\!\times\!10^{-3}$ & $8.8\!\times\!10^{-1}$ & $3.7\!\times\!10^{-7}$ & $0.16$ \\
Duffing (terminal) & FNO & $100$ & $5.5\!\times\!10^{-3}$ & $4.6\!\times\!10^{-3}$ & $1.7\!\times\!10^{-2}$ & $1.6\!\times\!10^{-2}$ & $3.2\!\times\!10^{-3}$ & {\boldmath$3.6\!\times\!10^{-4}$} & $4.8\!\times\!10^{-3}$ & $8.8\!\times\!10^{-1}$ & $4.6\!\times\!10^{-7}$ & $0.07$ \\
\midrule
Duffing (running) & DeepONet & $10$ & $6.9\!\times\!10^{-3}$ & $1.4\!\times\!10^{-2}$ & $4.1\!\times\!10^{-1}$ & $4.1\!\times\!10^{-1}$ & $1.4\!\times\!10^{-5}$ & {\boldmath$6.0\!\times\!10^{-4}$} & $1.3\!\times\!10^{-2}$ & $1.1$ & $5.3\!\times\!10^{-8}$ & $0.05$ \\
Duffing (running) & FNO & $10$ & $4.3\!\times\!10^{-3}$ & $5.0\!\times\!10^{-3}$ & $6.9\!\times\!10^{-3}$ & $4.5\!\times\!10^{-3}$ & $2.0\!\times\!10^{-4}$ & {\boldmath$6.4\!\times\!10^{-4}$} & $6.4\!\times\!10^{-3}$ & $1.1$ & $5.6\!\times\!10^{-8}$ & $0.10$ \\
\midrule
Allen--Cahn (tracking) & DeepONet & $10$ & $1.3\!\times\!10^{-2}$ & $1.6\!\times\!10^{-2}$ & $8.7\!\times\!10^{-2}$ & $8.7\!\times\!10^{-2}$ & $7.7\!\times\!10^{-6}$ & {\boldmath$9.1\!\times\!10^{-3}$} & $9.8\!\times\!10^{-3}$ & $7.9\!\times\!10^{-2}$ & $4.1\!\times\!10^{-8}$ & $0.93$ \\
Allen--Cahn (tracking) & FNO & $0.1$ & $1.7\!\times\!10^{-2}$ & $4.0\!\times\!10^{-2}$ & $8.7\!\times\!10^{-3}$ & $3.8\!\times\!10^{-3}$ & $1.4\!\times\!10^{-7}$ & {\boldmath$8.0\!\times\!10^{-3}$} & $4.5\!\times\!10^{-2}$ & $7.9\!\times\!10^{-2}$ & $8.1\!\times\!10^{-8}$ & $0.18$ \\
\midrule
Allen--Cahn (recovery) & DeepONet & $0.1$ & $1.1\!\times\!10^{-2}$ & $3.3\!\times\!10^{-2}$ & $3.0\!\times\!10^{-3}$ & $3.0\!\times\!10^{-3}$ & $1.5\!\times\!10^{-5}$ & {\boldmath$6.3\!\times\!10^{-3}$} & $5.9\!\times\!10^{-2}$ & $2.0\!\times\!10^{-3}$ & $4.6\!\times\!10^{-6}$ & $0.11$ \\
Allen--Cahn (recovery) & FNO & $10^{-3}$ & {\boldmath$1.5\!\times\!10^{-2}$} & $1.3\!\times\!10^{-1}$ & $2.2\!\times\!10^{-3}$ & $7.7\!\times\!10^{-5}$ & $1.8\!\times\!10^{-5}$ & $2.3\!\times\!10^{-2}$ & $4.1\!\times\!10^{-1}$ & $2.6\!\times\!10^{-3}$ & $5.3\!\times\!10^{-6}$ & $0.06$ \\
\midrule
Elliptic (tracking) & DeepONet & $10$ & $5.0\!\times\!10^{-3}$ & $6.4\!\times\!10^{-3}$ & $1.4$ & $1.4$ & $8.6\!\times\!10^{-4}$ & {\boldmath$2.5\!\times\!10^{-3}$} & $1.8\!\times\!10^{-2}$ & $1.3\!\times\!10^{-1}$ & $3.4\!\times\!10^{-7}$ & $0.14$ \\
Elliptic (tracking) & FNO & $1$ & $3.9\!\times\!10^{-3}$ & $3.1\!\times\!10^{-3}$ & $3.6\!\times\!10^{-3}$ & $1.0\!\times\!10^{-3}$ & $2.0\!\times\!10^{-4}$ & {\boldmath$1.3\!\times\!10^{-3}$} & $3.8\!\times\!10^{-3}$ & $1.3\!\times\!10^{-1}$ & $3.3\!\times\!10^{-7}$ & $0.33$ \\
\midrule
Elliptic (recovery) & DeepONet & $0.1$ & {\boldmath$2.3\!\times\!10^{-3}$} & $1.0\!\times\!10^{-2}$ & $2.0\!\times\!10^{-2}$ & $2.0\!\times\!10^{-2}$ & $1.2\!\times\!10^{-4}$ & $9.0\!\times\!10^{-3}$ & $1.1\!\times\!10^{-1}$ & $1.9\!\times\!10^{-3}$ & $8.4\!\times\!10^{-6}$ & $0.08$ \\
Elliptic (recovery) & FNO & $10^{-3}$ & {\boldmath$1.2\!\times\!10^{-3}$} & $2.3\!\times\!10^{-2}$ & $1.2\!\times\!10^{-4}$ & $3.3\!\times\!10^{-5}$ & $3.1\!\times\!10^{-5}$ & $1.4\!\times\!10^{-3}$ & $3.9\!\times\!10^{-2}$ & $1.9\!\times\!10^{-3}$ & $1.2\!\times\!10^{-6}$ & $0.04$ \\
\midrule
Navier--Stokes (tracking) & DeepONet & $1$ & $9.9\!\times\!10^{-2}$ & $6.2\!\times\!10^{-2}$ & $5.0\!\times\!10^{-1}$ & $5.0\!\times\!10^{-1}$ & $4.6\!\times\!10^{-5}$ & {\boldmath$8.7\!\times\!10^{-3}$} & $3.9\!\times\!10^{-2}$ & $1.2\!\times\!10^{-1}$ & $3.3\!\times\!10^{-8}$ & $0.22$ \\
Navier--Stokes (tracking) & FNO & $1$ & {\boldmath$7.7\!\times\!10^{-3}$} & $3.4\!\times\!10^{-2}$ & $9.2\!\times\!10^{-3}$ & $2.9\!\times\!10^{-3}$ & $3.3\!\times\!10^{-4}$ & $1.2\!\times\!10^{-2}$ & $3.3\!\times\!10^{-2}$ & $1.2\!\times\!10^{-1}$ & $2.8\!\times\!10^{-7}$ & $0.35$ \\
\midrule
Navier--Stokes (recovery) & DeepONet & $0.01$ & {\boldmath$3.4\!\times\!10^{-2}$} & $1.2\!\times\!10^{-1}$ & $8.7\!\times\!10^{-3}$ & $8.6\!\times\!10^{-3}$ & $7.2\!\times\!10^{-5}$ & $1.1\!\times\!10^{-1}$ & $3.3\!\times\!10^{-1}$ & $1.8\!\times\!10^{-3}$ & $2.4\!\times\!10^{-7}$ & $0.32$ \\
Navier--Stokes (recovery) & FNO & $10^{-3}$ & {\boldmath$5.2\!\times\!10^{-2}$} & $1.2\!\times\!10^{-1}$ & $3.6\!\times\!10^{-4}$ & $4.9\!\times\!10^{-5}$ & $4.4\!\times\!10^{-6}$ & $5.5\!\times\!10^{-2}$ & $1.4\!\times\!10^{-1}$ & $1.6\!\times\!10^{-3}$ & $1.5\!\times\!10^{-7}$ & $0.40$ \\
\bottomrule
\end{tabular}
\endgroup

\end{table*}

\subsection{Stationarity Defects at the Endpoints (Corollaries~\ref{cor:pmu_thm1}, \ref{cor:ac-stat} and~\ref{cor:inexact})}\label{sec:exp_stationary}

Theorems~\ref{thm:stationary_consistency} and~\ref{thm:ac} concern limits of iterate sequences, and their hypotheses are not met exactly in any finite computation. We therefore evaluate the inexact endpoint estimates of Corollary~\ref{cor:inexact}, in the mixed form of Remark~\ref{rem:mixed}, at the final iterate $u_\mu$ of each run in Table~\ref{tab:combined}. Table~\ref{tab:stationarity} reports, for backpropagation at its best $\mu$ and for the adjoint-corrected method at $\mu=0$, the defects $\varepsilon_{\mathrm{BP}}$ and $\varepsilon_{\mathrm{AC}}$ of the computed update fields, the terms of the bounds, and the reference discrete gradient $\|D_u^{\mathrm{true}}J\|$. The endpoints are approximately stationary for their respective update fields only to the extent of the reported defects, and the corrected endpoints are approximate zeros of $g^\theta_\mu$, not of $D_uJ_\mu$. We report the adjoint-corrected method at $\mu=0$ because there the bound reduces to $\|D_u^{\mathrm{true}}J\|\le C\|\mathcal{R}_\theta^h\|+\varepsilon_{\mathrm{AC}}$, and $C_{\min}:=\max(0,\|D_u^{\mathrm{true}}J\|-\varepsilon_{\mathrm{AC}})/\|\mathcal{R}_\theta^h\|$ is the empirically required constant for which it holds. This does not verify the theorems. It shows how far each method is from their hypotheses at the computed endpoints.

From Table~\ref{tab:stationarity}, the adjoint-corrected gradient method provides a $7$ to $15$ times smaller reference discrete gradient $D_u^{\mathrm{true}}J$ on the Duffing problems and a $1.4$ to $2.2$ times smaller one on the Allen--Cahn tracking problem. On the Allen--Cahn recovery problem, where the adjoint is small, the adjoint-corrected value is $1.7$ times smaller for the DeepONet and $1.6$ times larger for the FNO. There, the adjoint-corrected endpoint has a three times larger scheme residual ($4.1\cdot10^{-1}$ against $1.3\cdot10^{-1}$), which is consistent with the ratio $0.4$ in Table~\ref{tab:combined}. On the 2-D problems, the adjoint-corrected reference discrete gradient is $2.0$ to $11$ times smaller on the tracking problems, except for the Navier--Stokes FNO, where it is $1.5$ times larger, while on the recovery problems backpropagation reaches $1.0$ to $4.0$ times smaller values. The FNO provides better results than the DeepONet in three of the four Duffing cases. We believe the FNO has a better fit for the problem than the DeepONet, as on random controls it reaches about $8$ times smaller residuals and $2$ times smaller state errors than the DeepONet on the Duffing problems. Further, for the backpropagation method we observe significantly large $2\mu\|(D_u\mathcal{R}_\theta)^*\mathcal{R}_\theta\|$ for the DeepONet model. In all eight DeepONet rows, this term agrees with the sensitivity term to within one unit of the second digit. In the DeepONet rows of the Duffing and tracking problems, each of the two terms is about $5$ to $280$ times larger than the reference discrete gradient. The two terms cancel, as in Corollary~\ref{cor:pmu_sharp}. The penalty gradient removes the sensitivity part of the backpropagated gradient, and by~\eqref{eq:pmu_identity} what remains at a stationary point of $\mathcal{P}_\mu$ is the adjoint gradient $D_u^\theta J$ of~\eqref{eq:def_adjoint_gradient}, which is the gradient of the adjoint-corrected method at $\mu=0$. For the FNO, both terms are smaller and balance less closely.

Based on the values of Table~\ref{tab:stationarity}, we conclude that the vanishing hypotheses of Theorems~\ref{thm:stationary_consistency} and~\ref{thm:ac} are approached rather than attained. For the adjoint-corrected gradient method, both conditions shrink to the level set by the surrogate model and the penalty, i.e., scheme residuals $\|\mathcal{R}_\theta^h\|$ between $4\cdot10^{-3}$ and $4\cdot10^{-1}$. At $\mu=0$ the bound of Corollary~\ref{cor:inexact} holds with $C_{\min}$ between $0.04$ and $0.93$, below the constants of Figure~\ref{fig:lemma2}. For the backpropagation method, the sensitivity term remains of order $10^{-4}$ to $1.4$. On the Duffing problems and for the DeepONet on Allen--Cahn tracking, it is $1.6$ to $59$ times larger than the remaining reference discrete gradient. The degree to which each method approaches the hypotheses in the theorems is thus reflected directly in the stationarity they achieve.

\begin{table*}[t]
  \centering
  \caption{Cost of one gradient iteration for the tracking problems: mean wall-clock time of one Adam iteration (one gradient and one update) over 1500 iterations, in milliseconds. The error in the last column is the relative error, $\|u-u_{\mathrm{ref}}\|/\|u_{\mathrm{ref}}\|$, after 1500 iterations on the $64^2$ grid.}
  \label{tab:cost_iteration}
  \begingroup\scriptsize\setlength{\tabcolsep}{1.5pt}
\begin{tabular*}{\textwidth}{@{}l@{\extracolsep{\fill}}lllrrrrrrr@{}}
\toprule
 & & & & \multicolumn{2}{c}{$64^2$} & \multicolumn{2}{c}{$127^2$} & \multicolumn{2}{c}{$253^2$} & \\
\cmidrule(lr){5-6}\cmidrule(lr){7-8}\cmidrule(lr){9-10}
Problem & Gradient & Arch. & Work per iteration & CPU & GPU & CPU & GPU & CPU & GPU & Error\\
\midrule
\smash{\begin{tabular}[t]{@{}l@{}}Semilinear\\ elliptic\end{tabular}} & classical & -- & 1.7 Newton steps, 8 CG & 0.60 & 0.80 & 2.69 & 0.93 & 11.5 & 1.03 & $<10^{-5}$\\
 & adjoint-corrected & DeepONet & network, 6--7 CG & 2.27 & 0.53 & 8.33 & 0.88 & 36.0 & 1.96 & 0.7\%\\
 &  & FNO &  & 18.7 & 0.71 & 64.0 & 1.69 & 294 & 4.91 & 0.28\%\\
 & backprop & DeepONet & network, reverse pass & 10.0 & 0.40 & 38.2 & 1.32 & 142 & 5.02 & 3.1\%\\
 &  & FNO &  & 51.8 & 1.22 & 196 & 4.29 & 895 & 15.1 & 3.2\%\\
\midrule
\smash{\begin{tabular}[t]{@{}l@{}}Navier--\\ Stokes\end{tabular}} & classical & -- & 0.25 Newton steps, 1.06 LU & 92.1 & -- & 559 & -- & 8\,211 & -- & $<10^{-6}$\\
 & adjoint-corrected & DeepONet & network, 1 LU & 71.0 & 60.4 & 518 & 484 & 7\,473 & 7\,535 & 1.1\%\\
 &  & FNO &  & 85.7 & 64.2 & 567 & 494 & 7\,572 & 7\,217 & 1.2\%\\
 & backprop & DeepONet & network, reverse pass & 14.8 & 0.99 & 48.3 & 3.52 & 378 & 49.9 & 11\%\\
 &  & FNO &  & 51.5 & 1.55 & 195 & 4.79 & 900 & 16.8 & 6.5\%\\
\bottomrule
\end{tabular*}
\endgroup

\end{table*}

\subsection{Computational Cost}

\begin{table*}[t]
  \centering
  \caption{Wall-clock time until the relative control error $\|u-u_{\mathrm{ref}}\|/\|u_{\mathrm{ref}}\|$ first falls below $5\,\%$ and $2\,\%$, for the tracking problems. In parentheses is the speedup over the classical gradient with the same optimizer.}
  \label{tab:time_to_accuracy}
  \begingroup\scriptsize\setlength{\tabcolsep}{1.5pt}
\begin{tabular*}{\textwidth}{@{}l@{\extracolsep{\fill}}lllcccccc@{}}
\toprule
 & & & & \multicolumn{2}{c}{$64^2$} & \multicolumn{2}{c}{$127^2$} & \multicolumn{2}{c}{$253^2$}\\
\cmidrule(lr){5-6}\cmidrule(lr){7-8}\cmidrule(lr){9-10}
Problem & Optimizer & Gradient & Arch. & 5\% & 2\% & 5\% & 2\% & 5\% & 2\%\\
\midrule
\smash{\begin{tabular}[t]{@{}l@{}}Semilinear\\ elliptic\\ (GPU, ms)\end{tabular}} & L-BFGS & classical & -- & 12.1 & 14.5 & 16.2 & 19.3 & 20.3 & 24\\
 &  & adjoint-corrected & DeepONet & 4.79 (2.5$\times$) & 5.68 (2.5$\times$) & 8.94 (1.8$\times$) & 10.5 (1.8$\times$) & 22.3 (0.9$\times$) & 26.3 (0.9$\times$)\\
 &  &  & FNO & 7.52 (1.6$\times$) & 8.99 (1.6$\times$) & 19.4 (0.8$\times$) & 22.5 (0.9$\times$) & 57.8 (0.4$\times$) & 67.3 (0.4$\times$)\\
\cmidrule(l){2-10}
 & Adam & classical & -- & 128 & 185 & 174 & 246 & 238 & 326\\
 &  & adjoint-corrected & DeepONet & 54.3 (2.4$\times$) & 80 (2.3$\times$) & 91.8 (1.9$\times$) & 136 (1.8$\times$) & 217 (1.1$\times$) & 315 (1.0$\times$)\\
 &  &  & FNO & 82.8 (1.5$\times$) & 111 (1.7$\times$) & 201 (0.9$\times$) & 268 (0.9$\times$) & 590 (0.4$\times$) & 787 (0.4$\times$)\\
\midrule
\smash{\begin{tabular}[t]{@{}l@{}}Navier--\\ Stokes\\ (CPU, s)\end{tabular}} & L-BFGS & classical & -- & 0.588 & 0.939 & 3.56 & 5.72 & 50.2 & 80.2\\
 &  & adjoint-corrected & DeepONet & 0.313 (1.9$\times$) & 0.835 (1.1$\times$) & 2.82 (1.3$\times$) & 3.39 (1.7$\times$) & 39.4 (1.3$\times$) & 57.7 (1.4$\times$)\\
 &  &  & FNO & 0.473 (1.2$\times$) & 0.597 (1.6$\times$) & 2.2 (1.6$\times$) & 4.74 (1.2$\times$) & 25 (2.0$\times$) & 49.1 (1.6$\times$)\\
\cmidrule(l){2-10}
 & Adam & classical & -- & 14.3 & 17.3 & 87.7 & 106 & 1\,218 & 1\,466\\
 &  & adjoint-corrected & DeepONet & 5.67 (2.5$\times$) & 7.8 (2.2$\times$) & 41.3 (2.1$\times$) & 51.6 (2.0$\times$) & 596 (2.0$\times$) & 742 (2.0$\times$)\\
 &  &  & FNO & 6.92 (2.1$\times$) & 9.51 (1.8$\times$) & 45.4 (1.9$\times$) & 62.4 (1.7$\times$) & 604 (2.0$\times$) & 834 (1.8$\times$)\\
\bottomrule
\end{tabular*}
\endgroup

\end{table*}

We compare the computational cost of the 2-D PDE tracking problems, namely the 2-D semilinear elliptic tracking problem and the 2-D stationary Navier--Stokes tracking problem. These two problems were chosen as they have the most potential for computational cost savings, as the reference solvers both require a nonlinear forward solve. In addition to our neural operators with a control grid of $64^2$, we train additional models with $127^2$ and $253^2$ for both the DeepONet and FNO. We do this to compare the effect of the grid size on the solution times. For a fair comparison, we evaluate the wall-clock times on the same hardware, either on the GPU or the CPU.

For the semilinear elliptic reference solver, we use Newton's method, where each step solves the linearized system with a preconditioned conjugate-gradient (PCG) method. The solver runs efficiently on both the CPU and the GPU. Since the Jacobian is symmetric, the adjoint is one PCG solve with the Jacobian at the given state and the same preconditioner. At each optimization iteration, Newton's method starts from the state of the previous iteration (warm start). Newton's method stops at a maximum residual of $10^{-5}$ in float32, and the PCG tolerance of each Newton step follows the forcing terms of Eisenstat and Walker~\cite{eisenstat1996choosing}. The adjoint PCG solve stops at a relative residual of $10^{-5}$.

For the Navier--Stokes reference solver, we use Newton's method with a backtracking line search, where each step solves the linearized system with a sparse LU factorization (SuperLU~\cite{li2005overview}). The solver runs on the CPU, because the sparse direct solver that JAX provides for the GPU was three to four times slower in our tests. Since the Jacobian is not symmetric, the adjoint is one solve with the transposed Jacobian at the given state, using its LU factorization. At each optimization iteration, Newton's method starts from the state of the previous iteration (warm start). For the timings, Newton's method stops at a maximum residual of $10^{-6}$, and the adjoint solve reuses the LU factorization of the last Newton step, with iterative refinement against the Jacobian at the converged state to a relative residual of $10^{-10}$. A new factorization is computed only when Newton's method takes no step.

We put reasonable effort into making both reference solvers fast, since weak baselines are a common problem in comparisons of machine-learning methods with classical solvers~\cite{mcgreivy2024weak,woldseth2022use,brandstetter2025envisioning}. We do not claim that they are optimal. Other solvers, preconditioners or settings may be faster and would lower the speedups that we report.

Adam and L-BFGS are the Optax implementations. L-BFGS uses memory $10$ and a backtracking line search on function values with at most $15$ halvings. For backpropagation the line search evaluates $J_\mu$. For the adjoint-corrected method it evaluates $J_\mu$ along the direction $g^\theta_\mu$, which is not its gradient (Section~\ref{sec:ac}), so its performance here is empirical, and Theorem~\ref{thm:ac} and Corollary~\ref{cor:ac-stat} apply to the endpoints it produces. For the classical gradient it evaluates the reference cost. In Tables~\ref{tab:cost_iteration} and~\ref{tab:time_to_accuracy} the adjoint-corrected method runs at $\mu=0$ and backpropagation at its best $\mu$ of Table~\ref{tab:combined}, which is $10$ for the DeepONet and $1$ for the FNO on the elliptic problem and $1$ for Navier--Stokes. For the elliptic networks trained on the two finer grids, we repeated the selection of $\mu$. The only value that changes is that of the FNO on $253^2$, where the best $\mu$ is $10$. The adjoint-corrected timings therefore contain the forward network evaluation and the adjoint solve and no reverse pass through $G_\theta$. The backpropagation timings contain one reverse pass, which yields the gradients of the cost and of the penalty together.

Table~\ref{tab:cost_iteration} shows that, on the GPU, one iteration of the elliptic problem takes $0.4$ to $1.2$~ms for all methods on $64^2$. On $253^2$, the adjoint-corrected gradient needs $2.0$~ms with the DeepONet and $4.9$~ms with the FNO, and backpropagation needs $5.0$ and $15$~ms. The classical gradient stays between $0.80$ and $1.03$~ms on all grids, because its numbers of Newton and CG iterations do not grow with the grid. The adjoint-corrected DeepONet is cheaper on $64^2$ and slightly cheaper on $127^2$ ($0.53$ and $0.88$~ms), but not on $253^2$, because its branch network takes the control values at all grid points as input and thus grows with the grid. On the CPU, the picture changes as the classical gradient is the cheapest method on every grid ($0.60$ to $11.5$~ms), while the adjoint-corrected DeepONet needs $2.3$ to $36$~ms and the adjoint-corrected FNO $19$ to $294$~ms. For Navier--Stokes, one classical iteration needs on average $0.25$ Newton steps and $1.06$ LU factorizations, and one adjoint-corrected iteration needs one factorization. Both therefore cost about the same, from $60$ to $92$~ms on $64^2$ to $7.2$ to $8.2$~s on $253^2$, where the factorization dominates. With the network on the GPU, the adjoint-corrected iteration is $11$ to $73$~ms cheaper on $64^2$ and $127^2$. On $253^2$, the difference between the two columns is within the variation of the factorization time between runs. Backpropagation needs no solver, and on the GPU one iteration costs $1.0$ to $50$~ms, which is $60$ to $488$ times less than one classical iteration and $8$ to $54$ times less than backpropagation on the CPU. This shows an important benefit for the backpropagation method, which is that the neural operators and backpropagation are natural to GPUs, and, thus, one does not need to worry about methods for GPU implementation. The last column shows the price of this speed. After $1500$ iterations on $64^2$, backpropagation ends at control errors of $3.1$ to $11\,\%$, the adjoint-corrected gradient at $0.28$ to $1.2\,\%$, and the classical gradient below $10^{-5}$. On the two finer grids, the adjoint-corrected error of the elliptic FNO falls to $0.07\,\%$ and $0.05\,\%$. For the other three networks, it stays between $0.59$ and $1.2\,\%$.

Table~\ref{tab:time_to_accuracy} shows the wall-clock time until the relative control error first falls below $5\,\%$ and $2\,\%$, for L-BFGS and Adam, with the speedup over the classical gradient with the same optimizer in parentheses. For the elliptic problem on the GPU, the classical gradient with L-BFGS reaches $2\,\%$ in $14.5$, $19.3$ and $24.0$~ms on the three grids, and the adjoint-corrected DeepONet in $5.68$, $10.5$ and $26.3$~ms. With both optimizers, the DeepONet is $2.3$ to $2.5$ times faster on $64^2$ and $1.8$ to $1.9$ times faster on $127^2$. On $253^2$, the two methods take about the same time. The FNO is $1.5$ to $1.7$ times faster on $64^2$, but $0.8$ to $0.9$ times as fast on $127^2$ and $0.4$ times as fast on $253^2$. The speedups fall because the cost per iteration of both networks grows faster with the grid than that of the classical gradient (Table~\ref{tab:cost_iteration}). On the CPU (not shown), the classical gradient is faster in every setting. The adjoint-corrected DeepONet is $0.3$ to $0.5$ times as fast with L-BFGS and $0.4$ to $0.7$ times as fast with Adam. The elliptic problem thus shows that the neural operators are not always faster. For Navier--Stokes, the classical gradient reaches $2\,\%$ in $0.94$~s, $5.72$~s and $80.2$~s with L-BFGS, and in $17.3$~s, $106$~s and $1\,466$~s with Adam. The adjoint-corrected DeepONet is $1.1$ to $1.9$ times faster with L-BFGS and $2.0$ to $2.5$ times faster with Adam. The FNO is $1.2$ to $2.1$ times faster. Although one iteration costs about the same for both methods, the adjoint-corrected gradient is faster because the early iterations decide the time to accuracy. To reach $2\,\%$ with Adam, the classical and the adjoint-corrected gradient need $100$ to $110$ iterations on every grid, but in these iterations the warm-started Newton method still needs several steps, so the classical gradient uses $193$ LU factorizations, against $100$ to $110$ for the adjoint-corrected gradient. Backpropagation never reaches $2\,\%$, and it reaches $5\,\%$ only for the elliptic problem. There it is later than the classical gradient, except for the FNO with L-BFGS on $64^2$ on the GPU ($11.5$ against $12.1$~ms). The $2\,\%$ target is within reach of the adjoint-corrected runs, which end at $0.28$ to $1.2\,\%$ on $64^2$. A target of $0.5\,\%$ would not be reached with the DeepONet ($0.70$ and $1.06\,\%$). For such targets, the classical gradient is necessary, at least for the final iterations.

The speedups in Table~\ref{tab:time_to_accuracy} do not include the training of the networks. If we count the training time ($3.2$, $2.2$ and $9.0$ hours on one GPU), the adjoint-corrected DeepONet for Navier--Stokes with Adam pays off after $1\,211$, $146$ and $45$ optimizations to $2\,\%$ on the three grids, because the time saved per optimization grows faster with the grid than the training time. For the elliptic problem, it pays off only after more than $40\,000$ optimizations, and on $253^2$ with L-BFGS it does not pay off. The speedups are also limited by design as the adjoint-corrected gradient removes the nonlinear forward solve but keeps the linear adjoint solve, so at equal numbers of iterations its speedup is at most one plus the ratio of the forward work to the adjoint work. This explains why we observe speedups of at most $2.5$ rather than orders of magnitude. In summary, the adjoint-corrected gradient is faster than a strong classical baseline when the classical forward solve is expensive, as for Navier--Stokes on every grid, or when the network is cheap on the hardware, as for the DeepONet on the GPU on the two coarser elliptic grids. It is slower when the classical solver is already fast on the hardware, as for the elliptic problem on the CPU, or when the cost of the network grows faster with the grid than the cost of the solver, as for the FNO on the finer elliptic grids. Backpropagation has the cheapest iterations for Navier--Stokes on the GPU, but it does not reach the accuracy of the other two methods. For Navier--Stokes, a GPU solver for the linear adjoint equation, for example, a preconditioned Krylov method, would let the adjoint-corrected gradient run entirely on the GPU, which we leave for future work.

\section{Conclusion}\label{sec:conclusion}

We have analyzed physics-informed neural operators as frozen, differentiable surrogates for reduced-space optimal control problems and draw two conclusions. First, the physics residual $\mathcal{R}_\theta$, which can be evaluated at any control without the true solution operator, bounds the state, cost and gradient errors (Lemmas~\ref{lemma:residual}--\ref{lemma:gradient_error}),  apart from one sensitivity term for the gradient for the direct backpropagation method. Second, the gradient of any trained operator can be corrected after the fact by one linear adjoint solve at the predicted state, which removes that term and leaves a gradient error bounded by the residual alone (Corollary~\ref{cor:ac-grad}). For a physics-informed operator, this residual is the quantity its training minimized.

We introduced two methods, the direct backpropagation and the adjoint-corrected gradient method, both using the physics residual $\mathcal{R}_\theta$ as a penalty in the cost function. For the backpropagation method, the penalty is an important safeguard. It blocks a given cheating direction locally (Proposition~\ref{prop:cheating_direction} and Corollary~\ref{cor:suppression}), and in our experiments it lowers the control error compared with $\mu=0$. For the adjoint-corrected gradient method, the penalty is not necessary for controls that are in-distribution for the neural operator, i.e., similar to the functions it has been trained on.

The sensitivity term $\|(D_u\mathcal{R}_\theta)^*p_\theta\|$ of the backpropagated gradient is an error source that is not automatically minimized in the optimization loop. However, when the adjoint is small, the term is small as well, leaving only the residual term. Otherwise, the adjoint-corrected gradient eliminates it by Lemma~\ref{lemma:identity}, at the cost of one additional linear solve for the adjoint variable $p_\theta$.

In our experiments on eight control problems for four differential equations, we showed that both methods can be used for solving control problems with reasonable accuracy for two common neural-operator architectures, the DeepONet and FNO. However, the backpropagation method hits a floor dominated by the sensitivity term, while the adjoint-corrected gradient, applied to the same trained operators, reduced the control error by a factor of $4.6$ to $35$ relative to backpropagation, at the best penalty of each method, in the five problems where the adjoint does not vanish. The three recovery problems were designed so that the adjoint at the optimum is small. There, the advantage of the adjoint-corrected gradient shrinks to a factor of $1.6$ to $4.3$, and with the FNO on the Allen--Cahn recovery problem, backpropagation was $2.4$ times more accurate. These experiments are consistent with the analysis. Further, for the adjoint-corrected gradient method, we showed the benefit of the residual penalty for poorly trained models and out-of-distribution controls (see Figure~\ref{fig:mu_OOD_sweeps}).

In practice, if the linearized adjoint of the differential equation is available, the adjoint-corrected gradient should be preferred. Further, its advantage over a classical adjoint method is largest when the nonlinear forward solve is expensive compared with this linear solve. In our tests, it was up to $2.5$ times faster, but not in every setting. A moderate penalty $\mu$ remains advisable when the iterates cannot be assumed to stay within the training distribution. However, the backpropagation method remains an attractive choice when the problem admits a vanishing adjoint, when the operator has been trained on derivative data~\cite{yao2025difno,luo2025efficient}, or when computational speed is of the essence, as for Navier--Stokes its iterations on the GPU were up to $488$ times cheaper than classical iterations on the CPU, although at a larger control error.

Our study has limitations. The numerical experiments do not include 3-D problems, the Navier--Stokes problem uses moderate Reynolds numbers of at most about $65$, and the speedups over a classical adjoint method are modest, at most $2.5$, and depend on the solver. Assumptions~\ref{assumption_2} and~\ref{assumption_3} are not verified for the test problems, and the constants measured in Section~\ref{sec:experiments} are discrete quantities that may depend on the grid. The adjoint-corrected method also needs more manual steps than backpropagation, as the adjoint of $F$ must be implemented, and although the solve is linear and performed at a frozen state, this is implementation effort that the pure backpropagation method avoids. Finally, Theorems~\ref{thm:stationary_consistency} and~\ref{thm:ac} are statements about iterate sequences, not about the convergence of the optimizer. With finite penalty and finite training, their hypotheses are approached rather than attained, as Section~\ref{sec:exp_stationary} demonstrates.

For future work, we would consider larger problems such as 3-D PDEs and time-dependent problems in several space dimensions, where the cheap forward solve of a surrogate model and efficient backpropagation could be economical. Further directions are label-free sensitivity-informed training, since existing derivative-informed training~\cite{oleary2024dino,yao2025difno,luo2025efficient} requires  derivative samples of the true operator, architectural designs that would eliminate the sensitivity term, and combining the gradient correction with residual-based state corrections similar to~\cite{cao2023residual,jha2023corrector}. Finally, applying the method to practical problems and assessing its performance there is a further direction.

\section*{Acknowledgment}
This work was supported by the Finnish Ministry of Education and Culture's Pilot for Doctoral Programmes (Pilot project Mathematics of Sensing, Imaging and Modelling).

\appendices

\section{Solution Figures}\label{app:solutions}

This appendix collects the recovered controls and corresponding
states for each (problem, cost, architecture) configuration in our
experiments.  In every figure, the reference-solver optimum
$u_{\mathrm{ref}}$ is in black (Duffing) or in the first row
(Allen--Cahn, semilinear elliptic and Navier--Stokes). For both DeepONet and FNO, we show the solutions of the
backpropagation and the adjoint-corrected methods at their best $\mu$
from Table~\ref{tab:combined}. The states are computed with the reference solver.

\begin{figure}[t]
  \centering
  \includegraphics[width=\columnwidth]{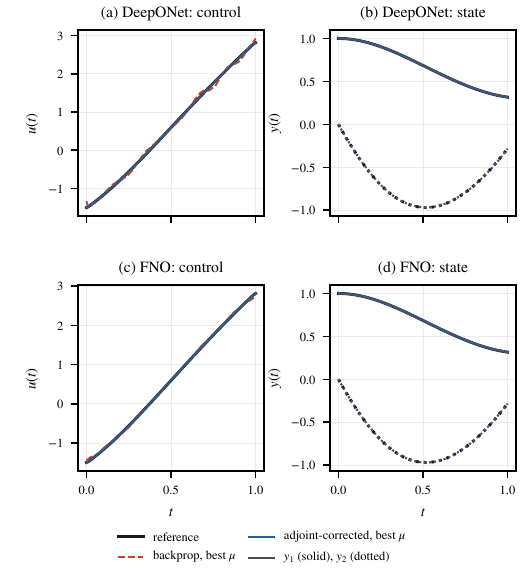}
  \caption{Duffing (terminal cost). The left column shows the controls
    $u(t)$ for DeepONet (a) and FNO (c), and the right column shows the
    states $y_1(t)$ (solid) and $y_2(t)$ (dotted). Black is the reference,
    and the colored lines are the backpropagation and adjoint-corrected
    solutions at their best $\mu$.}
  \label{fig:sol_duffing_mayer}
\end{figure}

\begin{figure}[t]
  \centering
  \includegraphics[width=\columnwidth]{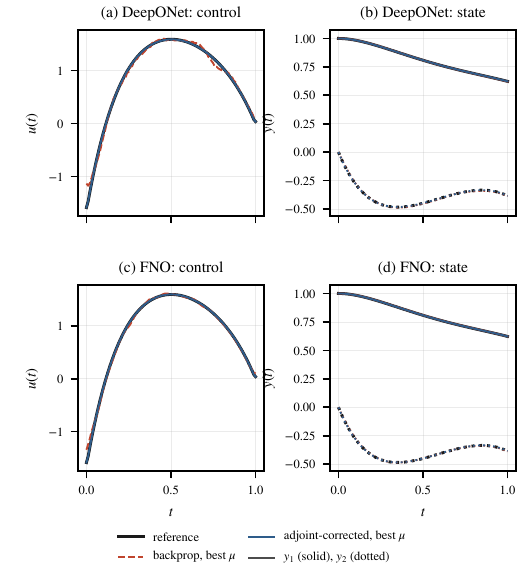}
  \caption{Duffing (running cost). The layout is the same as in Figure~\ref{fig:sol_duffing_mayer}.}
  \label{fig:sol_duffing_lqr}
\end{figure}

\begin{figure}[t]
  \centering
  \includegraphics[width=\columnwidth]{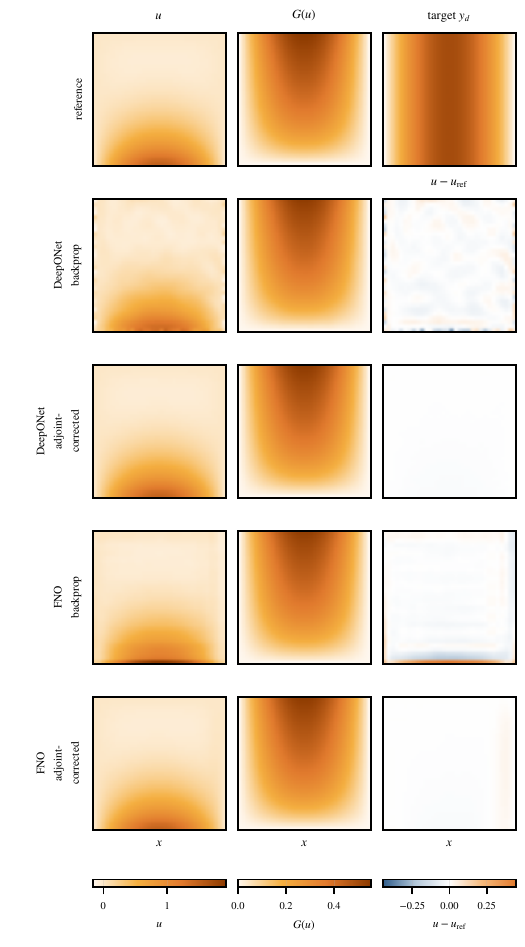}
  \caption{Allen--Cahn (tracking setup). The top row shows the reference
    control $u_{\mathrm{ref}}$, its state $G(u_{\mathrm{ref}})$, and the
    target $y_d=\tfrac12\sin(\pi x)$. The other rows show the
    backpropagation and adjoint-corrected solutions of the DeepONet and
    the FNO at their best $\mu$, with their states and the
    errors $u_\theta-u_{\mathrm{ref}}$. Time runs upward and $x$ runs to
    the right.}
  \label{fig:sol_ac_tracking}
\end{figure}

\begin{figure}[t]
  \centering
  \includegraphics[width=\columnwidth]{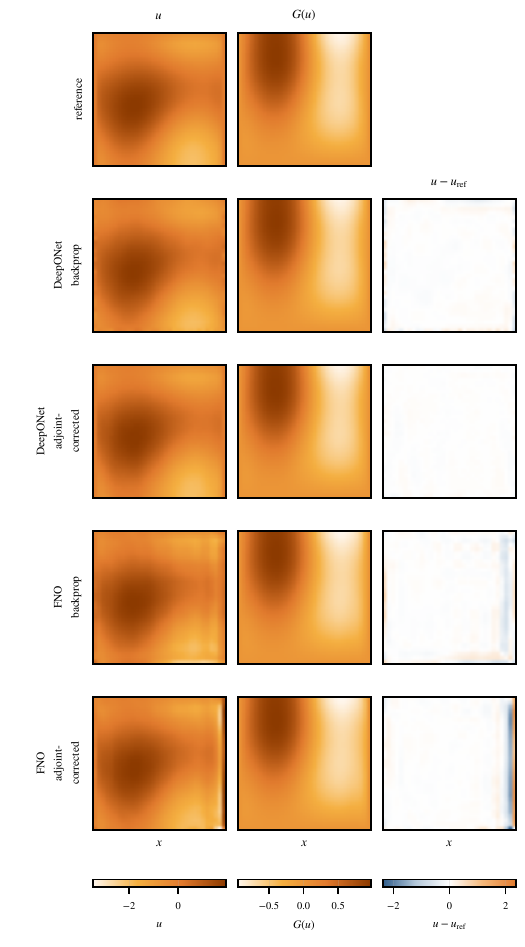}
  \caption{Allen--Cahn (recovery setup). The layout is the same as in
    Figure~\ref{fig:sol_ac_tracking}. The target $y_d=G(u_d)$ is
    the state of a random control $u_d$ and is not shown. Here
    $u_{\mathrm{ref}}$ is the optimum of the stated problem, not
    $u_d$.}
  \label{fig:sol_ac_recovery}
\end{figure}

\begin{figure}[t]
  \centering
  \includegraphics[width=\columnwidth]{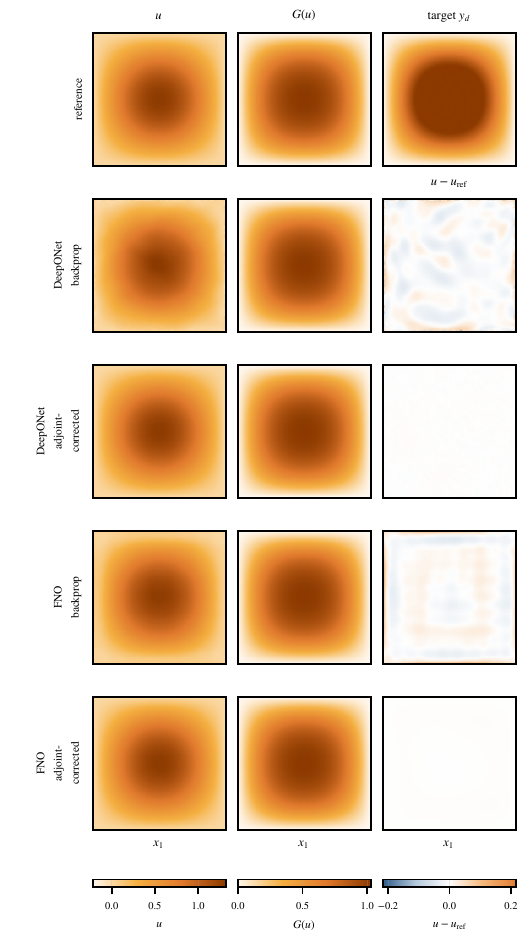}
  \caption{Semilinear elliptic (tracking setup). The top row shows the
    reference control $u_{\mathrm{ref}}$, its state $G(u_{\mathrm{ref}})$,
    and the target $y_d=1.5\sin(\pi x_1)\sin(\pi x_2)$. The other rows
    show the backpropagation and adjoint-corrected solutions of the
    DeepONet and the FNO at their best $\mu$, with their states and the
    errors $u_\theta-u_{\mathrm{ref}}$. The target panel uses the colour scale of $G(u)$ and saturates where $y_d$ exceeds it. $x_1$ runs to the right and $x_2$ upward.}
  \label{fig:sol_sle_tracking}
\end{figure}

\begin{figure}[t]
  \centering
  \includegraphics[width=\columnwidth]{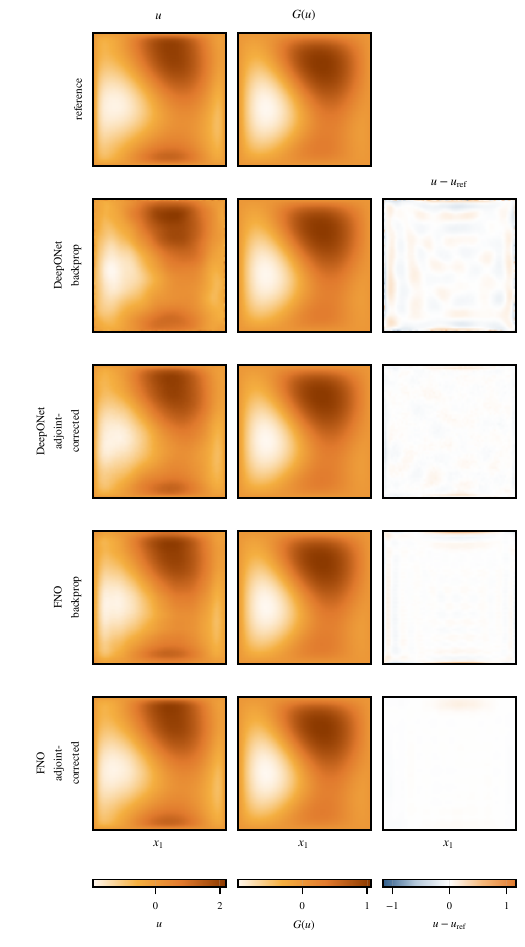}
  \caption{Semilinear elliptic (recovery setup). The layout is the same
    as in Figure~\ref{fig:sol_sle_tracking}. The target $y_d=G(u_d)$ is
    close to the reference state and is not shown. Here
    $u_{\mathrm{ref}}$ is the optimum of the stated problem, not
    $u_d$.}
  \label{fig:sol_sle_recovery}
\end{figure}

\begin{figure}[t]
  \centering
  \includegraphics[width=\columnwidth]{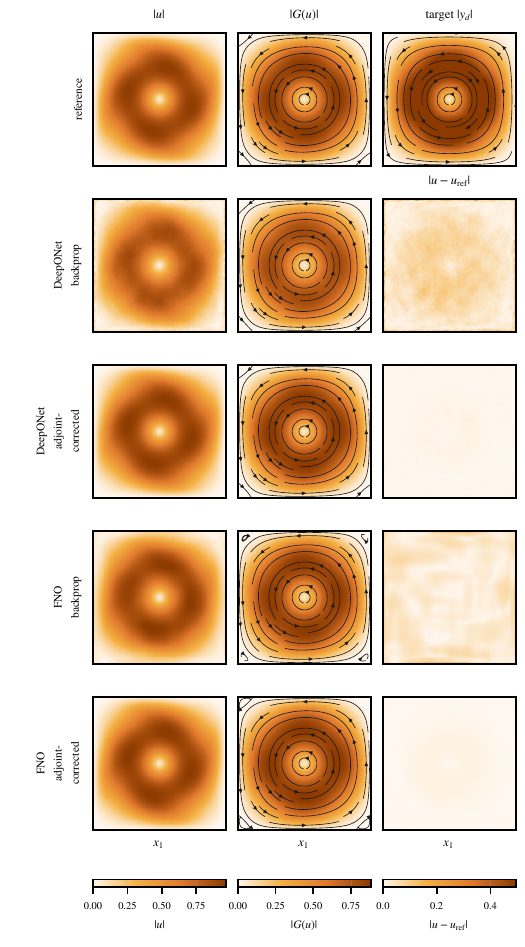}
  \caption{Navier--Stokes (tracking setup). The columns show the
    magnitudes of the control $|u|$, of the velocity $|G(u)|$ with
    streamlines, and of the error $|u_\theta-u_{\mathrm{ref}}|$. The top
    row shows the reference and the target velocity $y_d$ (one vortex).
    The other rows show the backpropagation and adjoint-corrected
    solutions of the DeepONet and the FNO at their best $\mu$. $x_1$ runs
    to the right and $x_2$ upward.}
  \label{fig:sol_ns_tracking}
\end{figure}

\begin{figure}[t]
  \centering
  \includegraphics[width=\columnwidth]{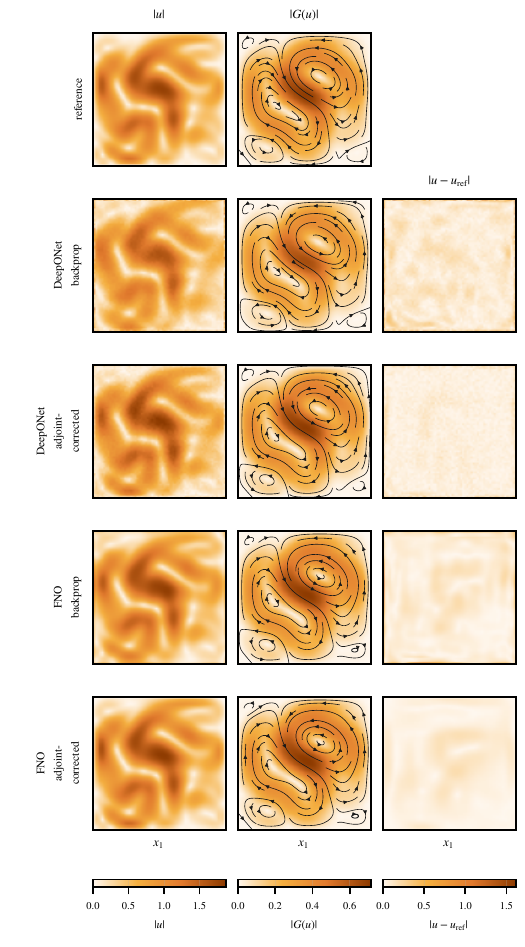}
  \caption{Navier--Stokes (recovery setup). The layout is the same as in
    Figure~\ref{fig:sol_ns_tracking}. The target $y_d=G(u_d)$ is the
    velocity of a divergence-free random control $u_d$ and is not
    shown. Here $u_{\mathrm{ref}}$ is the optimum of the stated problem,
    not $u_d$.}
  \label{fig:sol_ns_recovery}
\end{figure}

\section{Reference Solvers}\label{app:solvers}
This appendix gives the details of the reference solvers of Section~\ref{sec:setups}. We derive all discrete adjoints by hand, without automatic differentiation, so the reference discrete gradient $D_u^{\mathrm{true}}J$ is the exact gradient of the discrete reduced cost.

Throughout, $F^h$ is written as a residual density. The RK4 and IMEX step equations are divided by $\Delta t$, and the five-point and MAC equations are densities already, so that $\mathcal{R}_\theta^h$ and $\mathcal{R}_\theta$ have the same units and the same limit. The initial and boundary rows of $F^h$ are the initial and boundary conditions at the nodes where they apply and carry the weights of the penalty. For Navier--Stokes the momentum rows use the pressure predicted by the network, as the collocation residual does, and the pinned pressure row is a gauge and is omitted. The squared norm of $\mathcal{Z}_h$ is the weighted sum of the squared rows, and the paragraphs below give the rows and their weights. The discrete costs $J^h$ use the trapezoidal rule at the nodes. Automatic differentiation is applied to the network, for the coordinate derivatives in $\mathcal{R}_\theta$ of the DeepONet and for the derivatives of $J(G_\theta(u),u)$ and $\mu\|\mathcal{R}_\theta\|^2_{\mathcal{Z}}$ with respect to $u$. It is applied to $F^h$ only in the check of the identity of Lemma~\ref{lemma:identity}, for the term $(D_u\mathcal{R}_\theta^h)^*p_\theta$.

\paragraph{Duffing} The Duffing solver is the classical fourth-order Runge--Kutta scheme with $N_t=101$ time points. Let $y^n\in\mathbb{R}^2$ and $u^n$ be the values at $t_n=n\Delta t$, and let $f(y,u)=(y_2,\,-\delta y_2-y_1-y_1^3+u)$. The rows of $F^h$ are the initial row $y^0-(y_0,\dot y_0)$ and the step rows
\begin{equation}\notag
\frac{y^{n+1}-y^n}{\Delta t}-\frac{k_1+2k_2+2k_3+k_4}{6}
\end{equation}
for $n=0,\dots,N_t-2$, with the stages $k_1=f(y^n,u^n)$, $k_2=f(y^n+\tfrac12\Delta t\,k_1,u^{n+1/2})$, $k_3=f(y^n+\tfrac12\Delta t\,k_2,u^{n+1/2})$ and $k_4=f(y^n+\Delta t\,k_3,u^{n+1})$. The control at the half step is the mean $u^{n+1/2}=\tfrac12(u^n+u^{n+1})$. Each step row has the weight $\Delta t$, and the initial row has the Euclidean norm of $\mathbb{R}^2$.

\paragraph{Allen--Cahn} The Allen--Cahn solver is an implicit--explicit Euler scheme on the $32\times32$ space-time grid. The diffusion is implicit, with one tridiagonal solve per time step, and the reaction term is explicit. With the values $y_i^n$ and $u_i^n$ at the nodes $(x_i,t_n)=(i\Delta x,n\Delta t)$, the step rows of $F^h$ are
\begin{equation}\notag
\begin{aligned}
&\frac{y_i^{n+1}-y_i^n}{\Delta t}-\varepsilon\,\frac{y_{i+1}^{n+1}-2y_i^{n+1}+y_{i-1}^{n+1}}{\Delta x^2}\\
&\quad-\bigl(y_i^n-(y_i^n)^3\bigr)-\tfrac12\bigl(u_i^n+u_i^{n+1}\bigr)
\end{aligned}
\end{equation}
at the interior nodes $i=1,\dots,N_x-2$, for $n=0,\dots,N_t-2$. The boundary rows are $y_0^n$ and $y_{N_x-1}^n$ for all $n$, and the initial row is $y_i^0$ for all $i$. Each step row has the weight $\Delta t\,\Delta x$. The boundary rows have the trapezoidal weights in time, and the initial row has the trapezoidal weights in space. The discrete adjoints of the Duffing and Allen--Cahn schemes run backward in time through the same steps. Both solvers are written in JAX.

\paragraph{Semilinear elliptic} The five-point finite-difference scheme uses the $64\times64$ grid of the neural operators, so no transfer between grids is necessary. With the values $y_{ij}$ and $u_{ij}$ at the nodes $(ih,jh)$ and $h=1/63$, the rows of $F^h$ at the interior nodes are
\begin{equation}\notag
-\nu\,\frac{y_{i+1,j}+y_{i-1,j}+y_{i,j+1}+y_{i,j-1}-4y_{ij}}{h^2}+y_{ij}^3-u_{ij},
\end{equation}
and the boundary rows are $y_{ij}$ at the boundary nodes. Each interior row has the weight $h^2$, and each boundary row has the weight $h$. Newton's method solves the discrete equations. Each Newton step is one conjugate-gradient solve with the Jacobian $\nu A_h+3\,\mathrm{diag}(y^2)$, where $A_h$ is the five-point matrix of $-\Delta$. The preconditioner is $(\nu A_h+c\,I)^{-1}$, with $c$ the mean of $3y^2$, which two 2-D discrete sine transforms apply exactly. For the reference optima, the solver runs in float64, where Newton's method stops at a maximum residual of $10^{-10}$ and the conjugate-gradient method stops at a relative residual of $10^{-12}$. The Jacobian is symmetric, so the adjoint is one conjugate-gradient solve with the same matrix and preconditioner. The solver is written in JAX and runs on the CPU or the GPU.

\paragraph{Navier--Stokes} The MAC scheme~\cite{harlow1965numerical} uses the $63\times63$ cells between the $64\times64$ network nodes, with the pressure at the cell centers and the velocity components on the cell faces ($11\,781$ unknowns). The convection term is central and in conservative form, the no-slip condition enters through ghost values, and one pressure value is fixed. For a grid function $v$, let $\delta_kv$ be the central difference over one mesh width $h$ and $\overline{v}^{k}$ the two-point average, both in the direction $x_k$, and let $\Delta_h$ be the five-point Laplacian. With $y_k$ and $u_k$ at the faces normal to $x_k$ and $q$ at the cell centers, the two momentum rows and the continuity row of $F^h$ are
\begin{equation}\notag
\begin{aligned}
&-\nu\Delta_hy_1+\delta_1\bigl(\overline{y_1}^{1}\,\overline{y_1}^{1}\bigr)+\delta_2\bigl(\overline{y_1}^{2}\,\overline{y_2}^{1}\bigr)+\delta_1q-u_1,\\
&-\nu\Delta_hy_2+\delta_1\bigl(\overline{y_1}^{2}\,\overline{y_2}^{1}\bigr)+\delta_2\bigl(\overline{y_2}^{2}\,\overline{y_2}^{2}\bigr)+\delta_2q-u_2,\\
&\delta_1y_1+\delta_2y_2,
\end{aligned}
\end{equation}
at the faces of $y_1$, the faces of $y_2$ and the cell centers. The fixed pressure value replaces the continuity row of one cell. Each momentum and continuity row has the weight $h^2$. The boundary rows are the velocity values at the boundary nodes, with the weight $h$. Local cubic interpolation transfers the control from the nodes to the faces and the velocity from the faces to the nodes. For the adjoint-corrected gradient, it also transfers the network velocity from the interior nodes to the faces, with the value zero at the walls. For $\mathcal{R}_\theta^h$, it transfers in addition the network pressure from the nodes to the cell centers. Newton's method with a backtracking line search solves the discrete equations, with a continuation in the force amplitude as a fallback. Each Newton step is one sparse LU factorization with SuperLU~\cite{li2005overview} in SciPy~\cite{virtanen2020scipy}, in float64 on the CPU. For the reference optima, Newton's method stops at a maximum residual of $10^{-10}$. The adjoint is one solve with the transposed Jacobian at the state. On a manufactured solution, the velocity converges with second order under grid refinement.

\paragraph{Gradient checks and reference optima} Against central finite differences, the relative error of $D_u^{\mathrm{true}}J$ is below $10^{-7}$ for all four equations. For the recovery problems and the 2-D problems, $u_{\mathrm{ref}}$ is the result of L-BFGS-B~\cite{byrd1995limited} in SciPy, in float64, with the exact gradient and a gradient tolerance of $10^{-12}$. For the Duffing and Allen--Cahn tracking problems, $u_{\mathrm{ref}}$ is the result of Adam with the exact gradient in float32. A float64 L-BFGS-B run from this result changes it by a relative $10^{-5}$ (Duffing, terminal cost), $5\cdot10^{-7}$ (Duffing, running cost) and $6\cdot10^{-7}$ (Allen--Cahn tracking). These differences are far below the control errors in Section~\ref{sec:experiments}.

\clearpage

\bibliographystyle{IEEEtran}
\bibliography{references}

\begin{thebibliography}{10}
\providecommand{\url}[1]{#1}
\csname url@samestyle\endcsname
\providecommand{\newblock}{\relax}
\providecommand{\bibinfo}[2]{#2}
\providecommand{\BIBentrySTDinterwordspacing}{\spaceskip=0pt\relax}
\providecommand{\BIBentryALTinterwordstretchfactor}{4}
\providecommand{\BIBentryALTinterwordspacing}{\spaceskip=\fontdimen2\font plus
\BIBentryALTinterwordstretchfactor\fontdimen3\font minus
  \fontdimen4\font\relax}
\providecommand{\BIBforeignlanguage}[2]{{%
\expandafter\ifx\csname l@#1\endcsname\relax
\typeout{** WARNING: IEEEtran.bst: No hyphenation pattern has been}%
\typeout{** loaded for the language `#1'. Using the pattern for}%
\typeout{** the default language instead.}%
\else
\language=\csname l@#1\endcsname
\fi
#2}}
\providecommand{\BIBdecl}{\relax}
\BIBdecl

\bibitem{ManservisiMenghini2016_CAMWA}
S.~Manservisi and F.~Menghini, ``Optimal control problems for the
  {N}avier--{S}tokes system coupled with the $k$--$\omega$ turbulence model,''
  \emph{Computers \& Mathematics with Applications}, vol.~71, no.~11, pp.
  2389--2406, 2016.

\bibitem{CasasKunisch2019_SIAMJCO}
E.~Casas and K.~Kunisch, ``Optimal control of the two-dimensional stationary
  {N}avier--{S}tokes equations with measure valued controls,'' \emph{SIAM
  Journal on Control and Optimization}, vol.~57, no.~2, pp. 1328--1354, 2019.

\bibitem{ReinMohringDammKlar2020_DHN}
M.~Rein, J.~Mohring, T.~Damm, and A.~Klar, ``Optimal control of district
  heating networks using a reduced order model,'' \emph{Optimal Control
  Applications and Methods}, vol.~41, pp. 1352--1370, 2020, preprint:
  arXiv:1907.05255.

\bibitem{KrugMehrmannSchmidt2020_DHN}
R.~Krug, V.~Mehrmann, and M.~Schmidt, ``Nonlinear optimization of district
  heating networks,'' \emph{Optimization and Engineering}, vol.~22, pp.
  783--819, 2021.

\bibitem{SeymenYucelKarasozen2014_DCR}
Z.~K. Seymen, H.~Y{\"u}cel, and B.~Karas{\"o}zen, ``Distributed optimal control
  of time-dependent diffusion--convection--reaction equations using space-time
  discretization,'' \emph{Journal of Computational and Applied Mathematics},
  vol. 261, pp. 146--157, 2014.

\bibitem{CasasRyllTroeltzsch2018_RD}
E.~Casas, C.~Ryll, and F.~Tr{\"o}ltzsch, ``Optimal control of a class of
  reaction--diffusion systems,'' \emph{Computational Optimization and
  Applications}, vol.~70, pp. 677--707, 2018.

\bibitem{BongartiParkinsonWang2025_SIRRD}
M.~Bongarti, C.~Parkinson, and W.~Wang, ``Optimal control of a
  reaction-diffusion epidemic model with non-compliance,'' \emph{European
  Journal of Applied Mathematics}, vol.~37, no.~2, pp. 313--338, 2026.

\bibitem{Yin2023optimal}
S.~Yin, J.~Wu, and P.~Song, ``Optimal control by deep learning techniques and
  its applications on epidemic models,'' \emph{Journal of Mathematical
  Biology}, vol.~86, no.~36, 2023.

\bibitem{Hinze2009OptimizationPDEConstraints}
M.~Hinze, R.~Pinnau, M.~Ulbrich, and S.~Ulbrich, \emph{Optimization with PDE
  Constraints}, ser. Mathematical Modelling: Theory and Applications.\hskip 1em
  plus 0.5em minus 0.4em\relax Springer Dordrecht, 2009, vol.~23.

\bibitem{troltzsch2010optimal}
F.~Tr{\"o}ltzsch, \emph{Optimal Control of Partial Differential Equations:
  Theory, Methods and Applications}, ser. Graduate Studies in
  Mathematics.\hskip 1em plus 0.5em minus 0.4em\relax American Mathematical
  Society, 2010, vol. 112.

\bibitem{Molawi2023}
\BIBentryALTinterwordspacing
S.~Mowlavi and S.~Nabi, ``Optimal control of {PDEs} using physics-informed
  neural networks,'' \emph{Journal of Computational Physics}, vol. 473, p.
  111731, 2023. [Online]. Available:
  \url{https://www.sciencedirect.com/science/article/pii/S002199912200794X}
\BIBentrySTDinterwordspacing

\bibitem{verma2024neural}
D.~Verma, N.~Winovich, L.~Ruthotto, and B.~van Bloemen~Waanders, ``Neural
  network approaches for parameterized optimal control,'' \emph{Foundations of
  Data Science}, vol.~7, no.~1, pp. 363--385, 2025.

\bibitem{Alla2024}
A.~Alla, G.~Bertaglia, and E.~Calzola, ``A {PINN} approach for the online
  identification and control of unknown {PDEs},'' \emph{Journal of Optimization
  Theory and Applications}, vol. 206, no.~1, p.~8, 2025.

\bibitem{Tomasetto2024}
M.~Tomasetto, A.~Manzoni, and F.~Braghin, ``Real-time optimal control of
  high-dimensional parametrized systems by deep learning-based reduced order
  models,'' \emph{International Journal for Numerical Methods in Engineering},
  vol. 127, no.~1, p. e70237, 2026.

\bibitem{Song2023admm}
Y.~Song, X.~Yuan, and H.~Yue, ``The {ADMM-PINNs} algorithmic framework for
  nonsmooth {PDE}-constrained optimization: A deep learning approach,''
  \emph{SIAM Journal on Scientific Computing}, vol.~46, no.~6, pp. C659--C687,
  2024.

\bibitem{Lu2021}
\BIBentryALTinterwordspacing
L.~Lu, R.~Pestourie, W.~Yao, Z.~Wang, F.~Verdugo, and S.~G. Johnson,
  ``Physics-informed neural networks with hard constraints for inverse
  design,'' \emph{SIAM Journal on Scientific Computing}, vol.~43, no.~6, pp.
  B1105--B1132, 2021. [Online]. Available:
  \url{https://doi.org/10.1137/21M1397908}
\BIBentrySTDinterwordspacing

\bibitem{Demo2023}
\BIBentryALTinterwordspacing
N.~Demo, M.~Strazzullo, and G.~Rozza, ``An extended physics informed neural
  network for preliminary analysis of parametric optimal control problems,''
  \emph{Computers \& Mathematics with Applications}, vol. 143, pp. 383--396,
  2023. [Online]. Available:
  \url{https://www.sciencedirect.com/science/article/pii/S0898122123002018}
\BIBentrySTDinterwordspacing

\bibitem{barrystraume2025physics}
J.~Barry-Straume, A.~Sarshar, A.~A. Popov, and A.~Sandu, ``Physics-informed
  neural networks for {PDE}-constrained optimization and control,''
  \emph{Communications on Applied Mathematics and Computation}, pp. 1--24,
  2025.

\bibitem{wang2021fast}
S.~Wang, M.~A. Bhouri, and P.~Perdikaris, ``Fast {PDE}-constrained optimization
  via self-supervised operator learning,'' \emph{arXiv preprint
  arXiv:2110.13297}, 2021.

\bibitem{margenberg2024optimal}
N.~Margenberg, F.~X. Kärtner, and M.~Bause, ``Optimal {Dirichlet} boundary
  control by {Fourier} neural operators applied to nonlinear optics,''
  \emph{Journal of Computational Physics}, vol. 499, p. 112725, 2024.

\bibitem{luo2025efficient}
D.~Luo, T.~O'Leary-Roseberry, P.~Chen, and O.~Ghattas, ``Efficient
  {PDE}-constrained optimization under high-dimensional uncertainty using
  derivative-informed neural operators,'' \emph{SIAM Journal on Scientific
  Computing}, vol.~47, no.~4, pp. C899--C931, 2025.

\bibitem{yao2025difno}
B.~Yao, D.~Luo, L.~Cao, N.~Kovachki, T.~O'Leary-Roseberry, and O.~Ghattas,
  ``Derivative-informed {F}ourier neural operator: Universal approximation and
  applications to {PDE}-constrained optimization,'' \emph{arXiv preprint
  arXiv:2512.14086}, 2025.

\bibitem{jha2023corrector}
P.~K. Jha, ``Residual-based error corrector operator to enhance accuracy and
  reliability of neural operator surrogates of nonlinear variational
  boundary-value problems,'' \emph{Computer Methods in Applied Mechanics and
  Engineering}, vol. 419, p. 116595, 2024.

\bibitem{lundqvist2025}
O.~Lundqvist and F.~Oliveira, ``Employing deep neural operators for {PDE}
  control by decoupling training and optimization,'' \emph{arXiv preprint
  arXiv:2506.04742}, 2025.

\bibitem{Hwang2022}
\BIBentryALTinterwordspacing
R.~Hwang, J.~Y. Lee, J.~Y. Shin, and H.~J. Hwang, ``Solving {PDE}-constrained
  control problems using operator learning,'' in \emph{Proceedings of the
  Thirty-Sixth AAAI Conference on Artificial Intelligence (AAAI-22)}, 2022, pp.
  4504--4512. [Online]. Available:
  \url{https://ojs.aaai.org/index.php/AAAI/article/view/20373}
\BIBentrySTDinterwordspacing

\bibitem{yin2024aonn}
\BIBentryALTinterwordspacing
P.~Yin, G.~Xiao, K.~Tang, and C.~Yang, ``{AONN}: An adjoint-oriented neural
  network method for all-at-once solutions of parametric optimal control
  problems,'' \emph{SIAM Journal on Scientific Computing}, vol.~46, no.~1, pp.
  C127--C153, 2024. [Online]. Available:
  \url{https://doi.org/10.1137/22M154209X}
\BIBentrySTDinterwordspacing

\bibitem{cheng2025accelerating}
Z.~Cheng, Z.~Li, X.~Wang, J.~Huang, Z.~Zhang, Z.~Hao, and H.~Su, ``Accelerating
  {PDE}-constrained optimization by the derivative of neural operators,'' in
  \emph{Proceedings of the 42nd International Conference on Machine Learning},
  ser. Proceedings of Machine Learning Research, A.~Singh, M.~Fazel, D.~Hsu,
  S.~Lacoste-Julien, F.~Berkenkamp, T.~Maharaj, K.~Wagstaff, and J.~Zhu, Eds.,
  vol. 267.\hskip 1em plus 0.5em minus 0.4em\relax PMLR, 2025, pp.
  10\,090--10\,105.

\bibitem{goodfellow2015adversarial}
\BIBentryALTinterwordspacing
I.~J. Goodfellow, J.~Shlens, and C.~Szegedy, ``Explaining and harnessing
  adversarial examples,'' in \emph{Proceedings of the 3rd International
  Conference on Learning Representations ({ICLR})}, 2015. [Online]. Available:
  \url{https://arxiv.org/abs/1412.6572}
\BIBentrySTDinterwordspacing

\bibitem{alexandrov1998trust}
N.~M. Alexandrov, J.~E. Dennis, R.~M. Lewis, and V.~Torczon, ``A trust-region
  framework for managing the use of approximation models in optimization,''
  \emph{Structural Optimization}, vol.~15, pp. 16--23, 1998.

\bibitem{troltzsch2009pod}
F.~Tr{\"o}ltzsch and S.~Volkwein, ``{POD} a-posteriori error estimates for
  linear-quadratic optimal control problems,'' \emph{Computational Optimization
  and Applications}, vol.~44, pp. 83--115, 2009.

\bibitem{kammann2013posteriori}
E.~Kammann, F.~Tr{\"o}ltzsch, and S.~Volkwein, ``A posteriori error estimation
  for semilinear parabolic optimal control problems with application to model
  reduction by {POD},'' \emph{ESAIM: Mathematical Modelling and Numerical
  Analysis}, vol.~47, no.~2, pp. 555--581, 2013.

\bibitem{qian2017certified}
E.~Qian, M.~Grepl, K.~Veroy, and K.~Willcox, ``A certified trust region reduced
  basis approach to {PDE}-constrained optimization,'' \emph{SIAM Journal on
  Scientific Computing}, vol.~39, no.~5, pp. S434--S460, 2017.

\bibitem{klein2025multifidelity}
B.~Klein and M.~Ohlberger, ``Multi-fidelity learning of reduced order models
  for parabolic {PDE} constrained optimization,'' \emph{Advances in
  Computational Mathematics}, vol.~52, no.~2, p.~19, 2026.

\bibitem{gong2026shape}
X.~Gong, D.~Luo, T.~O'Leary-Roseberry, R.~Nicholson, and O.~Ghattas, ``Shape
  derivative-informed neural operators with application to risk-averse shape
  optimization,'' \emph{arXiv preprint arXiv:2603.03211}, 2026.

\bibitem{cao2023residual}
L.~Cao, T.~O'Leary-Roseberry, P.~K. Jha, J.~T. Oden, and O.~Ghattas,
  ``Residual-based error correction for neural operator accelerated
  infinite-dimensional {B}ayesian inverse problems,'' \emph{Journal of
  Computational Physics}, vol. 486, p. 112104, 2023.

\bibitem{qiu2025variationally}
Y.~Qiu, W.~Dahmen, and P.~Chen, ``Variationally correct operator learning:
  Reduced basis neural operator with a posteriori error estimation,''
  \emph{Computer Methods in Applied Mechanics and Engineering}, vol. 461, p.
  119228, 2026.

\bibitem{wang2021learning}
S.~Wang, H.~Wang, and P.~Perdikaris, ``Learning the solution operator of
  parametric partial differential equations with physics-informed
  {DeepONets},'' \emph{Science Advances}, vol.~7, no.~40, p. eabi8605, 2021.

\bibitem{li2024physics}
Z.~Li, H.~Zheng, N.~Kovachki, D.~Jin, H.~Chen, B.~Liu, K.~Azizzadenesheli, and
  A.~Anandkumar, ``Physics-informed neural operator for learning partial
  differential equations,'' \emph{ACM/IMS Journal of Data Science}, vol.~1,
  no.~3, pp. 1--27, 2024.

\bibitem{lu2021learning}
L.~Lu, P.~Jin, G.~Pang, Z.~Zhang, and G.~E. Karniadakis, ``Learning nonlinear
  operators via {DeepONet} based on the universal approximation theorem of
  operators,'' \emph{Nature Machine Intelligence}, vol.~3, no.~3, pp. 218--229,
  2021.

\bibitem{chen1995universal}
T.~Chen and H.~Chen, ``Universal approximation to nonlinear operators by neural
  networks with arbitrary activation functions and its application to dynamical
  systems,'' \emph{IEEE Transactions on Neural Networks}, vol.~6, no.~4, pp.
  911--917, 1995.

\bibitem{he2023novel}
J.~He, S.~Koric, S.~Kushwaha, J.~Park, D.~Abueidda, and I.~Jasiuk, ``Novel
  {DeepONet} architecture to predict stresses in elastoplastic structures with
  variable complex geometries and loads,'' \emph{Computer Methods in Applied
  Mechanics and Engineering}, vol. 415, p. 116277, 2023.

\bibitem{lu2022comprehensive}
L.~Lu, X.~Meng, S.~Cai, Z.~Mao, S.~Goswami, Z.~Zhang, and G.~E. Karniadakis,
  ``A comprehensive and fair comparison of two neural operators (with practical
  extensions) based on {FAIR} data,'' \emph{Computer Methods in Applied
  Mechanics and Engineering}, vol. 393, p. 114778, 2022.

\bibitem{mei2024fully}
Y.~Mei, Y.~Zhang, X.~Zhu, R.~Gou, and J.~Gao, ``Fully convolutional
  network-enhanced {DeepONet}-based surrogate of predicting the travel-time
  fields,'' \emph{IEEE Transactions on Geoscience and Remote Sensing}, vol.~62,
  pp. 1--12, 2024.

\bibitem{wu2024capturing}
K.~Wu, X.-B. Yan, S.~Jin, and Z.~Ma, ``Capturing the diffusive behavior of the
  multiscale linear transport equations by {Asymptotic-Preserving Convolutional
  DeepONets},'' \emph{Computer Methods in Applied Mechanics and Engineering},
  vol. 418, p. 116531, 2024.

\bibitem{goswami2022physics}
S.~Goswami, A.~Bora, Y.~Yu, and G.~E. Karniadakis, ``Physics-informed deep
  neural operator networks,'' in \emph{Machine Learning in Modeling and
  Simulation: Methods and Applications}, T.~Rabczuk and K.-J. Bathe, Eds.\hskip
  1em plus 0.5em minus 0.4em\relax Cham: Springer, 2023, pp. 219--254.

\bibitem{li2021fourier}
Z.~Li, N.~Kovachki, K.~Azizzadenesheli, B.~Liu, K.~Bhattacharya, A.~Stuart, and
  A.~Anandkumar, ``Fourier neural operator for parametric partial differential
  equations,'' in \emph{International Conference on Learning Representations
  ({ICLR})}, 2021.

\bibitem{kovachki2021universal}
N.~Kovachki, S.~Lanthaler, and S.~Mishra, ``On universal approximation and
  error bounds for {Fourier} neural operators,'' \emph{Journal of Machine
  Learning Research}, vol.~22, no. 290, pp. 1--76, 2021.

\bibitem{verfurth2013posteriori}
R.~Verf{\"u}rth, \emph{A Posteriori Error Estimation Techniques for Finite
  Element Methods}, ser. Numerical Mathematics and Scientific
  Computation.\hskip 1em plus 0.5em minus 0.4em\relax Oxford: Oxford University
  Press, 2013.

\bibitem{ainsworth2000posteriori}
M.~Ainsworth and J.~T. Oden, \emph{A Posteriori Error Estimation in Finite
  Element Analysis}, ser. Pure and Applied Mathematics.\hskip 1em plus 0.5em
  minus 0.4em\relax New York: Wiley, 2000.

\bibitem{rozza2008reduced}
G.~Rozza, D.~B.~P. Huynh, and A.~T. Patera, ``Reduced basis approximation and a
  posteriori error estimation for affinely parametrized elliptic coercive
  partial differential equations,'' \emph{Archives of Computational Methods in
  Engineering}, vol.~15, no.~3, pp. 229--275, 2008.

\bibitem{hillebrecht2023rigorous}
B.~Hillebrecht and B.~Unger, ``Rigorous a posteriori error bounds for
  {PDE}-defined {PINNs},'' \emph{IEEE Transactions on Neural Networks and
  Learning Systems}, vol.~36, no.~1, pp. 1583--1593, 2025.

\bibitem{ernst2025posteriori}
L.~Ernst, N.~Rekatsinas, and K.~Urban, ``A posteriori certification of {PDE}
  approximations with particular application to neural networks,'' \emph{arXiv
  preprint arXiv:2502.20336}, 2025.

\bibitem{kleikamp2026overcoming}
H.~Kleikamp, M.~Lazar, and J.~R. Mu{\~n}oz, ``Overcoming slow {Kolmogorov}
  width decay in parametric optimal control via neural network surrogates,''
  \emph{arXiv preprint arXiv:2607.13226}, 2026.

\bibitem{oleary2024dino}
T.~O'Leary-Roseberry, P.~Chen, U.~Villa, and O.~Ghattas, ``Derivative-informed
  neural operator: An efficient framework for high-dimensional parametric
  derivative learning,'' \emph{Journal of Computational Physics}, vol. 496, p.
  112555, 2024.

\bibitem{blondel2022efficient}
M.~Blondel, Q.~Berthet, M.~Cuturi, R.~Frostig, S.~Hoyer, F.~Llinares-L{\'o}pez,
  F.~Pedregosa, and J.-P. Vert, ``Efficient and modular implicit
  differentiation,'' in \emph{Advances in Neural Information Processing
  Systems}, vol.~35, 2022, pp. 5230--5242.

\bibitem{kovacic2011duffing}
I.~Kovacic and M.~J. Brennan, Eds., \emph{The {Duffing} Equation: Nonlinear
  Oscillators and Their Behaviour}.\hskip 1em plus 0.5em minus 0.4em\relax John
  Wiley \& Sons, 2011.

\bibitem{soane2019multigrid}
A.~M. Soane and A.~Dr{\u{a}}g{\u{a}}nescu, ``Multigrid preconditioners for the
  {N}ewton--{K}rylov method in the optimal control of the stationary
  {N}avier--{S}tokes equations,'' \emph{SIAM Journal on Numerical Analysis},
  vol.~57, no.~3, pp. 1494--1523, 2019.

\bibitem{wang2022improved}
S.~Wang, H.~Wang, and P.~Perdikaris, ``Improved architectures and training
  algorithms for deep operator networks,'' \emph{Journal of Scientific
  Computing}, vol.~92, no.~2, p.~35, 2022.

\bibitem{jax2018github}
\BIBentryALTinterwordspacing
J.~Bradbury, R.~Frostig, P.~Hawkins, M.~J. Johnson, C.~Leary, D.~Maclaurin,
  G.~Necula, A.~Paszke, J.~Vander{P}las, S.~Wanderman-Milne, and Q.~Zhang,
  ``{JAX}: composable transformations of {P}ython{+}{N}um{P}y programs,'' 2018.
  [Online]. Available: \url{http://github.com/google/jax}
\BIBentrySTDinterwordspacing

\bibitem{deepmind2020optax}
\BIBentryALTinterwordspacing
I.~Babuschkin, K.~Baumli, A.~Bell, S.~Bhupatiraju, J.~Bruce, P.~Buchlovsky,
  D.~Budden, T.~Cai \emph{et~al.}, ``The {DeepMind JAX Ecosystem},'' 2020.
  [Online]. Available: \url{http://github.com/deepmind}
\BIBentrySTDinterwordspacing

\bibitem{eisenstat1996choosing}
S.~C. Eisenstat and H.~F. Walker, ``Choosing the forcing terms in an inexact
  {N}ewton method,'' \emph{SIAM Journal on Scientific Computing}, vol.~17,
  no.~1, pp. 16--32, 1996.

\bibitem{li2005overview}
X.~S. Li, ``An overview of {SuperLU}: Algorithms, implementation, and user
  interface,'' \emph{ACM Transactions on Mathematical Software}, vol.~31,
  no.~3, pp. 302--325, 2005.

\bibitem{mcgreivy2024weak}
N.~McGreivy and A.~Hakim, ``Weak baselines and reporting biases lead to
  overoptimism in machine learning for fluid-related partial differential
  equations,'' \emph{Nature Machine Intelligence}, vol.~6, no.~10, pp.
  1256--1269, 2024.

\bibitem{woldseth2022use}
R.~V. Woldseth, N.~Aage, J.~A. B{\ae}rentzen, and O.~Sigmund, ``On the use of
  artificial neural networks in topology optimisation,'' \emph{Structural and
  Multidisciplinary Optimization}, vol.~65, no.~10, p. 294, 2022.

\bibitem{brandstetter2025envisioning}
J.~Brandstetter, ``Envisioning better benchmarks for machine learning {PDE}
  solvers,'' \emph{Nature Machine Intelligence}, vol.~7, no.~1, pp. 2--3, 2025.

\bibitem{harlow1965numerical}
F.~H. Harlow and J.~E. Welch, ``Numerical calculation of time-dependent viscous
  incompressible flow of fluid with free surface,'' \emph{The Physics of
  Fluids}, vol.~8, no.~12, pp. 2182--2189, 1965.

\bibitem{virtanen2020scipy}
P.~Virtanen, R.~Gommers, T.~E. Oliphant \emph{et~al.}, ``{SciPy} 1.0:
  Fundamental algorithms for scientific computing in {P}ython,'' \emph{Nature
  Methods}, vol.~17, no.~3, pp. 261--272, 2020.

\bibitem{byrd1995limited}
R.~H. Byrd, P.~Lu, J.~Nocedal, and C.~Zhu, ``A limited memory algorithm for
  bound constrained optimization,'' \emph{SIAM Journal on Scientific
  Computing}, vol.~16, no.~5, pp. 1190--1208, 1995.

\end{thebibliography}

\end{document}